\documentclass{article}

\usepackage[T1]{fontenc}
\usepackage[utf8]{inputenc}
\usepackage{lmodern}
\usepackage{pgfplots}
\pgfplotsset{compat=1.17}
\usetikzlibrary{pgfplots.groupplots}

\usepackage{geometry}
\usepackage{amsfonts}
\usepackage{amsmath}
\usepackage{amssymb}
\usepackage{mathtools}
\usepackage{amsthm} 
\usepackage{algorithm,algpseudocode}

\usepackage{circuitikz}
\usepackage{mathtools} 
\usepackage{hyperref}
\usepackage{cleveref}
\Crefname{ALC@unique}{Line}{Lines}

\usepackage{enumitem}

\newcommand{\econst}{\mathrm{e}}

\newcommand{\Id}{I}

\newcommand{\Rn}[1]{\mathbb{R}^{#1}}
\newcommand{\Rnm}[2]{\mathbb{R}^{#1 \times #2}}

\newcommand{\Om}{\Omega}

\renewcommand{\epsilon}{\varepsilon}
\newcommand{\eps}{\varepsilon}

\newcommand{\Probe}[1]{\mathbb{P}\left({#1}\right)}

\newcommand{\Expect}{\operatorname{\mathbb{E}}}

\newcommand{\rank}{\operatorname{rank}}

\newcommand{\A}{A}

\newcommand{\sa}{k}

\DeclareMathOperator{\Sp}{span}
\DeclareMathOperator{\diag}{diag}
\newcommand{\Span}[1]{\Sp \{ #1 \} }

\newcommand{\bigO}{\mathcal{O}}

\newcommand{\norm}[1]{\Vert {#1} \Vert}
\newcommand{\normsq}[1]{\norm{#1}^2}

\newcommand{\enorm}[1]{\norm{#1}_2}

\newcommand{\fnorm}[1]{\norm{#1}_{\mathrm{F}}}
\newcommand{\fnormsq}[1]{\fnorm{#1}^2}

\newtheorem{definition}{Definition}[section] 
\theoremstyle{plain}
\newtheorem{theorem}{Theorem}[section]
\newtheorem{proposition}[theorem]{Proposition}
\newtheorem{corollary}{Corollary}[theorem]
\newtheorem{lemma}[theorem]{Lemma}
\theoremstyle{remark}
\newtheorem{remark}{Remark}

\newcommand{\rdim}{r} 
\newcommand{\oversa}{p}
\newcommand{\rov}{\rdim + \oversa}
\newcommand{\ldim}{\ell}

\newcommand{\Ar}{\A_\rdim} 

\newcommand{\Arh}[1]{\hat{\A}^{#1}_{\rdim}} 
 
\newcommand{\fEY}{\fnorm{A - \Ar}}

\newcommand{\costAX}{2mn\zeta}
\newcommand{\costQtA}{2mn\rdim}

\newcommand{\costappAdouble}{\costAX + \costQtA}
\newcommand{\costappAsingle}{4mn\zeta}

\newcommand{\EArh}[1]{E_{\rm #1}}
\newcommand{\CArh}[1]{C_{\rm #1}}

\newcommand{\HMT}{HMT}
\newcommand{\GN}{GN}
\newcommand{\soHMT}{soHMT}
\newcommand{\soGN}{soGN}

\title{From least squares to single-pass SVD: low-rank approximation with sketch-orthonormal bases}

\author{Jean-Guillaume de Damas\thanks{Sorbonne Université, Laboratoire Jacques-Louis Lions, Inria, Paris, France}\ \thanks{CERMICS, CNRS, ENPC, Institut Polytechnique de Paris, Marne-la-Vallée, France}}
\date{December 23, 2026}

\begin{document}

\maketitle

\begin{abstract}
Randomized methods compute a low-rank approximation of a large matrix $A$ from a sample $B = AX$, and differ mainly in the basis of the range of $B$ that they compute: an $\ell_2$-orthonormal basis of $B$ in the double-pass method of Halko, Martinsson and Tropp (HMT), or of its small sketch $Y^TB$ in the single-pass generalized Nyström (GN) method. Characterizing both methods as least squares problems, in the true and in the sketched Frobenius norm, shows that this basis is a purely computational choice. We study the choice of a sketch-orthonormal basis, whose sketch by a subspace embedding is orthonormal, and derive the double-pass soHMT and single-pass soGN methods. soHMT uses the full orthogonal projector and is robust to the loss of orthogonality that degrades HMT with Gram--Schmidt. soGN rewrites GN so that its triangular factor cancels, and we bound its error for any isotropic sketching matrix. Most importantly, the two sketch-orthonormal factors of soGN yield a single-pass SVD of the approximation without computing any $\ell_2$-orthonormal basis in the large dimensions: approximate singular values with provable bounds at the lowest cost, or the exact SVD for two additional Gram matrices that are well-conditioned by construction. Numerical experiments illustrate the robustness of the sketch-orthonormal methods, and show that the exact single-pass SVD is as accurate as existing single-pass approaches, at a lower cost.
\end{abstract}



\section{Introduction}

This work focuses on computing a low-rank approximation of a matrix $A \in \Rnm{m}{n}$ whose dimensions $m \geq n$ are large, that is a matrix $\Arh{} \in \Rnm{m}{n}$ of rank $r \ll n$ with a small error $\enorm{A - \Arh{}}$ or $\fnorm{A - \Arh{}}$. Such an approximation is usually stored in the two-factor form
\begin{equation}
    \label{eq:Arh_eq_BC}
    \Arh{} = B C^T, \quad B \in \Rnm{m}{r}, \; C \in \Rnm{n}{r},
\end{equation}
which requires storing $r(m+n)$ numbers instead of $mn$, and costs $2r(m+n)$ floating-point operations (flops) to apply to a vector through $\Arh{} x = B (C^T x)$ instead of $2mn$ for $Ax$. The best possible approximation is given by the singular value decomposition (SVD) $A = U \Sigma V^T$, with singular values $\sigma_1 \geq \dots \geq \sigma_n \geq 0$; see \cite[Chapter 2.4]{Golub2013Matrixcomputations}. By the Eckart--Young--Mirsky theorem \cite{Eckart1936ApproximationOneMatrix,MIRSKY1960SYMMETRICGAUGEFUNCTIONS}, the truncated SVD $\Ar = U_r \Sigma_r V_r^T$ formed with the $r$ leading singular triplets satisfies
\begin{equation}
    \label{th:eckartyoung}
    \min_{\rank(\Arh{}) = r} \enorm{A - \Arh{}} = \enorm{A - \Ar} = \sigma_{r+1}, \qquad \min_{\rank(\Arh{}) = r} \fnorm{A - \Arh{}} = \fnorm{A - \Ar} = \Big( \sum_{i = r+1}^{n} \sigma_{i}^2 \Big)^{1/2},
\end{equation}
so that a low-rank approximation is relevant when the singular values decay fast, as in $\sigma_i = \econst^{-ci}$ with $c > 0$. However, computing the SVD of $A$ costs $\bigO(mn^2)$ flops, which is prohibitive for large $m$ and $n$. Many efficient methods instead compute a projector $P$ onto an approximation of the range of $A$ and set $\Arh{} = PA$, so that $\norm{A - \Arh{}} = \norm{(I-P)A}$.

\subsection{Related work}

Randomization proved effective for approximating the dominant action of $A$ by sampling with $A\Om$, where $\Om \in \Rnm{n}{\sa}$ is a random matrix (Gaussian, for instance). Halko, Martinsson and Tropp \cite{HalkoFindingStructureRandomness2011} proposed computing an orthonormal basis $Q$ for $A\Om$ and forming $Q Q^T A$. This HMT procedure underlies the randomized SVD \cite[Algorithm 5.1]{HalkoFindingStructureRandomness2011}, which efficiently approximates the leading singular vectors and values of $A$ with near-optimal theoretical guarantees when $\Om$ is Gaussian.

From there, the approach of randomized linear algebra for low-rank approximation has been extensively explored in the literature. The randomized SVD has been extended to a single pass framework where entries of $A$ are only read once in \cite{TroppPracticalSketchingAlgorithms2017,NakatsukasaFaststablerandomized2020}. It is based on the Nyström method in the symmetric case \cite{Drineas2005NystromMethodApproximating}; see also \cite{Martinsson2016Randomizedmethodsmatrix} for its use in the randomized SVD. The randomized single pass approach of \cite{TroppStreamingLowRank2019} is particularly useful in a streaming model \cite{Clarkson2009Numericallinearalgebra}, where $A$ is given as a flow of information that can be processed only once. 

Theoretical works for the randomized low-rank approximation include the analysis in a unified setting in \cite{Demmel2019improvedanalysisunified}, the perturbation analysis of \cite{Lazzarino2024Matrixperturbationanalysis} or the finite precision analysis in \cite{Connolly2022RandomizedLowRank}. Randomized low-rank approximation for matrix function has been studied in \cite{Persson2024Randomizedlowrank,Cortinovis2022Fastdeterministicrandomized}. Other strategies for the low-rank approximation such as randomization for column selection in \cite{Cortinovis2024Adaptiverandomizedpivoting}, the randomized block Krylov subspace iteration \cite{Tropp2023Randomizedalgorithmslow} or the notion of sketch-orthonormal SVD \cite{Gilbert2012SketchedSVDRecovering,Palitta2025StSSVDNearest} have been developed. Closely related to the spectral part of this work, singular value estimation from two-sided sketches $Y^TAX$ has been developed for numerical rank estimation in \cite{Meier2024Fastrandomizednumerical}. Recent analyses of the generalized Nyström method include sharp error bounds for Gaussian and random orthonormal sketches \cite{Epperly2026Sharpanalysissketched}, and constant-factor error bounds for the broad class of \emph{oblivious subspace injections}, which covers structured and sparse sketching matrices \cite{Camano2025FasterLinearAlgebra}. Sketch-orthonormal bases are surveyed in \cite{deDamas2025Randomizedorthogonalization} in the context of Krylov subspace methods, and are combined with orthogonal and oblique projections in \cite{Carrel2026Sketchlowrank} for the time integration of low-rank matrix differential equations.

A survey on different methods for low-rank approximation such as pivoted QR, interpolative decomposition or sampling based algorithms can be found in \cite{KishoreKumar2016Literaturesurveylow}, while a focus on randomized algorithms for low-rank approximation is done in \cite{MartinssonRandomizednumericallinear2020,Tropp2023Randomizedalgorithmslow,Meier2024Randomizedalgorithmstheory,Persson2024Randomizedlowrank}. 

\subsection{Contributions and outline}

In this work, we present novel methods for computing low-rank approximations of a matrix $A \in \Rnm{m}{n}$. These methods use sketch-orthonormalization procedures such as RCholeskyQR \cite{Balabanov2021RandomizedblockGram,Balabanov2022RandomizedCholeskyQR} and RGS \cite{BalabanovRandomizedGramSchmidt2022,Balabanov2021RandomizedblockGram}; see \cref{sec:rand_orthog}. Our approaches sketch-orthonormalize the basis $AX$ for a test matrix $X$ using a sketching matrix $Y^T$, while many existing methods (randomized SVD, Generalized Nyström) apply randomization for $AX$ but then perform a standard QR factorization.

More precisely, we derive a novel single-pass method called sketch-orthonormal Generalized Nyström (soGN) that is more robust than GN to the ordering of its factors thanks to sketch-orthonormal bases, and offers flexibility in the choice of the sketch-orthonormalization process. We bound its approximation error for Gaussian sketching matrices and, more generally, for any isotropic sketching matrix, which includes the Sparse Sign matrices used in practice; for such matrices, constant-factor bounds holding with a fixed probability were obtained in \cite{Camano2025FasterLinearAlgebra}. Most importantly, the two sketch-orthonormal factors of soGN yield an SVD of the approximation $\Arh{\soGN}$, still in a single pass and without computing any $\ell_2$-orthonormal basis in the large dimensions, at two levels of accuracy. The cheapest is a two-sided sketch-orthonormal SVD, whose singular values approximate those of $\Arh{\soGN}$ up to the distortion factors of the embeddings, for which we derive bounds. For two additional Gram matrices, which are well-conditioned by construction, the exact SVD of $\Arh{\soGN}$ is obtained. Existing single-pass approaches either require an $\ell_2$-orthonormalization in the large dimension, a least squares solve and a dense SVD to produce an SVD \cite[Section~5]{TroppPracticalSketchingAlgorithms2017}, or $\ell_2$-orthonormalize both sketches $AX$ and $(Y^TA)^T$ \cite[Algorithm~5]{Camano2025FasterLinearAlgebra}, or estimate the singular values alone without a factorization \cite{Meier2024Fastrandomizednumerical}. In our experiments, the exact variant matches the accuracy of the first two approaches at a lower cost.
We also present the sketch-orthonormal HMT (soHMT) and its postprocessed variant with $\ell_2$-orthogonality (pHMT) that are compared to the randomized SVD, as all of these methods are double-pass algorithms. We note that pHMT amounts to running HMT with the RCholeskyQR2 orthonormalization of \cite{Balabanov2022RandomizedCholeskyQR}; we do not claim it as a new method, but use it as a bridge between soHMT and HMT and as a baseline in the experiments. We show that using sketch-orthonormalization procedures in this context can result in better stability and faster execution. We summarize the contributions in \cref{tab:contrib}.
\begin{table}
    \caption{Contributions of this work in bold, using the generalized writing $\Arh{} = B(Y^TB)^\dag Y^TA$ with the sample $B = AX$; the double-pass methods correspond to the choice $Y = B$. The notation $B \stackrel{\ell_2}{=} QR$ (resp. $B \stackrel{Y^T}{=} QR$) denotes a QR factorization with $Q$ being $\ell_2$-orthonormal (resp. sketch-orthonormal with respect to the embedding $Y^T$), and $\stackrel{Y^T + \ell_2}{=}$ a sketch-orthonormalization followed by Cholesky QR.}
    \label{tab:contrib}
    \begin{center}
    \small
\begin{tabular}{|l|r|}
    \hline
     \textbf{Algorithm}  & \textbf{Computation of $\Arh{}$}  \\
     \hline
    HMT 2-pass \cref{alg:HMT} &  $B \stackrel{\ell_2}{=} QR$ and $\Arh{\HMT} = Q Q^T A$ \\
     \textbf{soHMT} 2-pass \cref{alg:soHMT}&  $B \stackrel{Y^T}{=} QR$, $Q^T Q = LL^T$ and $\Arh{\soHMT} = Q (LL^T)^{-1} Q^T A$ \\
     pHMT 2-pass \cref{alg:preco-HMT} &  $B \stackrel{Y^T + \ell_2}{=} QR$ and $\Arh{\rm pHMT} = Q  Q^T A$ \\
     \hline
    GN 1-pass \cref{alg:GN} & $Y^T B \stackrel{\ell_2}{=} QR$ and $\Arh{\GN} = (B R^{-1}) (Q^T (Y^TA))$ \\
     \textbf{soGN} 1-pass \cref{alg:soGN} & $B \stackrel{Y^T}{=} QR$ and $\Arh{\soGN} = Q S^T (Y^TA)$ \\
     \textbf{soSVD} 1-pass \cref{alg:soSVD_soGN} & $(Y^TA)^T \stackrel{\Psi}{=} Q_2 R_2$, $S^T R_2^T \stackrel{\rm SVD}{=} U \Theta V^T$ and $\Arh{\soGN} = (Q U) \Theta (Q_2 V)^T$ \\
     \textbf{soSVD + Gram} 1-pass \cref{prop:soSVD_gram} & soSVD, then $Q^TQ = L_1L_1^T$, $Q_2^TQ_2 = L_2 L_2^T$, $L_1^T S^T R_2^T L_2 \stackrel{\rm SVD}{=} W \widehat{\Sigma} Z^T$ \\
    \hline
\end{tabular}
\end{center}
\end{table}

This work is organized as follows. \Cref{sec:background} reviews the two main low-rank factorization methods our contributions build on, HMT \cite{HalkoFindingStructureRandomness2011} and GN \cite{NakatsukasaFaststablerandomized2020}, and characterizes them as solutions of two least squares problems in the true norm and in the sketched norm, respectively, that serve as a guiding thread for the paper. \Cref{sec:soHMT} solves the first problem with a sketch-orthonormal basis, resulting in the double-pass soHMT method, and \cref{sec:soGN} solves the second one, resulting in the single-pass soGN method together with a novel bound on its low-rank approximation error. \Cref{sec:YYtSVD} builds on these factorizations to compute, in a single pass, a sketch-orthonormal SVD with provable bounds on its approximate singular values, and the exact SVD of the approximation for two additional Gram matrices. Numerical experiments on the accuracy, stability and execution time of all methods are gathered in \cref{sec:experiments}. For both soGN and soHMT, we also explore the associated arithmetic costs. The proofs of the error bounds of soGN and additional numerical illustrations are deferred to \cref{app:proofs,app:figures}.

\section{Background: two least squares problems and the choice of a basis}
\label{sec:background}
Randomized low-rank approximation starts from a sample $B = AX$ of the range of $A$, where $X$ is a random test matrix. We recall in this section the two main ways of turning this sample into an approximation, the double-pass method of Halko, Martinsson and Tropp (HMT) and the single-pass generalized Nyström (GN) method, and characterize them as the solutions of two least squares problems, in the Frobenius norm and in a sketched Frobenius norm. Both solutions depend on the sample only through its range, which leaves the choice of a basis of $\Span{B}$ open; we close the section with sketch-orthonormal bases, the choice studied in this work.

\subsection{The HMT method: least squares in the Frobenius norm}
\label{sec:intro_HMT}

Using randomization for the low-rank approximation problem gained traction when \cite{HalkoFindingStructureRandomness2011} showed that accurate approximations can be computed much faster than with classical methods. Draw a random test matrix $X \in \Rnm{n}{r}$, compute the sample $B = AX$, and orthogonalize $B$ to obtain an orthonormal basis approximating the range of $A$; see \cite[Section 11]{MartinssonRandomizednumericallinear2020}. The HMT approximation is
\begin{equation}
    \label{eq:HMT}
    \Arh{\HMT} = QQ^T A = P_B A
\end{equation}
where 
\begin{equation}
    P_B = Q Q^T
\end{equation}
is the orthogonal projector on the range of $B = AX$. We call this method the HMT approximation for Halko-Martinsson-Tropp, and it is given in  \cref{alg:HMT}. We refer to the matrix $X$ as a test matrix, as computing the sample $B = AX$ probes the range of $A$. Throughout this work, the term \emph{sketching matrix} is reserved for subspace embeddings, such as the matrix $Y^T$ introduced in \cref{sec:intro_GN}.

The HMT approximation admits a variational characterization that serves as a guiding thread in this work: given the sample $B$, it is the best approximation of $A$ whose range is contained in $\Span{B}$,
\begin{equation}
    \label{eq:problem_I}
    \Arh{\HMT} = P_B A = \arg\min_{\Span{\Arh{}} \subseteq \Span{B}} \fnorm{A - \Arh{}}.
\end{equation}
Indeed, writing $\Arh{} = QN$ with $Q$ any full-rank basis of $\Span{B}$, the objective $\fnorm{A - QN}$ is a least squares problem in $N$ with solution $N = Q^\dag A = (Q^TQ)^{-1}Q^TA$, so that the minimizer is $Q(Q^TQ)^{-1}Q^TA = P_B A$ regardless of the choice of basis. We refer to \cref{eq:problem_I} as Problem~(I).
\begin{algorithm}[!htbp]
    \caption{HMT low-rank approximation from \cite{HalkoFindingStructureRandomness2011}}
    \label{alg:HMT}
    \begin{algorithmic}[1]
        \Require $A \in \Rnm{m}{n}$ and a test matrix $X \in \Rnm{n}{r}$.
        \Ensure A low-rank approximation $\Arh{\HMT} = Q Q^T A$.
        \State Compute $B = AX \in \Rnm{m}{r}$
        \State Orthogonalize $B$ and obtain an orthonormal $Q \in \Rnm{m}{r}$ such that $\Span{Q} = \Span{B}$.
        \State Compute $Q^TA \in \Rnm{r}{n}$.
    \end{algorithmic}
\end{algorithm}

We denote the low-rank approximation error of any method by $E = A - \Arh{}$, which for HMT gives $\EArh{\HMT} = (I-P_B)A$. Writing $\Sigma_2$ for the trailing singular values of $A$, and $X_1$, $X_2$ for the components of $X$ along the leading $\rdim$ and the trailing right singular vectors of $A$, the HMT error satisfies the structural bound $\enorm{\EArh{\HMT}}^2 \leq \enorm{\Sigma_2}^2 + \enorm{\Sigma_2 X_2 X_1^\dag}^2$ \cite[Theorem 9.1]{HalkoFindingStructureRandomness2011}. Since $\enorm{\Sigma_2} = \sigma_{r+1}$, it is optimal up to a factor that depends on $X$ only, and that is small on average for a Gaussian test matrix provided a few additional samples are drawn.
\begin{remark}[Oversampling]
    \label{rq:oversampling}
    Error bounds relative to the optimal rank-$\rdim$ error are obtained by sampling $B = AX$ with $X \in \Rnm{n}{(\rov)}$, where the oversampling parameter $\oversa$ is a small constant such as $\oversa = 10$, since a few additional samples greatly improve the chances of capturing the dominant $r$-dimensional subspace of $A$ \cite[Section 1.3.2]{HalkoFindingStructureRandomness2011}. This is a matter of notation: a rank-$\rdim$ approximation from \cref{alg:HMT} satisfies error bounds relative to $\norm{A - A_{\hat{r}}}$ with $\hat{r}$ slightly smaller than $\rdim$.
\end{remark}
\begin{theorem}[HMT error in Frobenius norm from \cite{HalkoFindingStructureRandomness2011}] \label[theorem]{thm:avg-frob-error-gauss}
Suppose that $A \in \Rnm{m}{n}$ has the singular values $\sigma_1 \geq \sigma_2  \geq \dots \geq \sigma_n \geq 0$. Choose a target rank $r$ such that $2 \leq \rdim \leq n$ and an oversampling parameter $\oversa \geq 2$ with $\rov \leq \min(m,n)$.  Draw an $n \times (\rov)$ standard Gaussian matrix $X$, and construct the sample $B = AX$.  Then the expected approximation error of HMT is
$$
\Expect \fnorm{\EArh{\HMT}} = \Expect \fnorm{(\Id - P_{B}) A}
    \leq \sqrt{ 1 + \frac{r}{p-1}} \sqrt{ \sum_{i = \rdim +1}^n \sigma_i^2} = \sqrt{ 1 + \frac{\rdim}{p-1}} \fEY.
$$
\end{theorem}
A similar bound holds in the spectral norm \cite[Theorem 10.6]{HalkoFindingStructureRandomness2011}, so that HMT is nearly optimal when the singular values decay fast. It is called a \emph{double-pass} method, as $A$ has to be accessed twice sequentially, once to compute $AX$ and once more to compute $Q^TA$, which is a limitation when accessing $A$ is expensive. Numerically, its success depends on the stability of the orthogonalization of $B$, since a loss of orthogonality of $Q$ hinders the quality of the projector $P_B = QQ^T$.

When counting flops, we count a multiply-add as two floating-point operations and keep the leading constants of all terms involving the large dimensions $m$ and $n$. Operations taking place in the small dimension $\rdim$ (or $\rdim + \ldim$, $\rov$) are lower order terms that we report as $\bigO(\rdim^3)$ without tracking constants. The cost of the product $AX$ depends on the structure of $A$ and $X$: it is $2mn\rdim$ flops if both are dense, $mn\log(\rdim)$ with a subsampled randomized Hadamard transform \cite{BalabanovBlocksubsampledrandomized2022a,TROPPIMPROVEDANALYSISSUBSAMPLED2011}, and $\costAX$ with a sparse embedding with $\zeta n$ non-zeros \cite{Cohen2015NearlyTightOblivious}, which is the cost we use in the following. The orthogonalization of $B$ costs $2m\rdim^2$ flops with CGS or MGS, and $4m\rdim^2$ with Householder QR or CGS2; MGS also comes with a communication cost that quickly becomes a bottleneck on parallel architectures. Lastly, $Q^TA$ costs $\costQtA$ flops since $Q$ is dense. Overall,
\begin{equation}
    \label{eq:costHMT}
    \CArh{\HMT} = \costappAdouble + 2 m \rdim^2,
\end{equation}
with a doubling of the $2 m \rdim^2$ term when re-orthogonalization is used.

\subsection{The generalized Nyström method: least squares in a sketched norm}
\label{sec:intro_GN}

A constraint of HMT is that entries of $A$ must be accessed twice: once to compute $AX$ and again to compute $Q^TA$. To avoid this, a single-pass expression for a low-rank approximation was proposed in \cite{TroppPracticalSketchingAlgorithms2017,NakatsukasaFaststablerandomized2020,Clarkson2009Numericallinearalgebra}. Given a test matrix $X \in \Rnm{n}{r}$ and a sketching matrix $Y^T \in \Rnm{(\rdim+\ldim)}{m}$, it forms an oblique projection onto the range of $B = AX$:
\begin{equation}
    \label{eq:GN}
        \Arh{\GN} = AX(Y^TAX)^\dag Y^TA = P_{B,Y} A.
\end{equation}
The projector
\begin{equation}
    \label{eq:GNproj}
    P_{B,Y} = AX(Y^TAX)^\dag Y^T
\end{equation}
is an oblique projector on the range of $B = AX$.
This approximation is referred to as \emph{generalized Nyström (GN)}, as it borrows its structure from the famous Nyström approximation for symmetric positive definite matrices $\Arh{Nyst} = AX(X^T A X)^\dag (AX)^T$; see \cite{Drineas2005NystromMethodApproximating}. Its main advantage compared to HMT is that it is a \emph{single-pass} algorithm, since $A$ only has to be accessed once to compute $AX$ and $Y^TA$, and the two matrix-matrix products can be parallelized. We refer to $Y^T$ as a \emph{sketching} matrix, since its main role is to embed the range of the tall and skinny sample $B = AX$. In the following, we take $Y^T$ as a Sparse Signs matrix of parameter $\zeta$ similarly to $X$. It has to be an efficient subspace-embedding to apply given that we often need to compute at least $Y^TA$ in single-pass methods. 

The GN approximation admits a characterization symmetric to Problem~(I), which goes back to \cite[Section~4]{TroppPracticalSketchingAlgorithms2017}: it minimizes the approximation error as seen through the sketch $Y^T$,
\begin{equation}
    \label{eq:problem_II}
    \Arh{\GN} = P_{B,Y} A = \arg\min_{\Span{\Arh{}} \subseteq \Span{B}} \fnorm{Y^T(A - \Arh{})}.
\end{equation}
Indeed, writing $\Arh{} = QN$ with $Q$ any full-rank basis of $\Span{B}$, the objective becomes $\fnorm{Y^TA - (Y^TQ) N}$, whose least squares solution is $N = (Y^TQ)^\dag Y^TA$, so that the minimizer is $Q(Y^TQ)^\dag Y^TA = P_{B,Y}A$. We refer to \cref{eq:problem_II} as Problem~(II): going single-pass replaces the true Frobenius norm of Problem~(I) by its sketched counterpart, and turns the orthogonal projector $P_B$ into the oblique projector $P_{B,Y}$. We also note the interpolatory property $Y^T \Arh{\GN} X = Y^T A X$: the GN approximation reproduces the core sketch exactly, since $Y^T \Arh{\GN} X = (Y^TB)(Y^TB)^\dag (Y^TB) = Y^TB = Y^TAX$.

\begin{remark}[The dimension $\ldim$]
    \label{rq:ldim}
    The sketching dimension $\rdim + \ldim$ of $Y^T$ must embed the $\rdim$-dimensional range of $AX$, and is best taken as a small multiple of $\rdim$ \cite{MartinssonRandomizednumericallinear2020}, that is $\ldim = c\rdim$ with $c$ ranging from $0.5$, as advised in \cite{NakatsukasaFaststablerandomized2020}, to $2$ or $4$ for a smaller distortion, given that $\eps^2 \approx \rdim / (\rdim + \ldim)$. With the oversampling of \cref{rq:oversampling}, $\rdim + \ldim$ must embed a subspace of dimension $\rov$, and the choice $\ldim = c \rdim$ remains relevant since $\oversa$ is a small constant. Flops for operations in the dimensions $\rdim$, $\rov$ and $\rdim + \ldim$ are all counted by referring to $\rdim$.
\end{remark}

Note that the HMT approximation of \cref{eq:HMT} is a particular case of the GN model of \cref{eq:GN}. Indeed, if we take $Y = B = AX$ and write the QR decomposition $B = QR$ in \cref{eq:GN}, then
\begin{align}
    \Arh{\GN, Y = B} & = AX(Y^TAX)^\dag Y^TA = QR \left((QR)^T QR\right)^\dag (QR)^T A \nonumber \\
    & = Q R (R^T R)^{-1} R^{T} Q^T A = Q R R^{-1} R^{-T} R^{T} Q^T A = QQ^TA =
    \Arh{\HMT},
\end{align}
using that $Q^TQ = I$ and that $R$ is invertible when $AX$ has full column rank.
In this case, $P_{B,Y} = P_{B,B}$ becomes an orthogonal projector onto the range of $B = AX$, as mentioned in the previous section. 

In the GN approximation, a potential source of instability is the pseudo-inverse $(Y^TAX)^\dag$, and two evaluations of \cref{eq:GN} have been proposed.
\begin{itemize}
    \item \cite{TroppPracticalSketchingAlgorithms2017} computes an $\ell_2$-orthonormal basis $AX = QR$, solves the least squares problem $(Y^TQ)^\dag (Y^TA)$ and uses $\Arh{\GN} = Q ((Y^TQ)^\dag (Y^TA))$, for a cost of $\costappAsingle + 2 m \rdim^2 + 2 n \rdim^2 + 2 m \rdim \zeta + \bigO(\rdim^3)$ flops, dominated by the orthonormalization in the large dimension $m$ and the least squares solve with $n$ right-hand sides.
    \item \cite{NakatsukasaFaststablerandomized2020} computes $Y^TAX = QR$ and uses $\Arh{\GN} = ((AX) R^{-1}) (Q^T (Y^TA))$, which defers all the orthogonalization to the small sketch and costs
    \begin{equation}
        \label{eq:costGN}
        \CArh{\GN} = \costappAsingle + 2 n \rdim \zeta + \bigO(\rdim^3)
    \end{equation}
    flops. This evaluation is stable provided the core matrix $(Y^TAX)^\dag = R^{-1} Q^T$ is never formed explicitly: a product $\Arh{\GN} x$ is computed as $AX (R^{-1} (Q^T (Y^TA x)))$, in this order, for $2 \ldim n + \bigO(\rdim^2)$ flops more than with the two-factor form \cref{eq:Arh_eq_BC}, the term $2 \ldim n$ being due to the $\rdim + \ldim$ rows of $Y^TA$. We give the implementation in \cref{alg:GN}.
\end{itemize}

\begin{algorithm}[!htbp]
    \caption{Generalized Nyström (GN) low-rank approximation from \cite{NakatsukasaFaststablerandomized2020}}
    \label{alg:GN}
    \begin{algorithmic}[1]
        \Require $A \in \Rnm{m}{n}$, a test matrix $X \in \Rnm{n}{r}$ and a sketching matrix $Y^T \in \Rnm{(\rdim + \ldim)}{m}$.
        \Ensure A low-rank approximation $\Arh{\GN} = AX (Y^T AX)^\dag Y^TA = ((AX) R^{-1}) (Q^T (Y^TA))$.
        \State Compute $AX \in \Rnm{m}{r}$ and $Y^TA \in \Rnm{(\rdim + \ldim)}{n}$.
        \State Compute $(Y^T A)X \in \Rnm{(\rdim + \ldim)}{\rdim}$.
        \State Orthogonalize $Y^T (AX) = QR$.
    \end{algorithmic}
\end{algorithm}

\subsection{Sketch-orthonormal bases}
\label{sec:rand_orthog}

The methods of this work replace the $\ell_2$-orthonormal bases of HMT and GN by bases that are orthonormal only through a sketch. This notion rests on subspace embeddings.
\begin{definition}[Subspace Embedding from \cite{Sarlos2006ImprovedApproximationAlgorithms}.]
\label{def:LRA_subspacembedd}
Let $\mathcal{W}$ be an $r$-dimensional subspace of $\mathbb{R}^m$. A matrix $Y^T \in \mathbb{R}^{(\rdim+\ldim) \times m}$ is an $\varepsilon$-subspace embedding (or $\eps$-embedding) for $\mathcal{W}$ with $\varepsilon \in (0,1)$ if for all $x \in \mathcal{W}$: 
    \begin{equation}
    (1-\varepsilon)\|x\| \leq \|Y^T x\| \leq (1+\varepsilon)\|x\|.
    \label{eq:LRA_embeddprop}
\end{equation}
\end{definition}
We state the embedding property on the norms. The convention on the squared norms, $(1-\varepsilon')\|x\|^2 \leq \|Y^T x\|^2 \leq (1+\varepsilon')\|x\|^2$, is also common, and corresponds to $\varepsilon' \approx 2 \varepsilon$ when $\varepsilon$ is small. Equivalently, \cref{eq:LRA_embeddprop} states that the singular values of $Y^TU$ lie in $[1-\varepsilon, 1+\varepsilon]$ for any orthonormal basis $U$ of $\mathcal{W}$. For a Gaussian matrix $Y^T$ scaled by $1/\sqrt{\rdim + \ldim}$, these singular values concentrate in the interval of center $1$ and radius $\sqrt{\rdim/(\rdim+\ldim)}$ \cite{Vershynin2018HighDimensionalProbability}, hence the estimate
\begin{equation}
    \label{eq:eps_estimate}
    \varepsilon \approx \sqrt{\frac{\rdim}{\rdim + \ldim}},
\end{equation}
which we also use for the Sparse Sign matrices introduced below, as we observe the same behavior for them numerically.
Subspace embeddings are also referred to as sketching matrices in the following. We consider here that $Y^T$ is a Sparse Sign matrix of parameter $\zeta$; see e.g. \cite{MartinssonRandomizednumericallinear2020,Cohen2015NearlyTightOblivious}. This means that it has $\zeta \approx 4$ non-zeros per column, which are $\pm 1 / \sqrt{\zeta}$ with the signs and their positions drawn at random. This normalization makes $Y^T$ isotropic, that is
\begin{equation}
    \label{eq:isotropy}
    \Expect \left[ Y Y^T \right] = I_m, \quad \text{equivalently} \quad \Expect \normsq{Y^T x} = \normsq{x} \; \text{ for all } x \in \Rn{m},
\end{equation}
a property shared by the standard oblivious embeddings, including Gaussian matrices scaled by $1/\sqrt{\rdim + \ldim}$ and the SRHT. We use it in \cref{thm:soGN_isotropic}.

Sketching matrices offer the possibility of computing randomized QR factorization of a matrix $W \in \Rnm{m}{r}$, that is 
\begin{equation}
    W = QR \quad \text{with $(Y^TQ)^T (Y^TQ) = I_r$}.
\end{equation}
We say that $Q$ is sketch-orthonormal, as its sketch is $\ell_2$-orthonormal. The matrix $R \in \Rnm{r}{r}$ is upper-triangular. 
Practical methods to compute sketch-orthonormal QR factorization include Randomized Gram-Schmidt (RGS) from \cite{BalabanovRandomizedGramSchmidt2022}, RCholeskyQR methods from \cite{Balabanov2021RandomizedblockGram,Balabanov2022RandomizedCholeskyQR,Higgins2023AnalysisRandomizedHouseholder} or Randomized Householder QR \cite{Grigori2024RandomizedHouseholderQR}. 
The reason for a randomized QR factorization to be relevant is that the factor $Q$ is actually well-conditioned while being faster to compute than if it had to be orthonormal using CGS, MGS, CGS2 or Householder QR for instance. Indeed, we have the following result. 
\begin{corollary}[From \cite{Gilbert2012SketchedSVDRecovering}; see also \cite{BalabanovRandomizedGramSchmidt2022}]
    \label{corr:svals_subspaceembedd}
    Given $Y^T$ an $\eps$-embedding for $\Span{Q}$ with $Q \in \Rnm{m}{r}$, it holds that
    \begin{equation}
        \label{eq:LRA_sigma_eps}
        \frac{1}{1+\eps} \sigma_{\min}(Y^T Q) \leq \sigma_{\min}(Q) \leq \sigma_{\max}(Q) \leq  \frac{1}{1-\eps} \sigma_{\max}(Y^T Q),
    \end{equation}
    where $\sigma_{\min}$ and $\sigma_{\max}$ denote the minimum and maximum singular values, respectively. 
\end{corollary}
Using \cref{eq:LRA_sigma_eps} gives
\begin{equation}
    \label{eq:LRA_condQ_eps}
    \kappa(Q) = \frac{\sigma_{\max} (Q)}{\sigma_{\min} (Q)} \leq \frac{1+\eps}{1-\eps} \, \kappa(Y^T Q).
\end{equation}
This shows that the condition number of $Q$ is controlled by the condition number of its sketch $Y^T Q$. When $Q$ is sketch-orthonormal we have $\kappa(Y^T Q) = 1$, which yields $\kappa(Q) \leq \frac{1+\eps}{1-\eps}$, a constant that does not depend on the conditioning of $W$: with the estimate \cref{eq:eps_estimate}, it is about $10$ for $\ldim = 0.5\rdim$ and about $4$ for $\ldim = 2\rdim$.

Concerning the performance of sketch-orthonormalization procedures, the method RGS requires half the flops of CGS when not accounting for sketching operations, while having the stability of MGS and most importantly a smaller communication cost than MGS \cite{BalabanovRandomizedGramSchmidt2022}. The method RCholeskyQR is even faster than MGS as it is very rich in BLAS3 operations, however, it requires $W$ to be not too ill-conditioned to begin with \cite{Balabanov2021RandomizedblockGram,Higgins2023AnalysisRandomizedHouseholder}.  We associate to both these methods an arithmetic cost of 
\begin{equation}
    C_{\rm sketch-orthonormalize} = m \rdim^2 + 2 \zeta m \rdim + \bigO(\rdim^3)
\end{equation}
when used to sketch-orthonormalize a matrix $W \in \Rnm{m}{\rdim}$. The term $mr^2$ accounts for updating the basis in the large dimension $m$, the $2 mr \zeta$ accounts for sketching operations using a Sparse Sign matrix of parameter $\zeta$, and the lower order term $\bigO(\rdim^3)$ accounts for the operations in the small sketch dimension.

\begin{remark}[The choice of basis as a guiding thread]
    \label{rq:guiding_thread}
    In both Problem~(I) \cref{eq:problem_I} and Problem~(II) \cref{eq:problem_II}, the solution depends on the sample only through $\Span{B}$: for any factorization $B = QR$ with $R$ invertible, the factor $R$ cancels from the projectors $P_B = Q(Q^TQ)^\dag Q^T$ and $P_{B,Y} = Q(Y^TQ)^\dag Y^T$. The choice of the basis $Q$ is therefore purely computational, and the central question addressed in this work is: \emph{which basis of $\Span{B}$ leads to the most efficient and stable computation?} HMT and GN answer with an $\ell_2$-orthonormal basis, of $B$ and of the small sketch $Y^TB$, respectively. In the following sections, we answer with a \emph{sketch-orthonormal} basis of $B$, computed by the procedures above: this yields the soHMT method for Problem~(I) in \cref{sec:soHMT}, the soGN method for Problem~(II) in \cref{sec:soGN}, and a sketch-orthonormal SVD of the resulting approximations in \cref{sec:YYtSVD}.
\end{remark}

\section{soHMT: double-pass approximation in a sketch-orthonormal basis}
\label{sec:soHMT}

We start with the double-pass setting of Problem~(I), in which the approximation $P_BA$ is fixed by the sample and only the basis used to compute it remains to be chosen. HMT computes an $\ell_2$-orthonormal basis of $B = AX$; we compute a sketch-orthonormal one instead, which is cheaper and requires fewer synchronizations, and show that the orthogonal projector $P_B$ can still be applied exactly, and stably. This setting requires the least machinery, and prepares the single-pass case of \cref{sec:soGN}.

\subsection{Problem~(I) in a sketch-orthonormal basis}

Following the guiding thread of \cref{rq:guiding_thread}, we solve Problem~(I) of \cref{eq:problem_I} with a basis of $\Span{B}$ that is cheaper to compute than an $\ell_2$-orthonormal one. Given $A \in \Rnm{m}{n}$ and a random test matrix $X \in \Rnm{n}{\rdim}$, we propose to compute a sketch-orthonormal basis $Q \in \Rnm{m}{\rdim}$ for $B = AX$, and then use
\begin{equation}
    \label{eqn:soHMT}
    \Arh{\soHMT} \coloneqq Q (Q^T Q)^\dag Q^T A.
\end{equation} 
We call this approach \emph{soHMT} for ``sketch-orthonormal HMT'', where sketch-orthonormal refers to the sketch-orthonormalization of $AX$. To compute the factor $(Q^T Q)^\dag$, we use the Cholesky factorization of the symmetric positive definite matrix $Q^TQ \in \Rnm{\rdim}{\rdim}$, that is:
\begin{equation}
    \label{eq:choleskyQtQ}
    Q^TQ = LL^T,
\end{equation}
where $L \in \Rnm{\rdim}{\rdim}$ is a lower triangular matrix; see \cite[Section 4.2]{Golub2013Matrixcomputations} for more details on the Cholesky factorization. The Gram matrix $Q^TQ$ is positive definite when $Q$ is of full rank, which is assumed to be the case since its range is that of $AX$. Then, when computing a matrix-matrix product between $\Arh{\soHMT}$ and a given $W$, we proceed with $\Arh{\soHMT} W = Q(L^{-T}(L^{-1}(Q^TA \times W)))$, where efficient triangular solvers can be used to compute $L^{-1}(Q^TA \times W)$ and $L^{-T}(L^{-1}(Q^TA \times W))$.  

To sketch-orthonormalize the columns of $AX$, an $\epsilon$-embedding for 
$ \Span{AX}$ is required. We note it $Y^T \in \Rnm{(\rdim + \ldim)}{m}$ for consistency with the $Y$ matrix in the Generalized Nyström method \cref{alg:GN} and following work in \cref{sec:soGN}. 
The parameter $\ldim$ should be large enough to make $Y^T$ a subspace-embedding, which theoretically depends on the random embedding considered. In practice, it follows the discussion in \cref{rq:ldim}, that is $\ldim = c \rdim$ with $c$ a small constant to properly embed the range of $AX$ which is of dimension $\rdim$.

We outline the method in \cref{alg:soHMT}. Since $Q$ is well-conditioned as a sketch-orthonormal matrix, computing its Cholesky factorization is relatively stable in a finite precision setting, as it depends on $\kappa(Q)$.
\begin{algorithm}[!htbp]
    \caption{soHMT low-rank approximation}
    \label{alg:soHMT}
    \begin{algorithmic}[1]
        \Require $A \in \Rnm{m}{n}$, a test matrix $X \in \Rnm{n}{r}$ and a sketching matrix $Y^T \in \Rnm{(\rdim + \ldim)}{m}$.
        \Ensure A low-rank approximation $\Arh{\soHMT} = Q (LL^T)^{-1} Q^T A$.
        \State Compute $AX \in \Rnm{m}{r}$
        \State Sketch-orthogonalize $AX$ and obtain $AX = QR$ with $Q \in \Rnm{m}{r}$ being $Y^T$-orthonormal. 
        \State Compute the Cholesky factorization $Q^TQ = LL^T \in \Rnm{\rdim}{\rdim}$.
        \State Compute $Q^TA \in \Rnm{r}{n}$.
    \end{algorithmic}
\end{algorithm}

\subsection{Accuracy, cost, and robustness to a loss of orthogonality}

Since $\Arh{\soHMT} =  Q (Q^TQ)^\dag Q^T A = P_Q A$  is still the orthogonal projection of $A$ onto the range of $AX$ even though $Q$ is no longer orthonormal as in HMT, its error as a low-rank approximation is exactly the same as $\EArh{\HMT}$ from \cref{eq:HMT} for a given $X$:
\begin{align}
    E_{\rm soHMT} & = A - \Arh{\soHMT} \nonumber \\ 
    & = A - Q(Q^TQ)^\dag Q^T A \quad && \text{with $AX  \stackrel{Y^T}{=} QR$, from a sketch-orthogonalization} \nonumber \\
    & = A - \widetilde{Q} \widetilde{R} (\widetilde{R}^T \widetilde{Q}^T \widetilde{Q} \widetilde{R})^\dag \widetilde{R}^T \widetilde{Q}^T A \quad && \text{with $Q \stackrel{\ell_2}{=} \widetilde{Q} \widetilde{R}$, computing a $\ell_2$-orthogonalization} \nonumber \\
    & = A - \widetilde{Q} \widetilde{Q}^T A \quad && \text{with $AX \stackrel{\ell_2}{=} \widetilde{Q} \hat{R}$, noting $\hat{R} = \widetilde{R} R$} \nonumber \\ 
    & = E_{\rm HMT}  \label{eq:soHMTerr_HMT}
\end{align}
This means that existing results on HMT can be directly applied, such as \cref{thm:avg-frob-error-gauss}. \Cref{fig:same_errors_doublepass} in \cref{app:figures} confirms that HMT, soHMT and pHMT return the same error, close to the optimal one, for matrices with polynomially and exponentially decaying singular values.

The advantages of soHMT over HMT come from the sketch-orthonormalization of $AX$, which is faster than a deterministic QR factorization, requires less communication, and can even be more stable. The arithmetic cost of soHMT consists of $\costAX$ flops for $AX$, $m\rdim^2 + 2m\rdim\zeta + \bigO(\rdim^3)$ for the sketch-orthonormalization with RGS \cite{BalabanovRandomizedGramSchmidt2022}, RCholeskyQR \cite{Balabanov2021RandomizedblockGram} or RHQR \cite{Grigori2024RandomizedHouseholderQR}, $m\rdim^2$ for the Gram matrix $Q^TQ$, $\bigO(\rdim^3)$ for its Cholesky factorization, and $\costQtA$ for $Q^TA$, that is
\begin{equation}
    \label{eq:costsoHMT}
    \CArh{\soHMT} = \costappAdouble + 2 m \rdim^2 + 2 mr \zeta + \bigO(\rdim^3).
\end{equation}
This matches $\CArh{\HMT}$ from \cref{eq:costHMT} up to the sketching term $2 mr \zeta$ when CGS or MGS is used in HMT, and is smaller when HMT uses re-orthogonalization or Householder QR, as is often required for accuracy. Moreover, the terms in $m \rdim^2$ come from sketch-orthonormalization processes that require far fewer synchronizations than MGS or Householder QR, and from the BLAS3 product $Q^TQ$. Another important property of soHMT is that a loss of (sketch) orthonormality of $Q$ is much less of a problem than in HMT, since soHMT uses the full expression of the orthogonal projector $P_Q = Q(Q^TQ)^\dag Q^T$ instead of $QQ^T$.

This robustness can be quantified. In finite precision, a sketch-orthonormalization process returns a basis $Q$ whose sketch $S = Y^TQ$ is orthonormal only up to some level, and it is this level that controls the conditioning of $Q$, hence the quality of the Cholesky factorization in \cref{eq:choleskyQtQ}.
\begin{lemma}[Conditioning under loss of sketch-orthonormality]
    \label[lemma]{lem:cond_loss_sketchortho}
    Let $Y^T$ be an $\eps$-embedding for $\Span{Q}$ with $\eps < 1$, and suppose that the computed basis $Q \in \Rnm{m}{\rdim}$ satisfies $\enorm{I_\rdim - S^TS} \leq \delta_S < 1$ with $S = Y^TQ$. Then
    \begin{equation}
        \label{eq:cond_loss_sketchortho}
        \kappa(Q) \leq \frac{1+\eps}{1-\eps} \sqrt{\frac{1+\delta_S}{1-\delta_S}}
        \quad \text{and} \quad
        \kappa(Q^TQ) \leq \left(\frac{1+\eps}{1-\eps}\right)^2 \frac{1+\delta_S}{1-\delta_S}.
    \end{equation}
\end{lemma}
\begin{proof}
    The eigenvalues of $S^TS$ are the squared singular values of $S$, and lie in $[1-\delta_S, 1+\delta_S]$ by assumption. \Cref{corr:svals_subspaceembedd} then gives $\sigma_{\max}(Q) \leq \sigma_{\max}(S)/(1-\eps) \leq \sqrt{1+\delta_S}/(1-\eps)$ and $\sigma_{\min}(Q) \geq \sigma_{\min}(S)/(1+\eps) \geq \sqrt{1-\delta_S}/(1+\eps)$. Taking the ratio yields \cref{eq:cond_loss_sketchortho}, and $\kappa(Q^TQ) = \kappa(Q)^2$.
\end{proof}
The consequence for soHMT is twofold. First, the Cholesky factorization of $Q^TQ$ is guaranteed to run to completion, and to be stable, as long as the right-hand side of \cref{eq:cond_loss_sketchortho} stays well below $1/u$ with $u$ the unit roundoff \cite[Chapter 10]{Higham2002Accuracystabilitynumerical}; a loss of sketch-orthonormality up to $\delta_S$ close to $1$ is therefore tolerable. Second, and more importantly, the quantity that degrades the approximation is not the same in soHMT as in HMT. The HMT approximation uses $QQ^T$, which is the orthogonal projector only when $Q$ is exactly orthonormal: an $\ell_2$-orthogonalization returning $\enorm{I - Q^TQ} \leq \delta_Q$ perturbs the projector by $\bigO(\delta_Q)$, and the low-rank approximation error inherits this perturbation. The soHMT approximation instead uses $Q(Q^TQ)^\dag Q^T$, which is the exact orthogonal projector onto $\Span{Q}$ for any full-rank basis, so that a loss of (sketch) orthonormality only enters through the accuracy of the Cholesky solve, itself governed by $\kappa(Q)$ as bounded above. This is what \cref{fig:stability} shows numerically: the soHMT error remains within a small factor of the optimal one over the whole range of $\kappa(AX)$, whereas the HMT error grows with the loss of orthogonality of its basis. The experiment also shows that the sketch-orthonormality of the computed basis degrades like $u\,\kappa(AX)$, so that \cref{lem:cond_loss_sketchortho} only applies up to $\kappa(AX) \approx 10^{15}$, while $\kappa(Q)$ remains bounded over the whole range.

To apply $\Arh{\soHMT}$ to a vector $x$, we compute $Q((LL^T)^{-1}(Q^TA x))$ in this order for $2r(m+n) + 2r^2$ flops with forward and backward substitutions for the triangular solvers, which is slightly more than $2\rdim(m+n)$ from \cref{eq:Arh_eq_BC} but still affordable when $\rdim \ll m,n$. The memory cost of having to store $L \in \Rnm{\rdim}{\rdim}$ is also negligible.

\subsection{Sketch-orthonormalization as a preconditioner: pHMT}
The $\ell_2$-orthonormality can be recovered within soHMT, following the idea of RCholeskyQR2 \cite{Balabanov2021RandomizedblockGram,Balabanov2022RandomizedCholeskyQR}. Since the sketch-orthonormal basis $Q$ is well-conditioned, it can be orthonormalized by Cholesky QR, one of the fastest orthogonalization procedures, which is stable on well-conditioned input. The soHMT algorithm already contains this procedure up to its last step: writing the QR decomposition $Q = UL^T$, we have $Q^TQ = LL^T$, so that $U = QL^{-T}$ is orthonormal and $UU^TA = \Arh{\HMT}$. Sketch-orthonormalization thus acts as a preconditioner for HMT, turning $AX$ into the well-conditioned basis $Q$ on which Cholesky QR can be used. Since this basis is postprocessed, it can be computed by the fast RCholeskyQR algorithm, which sketches $AX$, orthonormalizes the small sketch, and obtains $Q$ by a triangular solve. We call the resulting method \emph{pHMT}, summarized in \cref{alg:preco-HMT}. Note that pHMT thus coincides with the HMT method in which the QR factorization of $AX$ is computed by RCholeskyQR2 \cite{Balabanov2022RandomizedCholeskyQR}: it is an instantiation rather than a new method, and we use it in this work as a bridge between soHMT and HMT and as a baseline in the numerical experiments.
\begin{algorithm}[!htbp]
    \caption{pHMT: HMT low-rank approximation preconditioned by sketch-orthonormality}
    \label{alg:preco-HMT}
    \begin{algorithmic}[1]
        \Require $A \in \Rnm{m}{n}$, a test matrix $X \in \Rnm{n}{r}$ and a sketching matrix $Y^T \in \Rnm{(\rdim + \ldim)}{m}$.
        \Ensure A low-rank approximation $\Arh{\HMT} = U U^T A$ with $U$ orthogonal.
        \State Compute $AX \in \Rnm{m}{r}$
        \State Sketch-orthogonalize $AX$ (with e.g. RCholeskyQR) and obtain $AX = QR$ with $Q \in \Rnm{m}{r}$ being $Y^T$-orthonormal. 
        \State Compute the Cholesky factorization $Q^TQ = LL^T \in \Rnm{\rdim}{\rdim}$ and obtain $U = Q L^{-T}$ by backward substitution. 
        \State Compute $U^TA \in \Rnm{r}{n}$.
    \end{algorithmic}
\end{algorithm}
The cost of pHMT is
\begin{equation}
    \CArh{\rm pHMT} = \costappAdouble + 3 m \rdim^2 + 2 m \rdim \zeta + \bigO(\rdim^3),
\end{equation}
that of soHMT in \cref{eq:costsoHMT} plus $m \rdim^2$ flops for the triangular solve $U = QL^{-T}$, all the terms in $m \rdim^2$ being associated with efficient kernels, namely triangular solves and the product $Q^TQ$. Compared with HMT, pHMT adds $m \rdim^2$ flops when HMT does not re-orthogonalize, and is cheaper otherwise; in practice it can run faster than HMT even with MGS, thanks to BLAS3 operations, as seen in \cref{fig:double_pass_speed-up}. In contrast with pHMT, soHMT can use either stable sketch-orthonormalization processes such as rCGS2 and RGS, or fast ones such as RCholeskyQR, while recovering stability through the full projector.

\section{soGN: single-pass approximation in a sketch-orthonormal basis}
\label{sec:soGN}
We now turn to the single-pass setting of Problem~(II), in which $A$ is accessed only once, through the sketches $AX$ and $Y^TA$. GN answers this problem with an $\ell_2$-orthonormal basis of the small core sketch $Y^TAX$, which makes it fast but leaves the potentially ill-conditioned factor $R^{-1}$ in the large dimension. A sketch-orthonormal basis of $AX$ removes this factor altogether and, as we show in \cref{sec:YYtSVD}, it is also what makes a single-pass SVD of the approximation possible.

\subsection{Problem~(II) in a sketch-orthonormal basis}

Recall the GN approximation $\Arh{\GN} = AX(Y^TAX)^\dag Y^TA$ of \cref{eq:GN}, with a test matrix $X \in \Rnm{n}{\rdim}$ and a sketching matrix $Y^T \in \Rnm{(\rdim + \ldim)}{m}$.

\begin{figure}[!ht]
\centering
\resizebox{0.4\textwidth}{!}{%
\begin{circuitikz}
\tikzstyle{every node}=[font=\LARGE]
\draw  (1.25,12.25) rectangle (6.25,6);
\draw  (7.5,12.25) rectangle (8.75,6);
\draw  (11.25,12.25) rectangle (16.25,10.5);
\node [font=\LARGE] at (3.75,9) {$\Arh{\soGN}$};
\node [font=\LARGE] at (6.75,9) {=};
\node [font=\LARGE] at (8,9) {$Q$};
\node [font=\LARGE] at (13.75,11.5) {$Y^TA$};
\node [font=\LARGE] at (8,12.75) {$\perp^{Y^T}$};
\draw  (9.25,12.25) rectangle (10.5,10.5);
\node [font=\LARGE] at (10,12.75) {$\perp$};
\node [font=\LARGE] at (10,11.25) {$S^T$};
\end{circuitikz}
}%
\caption{The soGN low-rank approximation}
\label{fig:soGN}
\end{figure}
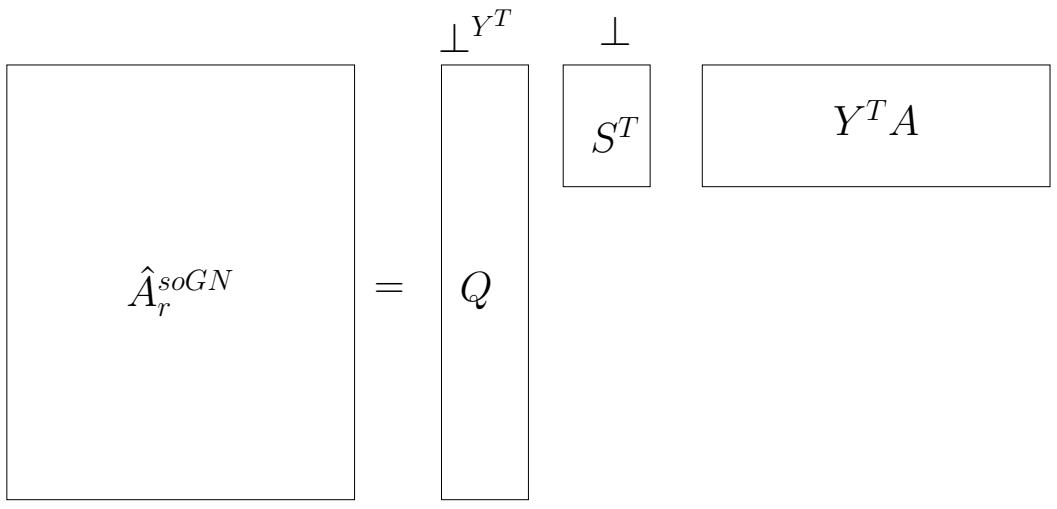

Here, following the guiding thread of \cref{rq:guiding_thread}, we solve the sketched Problem~(II) of \cref{eq:problem_II} with a sketch-orthonormal basis, which yields a novel expression of the GN approximation. We compute a $Y^T$-orthogonal basis for $AX$, satisfying $AX = QR$ and $Y^T AX = SR$. This means that $Q \in \Rnm{m}{\rdim}$ is $Y^T$-orthonormal, and $S \in \Rnm{(\rdim + \ldim)}{\rdim}$ is $\ell_2$-orthonormal. Moreover, if we assume that $AX$ is full rank then $R \in \Rnm{\rdim}{\rdim}$ is nonsingular. This results in:
\begin{align}
    \label{eq:soGN}
    \Arh{\soGN} &  = AX(Y^TAX)^\dag Y^T A = QR (SR)^\dag Y^T A = Q R R^{-1} S^T Y^T A  \nonumber \\
    & = Q S^T (Y^T A).
\end{align}
We call the approximation of \cref{eq:soGN} the \emph{sketch-orthonormal generalized Nyström} approximation, or soGN. The method is given in \cref{alg:soGN} and the factorization is illustrated in \cref{fig:soGN}.

As mentioned in \cref{sec:intro_GN}, one of the challenges of the GN approximation is the potentially ill-conditioned pseudo-inverse $(Y^TAX)^\dag$. The soGN approximation instead computes an $\ell_2$-orthonormal factorization $Y^TAX = SR$ by means of the sketch-orthonormalization procedures of \cref{sec:rand_orthog}, such as RGS \cite{BalabanovRandomizedGramSchmidt2022} or RHQR \cite{Grigori2024RandomizedHouseholderQR}, which guarantee that $S$ is numerically orthonormal and that $Q$ is well-conditioned. The factor $R$ then cancels, and only the well-conditioned matrices $Q$ and $S$ remain, alongside $Y^TA$, which is inherent to GN.
\begin{remark}[Singular $R$]
    The matrix $R$ is nonsingular when $AX$ has full rank, which holds with high probability when $A$ has a rank larger than $r$ \cite{HalkoFindingStructureRandomness2011}; a rank-deficient $AX$ means that the target rank $r$ is too large. The rank of $R$ can be monitored through its SVD, which is affordable, by discarding the singular values below a threshold as in the stabilized GN of \cite{NakatsukasaFaststablerandomized2020}, or through a (strong) rank revealing QR factorization of $AX$ computed on its sketch \cite{Grigori2025Randomizedstrongrank,Balabanov2022RandomizedCholeskyQR}; see also \cite{Duersch2017RandomizedQRColumn,Xiao2017FastParallelRandomized,Martinsson2017HouseholderQRFactorization}.
\end{remark}

We compare soGN with the two evaluations of $\Arh{\GN}$ of \cref{sec:intro_GN}. The evaluation $\Arh{\GN} = Q ((Y^TQ)^\dag (Y^TA))$ of \cite{TroppPracticalSketchingAlgorithms2017} requires an $\ell_2$-orthonormal basis of $AX$, which is more expensive than a sketch-orthonormal one, and a least squares solve with $n$ right-hand sides. The evaluation $\Arh{\GN} = (AX R^{-1})(Q^T (Y^TA))$ of \cite{NakatsukasaFaststablerandomized2020} is the fastest, as it defers the orthogonalization to the small sketch, but it works with the potentially ill-conditioned $AX$ and $R^{-1}$, and the order in which the factors are multiplied is crucial: forming the core matrix $R^{-1}Q^T$ explicitly gives catastrophic results \cite{NakatsukasaFaststablerandomized2020}. In contrast, soGN makes the evaluation order irrelevant, and leaves free the choice of the sketch-orthonormalization procedure, between more stable and more efficient ones.

Our soGN method is in fact equivalent to the GN evaluation of \cite{NakatsukasaFaststablerandomized2020} when RCholeskyQR is used to sketch-orthonormalize $AX$: RCholeskyQR computes the QR factorization $Y^TAX = SR$ of the sketch and sets $Q = AXR^{-1}$, so that
\begin{equation}
    \Arh{\GN} = (AX \cdot R^{-1})(S^T (Y^TA)) = Q S^T (Y^TA) = \Arh{\soGN}.
\end{equation}
RCholeskyQR computes $R$ at once, without accounting for the rounding errors accumulated in the columns of $Q$ as an iterative process such as RGS does, and its analyses \cite{Balabanov2022RandomizedCholeskyQR,Higgins2023AnalysisRandomizedHouseholder} require $AX$ to be numerically of full rank, which can be challenged in ill-conditioned scenarios. The soGN approximation thus offers a middle ground between stability and efficiency: it is more expensive than GN as evaluated in \cite{NakatsukasaFaststablerandomized2020}, but can incorporate more stable sketch-orthogonalization processes.

\begin{remark}[Full oblique projector]
    \label{rq:soGN_full}
    The form $Q S^T (Y^TA)$ of \cref{eq:soGN} relies on $S^TS = I$. In finite precision, a sketch-orthonormalization procedure returns a sketch $S$ that is orthonormal only up to some level, and this loss of orthonormality enters the error of $Q S^T (Y^TA)$ directly. For RCholeskyQR, $S$ is the orthonormal factor of a Householder QR factorization of the sketch $Y^TAX$, orthonormal to machine precision, so that $Q S^T (Y^TA)$ is exactly the stable evaluation of GN. For procedures such as RGS, in which $S$ is the computed sketch of $Q$, we use instead the full oblique projector
    \begin{equation}
        \label{eq:soGN_full}
        \Arh{\soGN} = Q S^\dag (Y^TA) = Q (S^TS)^{-1} S^T (Y^TA),
    \end{equation}
    which is the same matrix in exact arithmetic, and the single-pass counterpart of the full orthogonal projector of soHMT: $P_{B,Y} = Q (Y^TQ)^\dag Y^T$ for any full-rank basis $Q$ of $\Span{B}$. Computing $S^\dag$ through a QR factorization of the small matrix $S$ costs $\bigO(\rdim^3)$ flops, and a product $\Arh{\soGN} x$ requires $\bigO(\rdim^2)$ additional flops. \Cref{fig:stability} shows that this form makes soGN as accurate as stable GN whatever the sketch-orthonormalization procedure. The constructions of \cref{sec:YYtSVD} apply verbatim with $S^T$ replaced by $S^\dag$.
\end{remark}

\begin{algorithm}[!htbp]
    \caption{Sketch-orthonormal generalized Nyström (soGN) low-rank approximation}
    \label{alg:soGN}
    \begin{algorithmic}[1]
        \Require $A \in \Rnm{m}{n}$, a test matrix $X \in \Rnm{n}{r}$ and a sketching matrix $Y^T \in \Rnm{(\rdim + \ldim)}{m}$.
        \Ensure A low-rank approximation $\Arh{\soGN} = AX (Y^T AX)^\dag Y^TA = Q S^T Y^T A$.
        \State Compute $AX \in \Rnm{m}{r}$ 
        \State Sketch-orthonormalize the columns of $AX$ using the embedding $Y^T$ to obtain $AX = QR$ with $Q$ sketch-orthonormal. The orthonormal matrix $S = Y^TQ$ is available as a by-product of this step.
        \State Compute $Y^TA$. 
    \end{algorithmic}
\end{algorithm}

\subsection{Error bounds in terms of the embedding distortion}

Since the soGN approximation \cref{eq:soGN} is mathematically equivalent to the GN approximation \cref{eq:GN}, the error bound of \cite[Theorem 3.2]{NakatsukasaFaststablerandomized2020} applies to it. The sketch-orthonormal writing \cref{eq:soGN} leads, however, to a different bound, in which the quality of the embedding $Y^T$ appears explicitly through its distortion $\eps$. The proof is based on the proofs of \cite[Theorem 3.2]{NakatsukasaFaststablerandomized2020} and \cite[Theorem 4.3]{TroppPracticalSketchingAlgorithms2017}. It also uses the fact that for any full-rank basis $Q$ of $\Span{AX}$, orthonormal or not, the matrix $P_{\rm HMT} \coloneqq Q(Q^TQ)^\dag Q^T$ is the orthogonal projector onto $\Span{AX}$, so that $(I - P_{\rm HMT})A = \EArh{\HMT}$.

\begin{theorem}[soGN error for Gaussian sketches]\label{thm:soGN}
Let $X \in \Rnm{n}{(\rov)}$ be a standard Gaussian matrix and let $Y^T = \frac{1}{\sqrt{\rdim + \ldim}} G \in \Rnm{(\rdim + \ldim)}{m}$ be a Gaussian sketching matrix, where $G$ is standard Gaussian and $X$, $Y$ are independent. Suppose that $\rank(A) \geq \rov$, that the oversampling factor satisfies $2 \leq \oversa \leq n - \rdim$, and that $\ldim \geq \oversa$. Given $\eps \in (0,1)$, denote by $\mathcal{E}_\eps$ the event that $Y^T$ is an $\eps$-embedding for $\Span{AX}$.
Then the error $\EArh{\soGN} = A - \Arh{\soGN}$ satisfies
\begin{equation}  \label{eq:soGNbound}
 \Expect \left[ \fnorm{\EArh{\soGN}} \,\middle\vert\, \mathcal{E}_\eps \right] \leq  \sqrt{1 +  \frac{1}{(1-\epsilon)^2} \frac{\rov}{\rdim + \ldim} } \sqrt{ \Expect \fnormsq{\EArh{\HMT}}},
\end{equation}
where $\EArh{\HMT}$ satisfies \cref{thm:avg-frob-error-gauss}. For a Gaussian $Y^T$ with $\rdim + \ldim$ rows, the event $\mathcal{E}_\eps$ holds with probability at least $1 - \delta$ for $\eps = \sqrt{(\rov)/(\rdim+\ldim)} + \sqrt{2\log(2/\delta)/(\rdim+\ldim)}$, provided that this value is smaller than $1$; see e.g. \cite[Section~8]{MartinssonRandomizednumericallinear2020} or \cite{Vershynin2018HighDimensionalProbability}.
\end{theorem}
The proof is given in \cref{app:proofs}. It rests on the decomposition $\EArh{\soGN} = \EArh{\HMT} - Q S^T Y^T \EArh{\HMT}$, valid on $\mathcal{E}_\eps$, whose two terms are orthogonal since the second one lies in $\Span{AX}$, so that $\fnormsq{\EArh{\soGN}} = \fnormsq{\EArh{\HMT}} + \fnormsq{Q S^T Y^T \EArh{\HMT}}$. The second term is controlled by the almost-isometry $\fnorm{QB} \leq (1-\eps)^{-1} \fnorm{B}$ of the sketch-orthonormal basis $Q$, valid for any matrix $B$ with $\rov$ rows, and, for a Gaussian $Y^T$, by the independence of $S$ and $Y^TQ_\perp$ conditionally on $X$, where $Q_\perp$ is an orthonormal basis of $\Span{AX}^\perp$; this independence is what yields the factor $(\rov)/(\rdim+\ldim)$.
The bound \cref{eq:soGNbound} 
 makes a direct connection with the $\epsilon$-embedding property and especially the distortion factor $\epsilon$. The quality of the sketching of $AX$ by $Y^T$ is governed by how large the sketching dimension $\rdim + \ldim$ is relative to the $\rov$ dimensional range of $AX$, accounting for oversampling. The ratio $(\rdim + \ldim) / (\rov)$ naturally appears in \cref{eq:soGNbound}. In the randomized embedding literature, the sketching size is usually related to $\epsilon$ by 
\begin{equation}
    \rdim + \ldim = \bigO(\frac{\rov}{\epsilon^2});
\end{equation}
see e.g. \cite{WoodruffComputationalAdvertisingTechniques2014,HalkoFindingStructureRandomness2011,MartinssonRandomizednumericallinear2020,BalabanovRandomizedGramSchmidt2022}. It creates a natural trade-off between accuracy by taking larger $\rdim + \ldim$ to have a smaller corresponding $\epsilon$, and efficiency by having a small sketching dimension $\rdim + \ldim$ to reduce computational cost. 
If we use the approximation $\rdim + \ldim \approx \frac{\rov}{\epsilon^2}$, we can rewrite \cref{eq:soGNbound} with
\begin{equation}
     \Expect \left[ \fnorm{\EArh{\soGN}} \,\middle\vert\, \mathcal{E}_\eps \right] \leq  \sqrt{1 +  \frac{\epsilon^2}{(1-\epsilon)^2}} \sqrt{ \Expect \fnormsq{\EArh{\HMT}}}.
\end{equation}
This shows that the soGN approximation is close to the HMT approximation by a factor $\sqrt{1 + \frac{\epsilon^2}{(1-\epsilon)^2}}$ that decreases with larger sketching size. \Cref{fig:same_errors_singlepass} in \cref{app:figures} illustrates this behavior: GN and soGN return the same error, larger than that of HMT by a factor smaller than $2$.

\begin{remark}[Comparison with the GN bound of \cite{NakatsukasaFaststablerandomized2020}]
    \label{rq:comparison_Nakatsukasa}
    Since $\Arh{\soGN}$ is mathematically equivalent to $\Arh{\GN}$, the unconditional bound $\sqrt{\Expect \fnormsq{\EArh{\GN}}} \leq \sqrt{1 + \frac{\rov}{\ldim - \oversa - 1}} \, \sqrt{\Expect \fnormsq{\EArh{\HMT}}}$ from \cite[Theorem 3.2]{NakatsukasaFaststablerandomized2020} also applies to soGN when $\ldim \geq \oversa + 2$. With the heuristic $\eps \approx \sqrt{(\rov)/(\rdim + \ldim)}$ for Gaussian embeddings, the factor in \cref{eq:soGNbound} is larger than that of \cite{NakatsukasaFaststablerandomized2020}, especially for small sketches: for small $\oversa$ and $\ldim = 0.5\rdim$ we get $\approx 4.6$ against $\approx 1.7$, for $\ldim = 2\rdim$, $\approx 1.7$ against $\approx 1.2$, and for $\ldim = 8 \rdim$, $\approx 1.12$ against $\approx 1.06$. The loss comes from bounding the smallest singular value of the sketch in the worst case, through $\eps$, instead of averaging over $Y^T$. Sharp constants for Gaussian sketches are given in \cite{Epperly2026Sharpanalysissketched}. The interest of \cref{thm:soGN} is therefore not sharper constants. It lies in making the dependence on the embedding distortion $\eps$ explicit, and in a proof that exploits the sketch-orthonormal factorization itself, a mechanism that is reused for the sketch-orthonormal SVD in \cref{sec:YYtSVD}.
\end{remark}

The Gaussian assumption on $Y^T$ in \cref{thm:soGN} is used only through its rotational invariance, for the independence properties of the proof and to invoke \cref{eqn:avg-fnormsq}. It can be dispensed with entirely, at the price of a larger constant, if we only require the sketching matrix to be isotropic in the sense of \cref{eq:isotropy}. This covers the embeddings used in practice, in particular the Sparse Sign matrices of our numerical experiments, for which \cref{thm:soGN} does not apply.
\begin{theorem}[soGN error for isotropic embeddings]\label{thm:soGN_isotropic}
    Let $X \in \Rnm{n}{(\rov)}$ be a test matrix such that $AX$ has full column rank almost surely, and let $Y^T \in \Rnm{(\rdim + \ldim)}{m}$ be an isotropic sketching matrix satisfying \cref{eq:isotropy}, independent of $X$. Given $\eps \in (0,1)$, let $\mathcal{E}_\eps$ be the event that $Y^T$ is an $\eps$-embedding for $\Span{AX}$, and assume $\Probe{\mathcal{E}_\eps} \geq 1 - \delta$ with $\delta < 1$. Then
    \begin{equation}
        \label{eq:soGNbound_isotropic}
        \Expect \left[ \fnorm{\EArh{\soGN}} \,\middle\vert\, \mathcal{E}_\eps \right] \leq \sqrt{\frac{1}{1-\delta} \left( 1 + \frac{1}{(1-\eps)^2} \right)} \sqrt{ \Expect \fnormsq{\EArh{\HMT}}}.
    \end{equation}
\end{theorem}
The proof, given in \cref{app:proofs}, reuses the algebraic part of the proof of \cref{thm:soGN}, and replaces the Gaussian computation by the isotropy identity $\Expect [ \fnormsq{Y^T \EArh{\HMT}} \,\vert\, X ] = \fnormsq{\EArh{\HMT}}$, which holds since $\EArh{\HMT}$ depends on $X$ only; conditioning on $\mathcal{E}_\eps$ costs the factor $1/(1-\delta)$, which applies to both terms of the error since, without rotational invariance, $\mathcal{E}_\eps$ may depend on $X$.
The proof only uses the isotropy of $Y^T$ and the lower bound of the embedding property \cref{eq:LRA_embeddprop} on $\Span{AX}$. These two properties define the \emph{oblivious subspace injections} of \cite{Camano2025FasterLinearAlgebra}, for which the error of GN is shown to be within a constant factor of the optimal error with probability at least $4/5$ \cite[Corollary~2.9]{Camano2025FasterLinearAlgebra}. \Cref{thm:soGN_isotropic} is a result of the same nature, with a different statement: it holds in expectation conditionally on $\mathcal{E}_\eps$, compares the error with that of HMT for the same test matrix distribution, and has an explicit constant.
Compared with \cref{eq:soGNbound}, the factor $(\rov)/(\rdim+\ldim) < 1$ is lost: it came from the rotational invariance of the Gaussian distribution, which makes the mass of $Y^T \EArh{\HMT}$ spread evenly over the $\rdim + \ldim$ rows of the sketch, so that projecting it onto the $\rov$ columns of $S$ retains only a fraction of it. No such argument is available for a general isotropic embedding. With $\ldim = 0.5 \rdim$ and a small failure probability, this amounts to a factor $\approx 5.5$ in \cref{eq:soGNbound_isotropic} instead of $\approx 4.6$ in \cref{eq:soGNbound}, in exchange for a result that holds for the embeddings actually used in computations.

The arithmetic cost of soGN consists of $\costappAsingle$ flops for computing $AX$ and $Y^TA$, in a single pass over $A$ that can be parallelized, and $m \rdim^2 + 2 m \rdim \zeta + \bigO(\rdim^3)$ flops for sketch-orthonormalizing $AX$ with a Sparse Sign matrix $Y^T$ of parameter $\zeta$, the sketch $S$ being available as a by-product. The procedure can be RCholeskyQR, RGS or RHQR, by increasing stability and cost, following the discussion of \cref{sec:soHMT}. Overall,
\begin{equation}
    \label{eq:soGNcost}
    \CArh{\soGN} = \costappAsingle + m \rdim^2 + 2 m r \zeta + \bigO(\rdim^3).
\end{equation}
This cost is usually higher than that of GN in \cref{eq:costGN}: the term $m \rdim^2$ of soGN comes from sketch-orthonormalizing $AX$ in the large dimension $m$, whereas GN defers all the orthogonalization to the small sketch $Y^TAX$. This is the price of the flexibility in the choice of the sketch-orthonormalization procedure. The soGN method remains cheaper than the evaluation of \cite{TroppPracticalSketchingAlgorithms2017}, which costs $\costappAsingle + 2 m \rdim^2 + 2 n \rdim^2 + 2 m \rdim \zeta + \bigO(\rdim^3)$.

To apply the soGN low-rank approximation \cref{eq:soGN} to a vector $x$, we compute $\Arh{\soGN} = Q \cdot (S^T \cdot (Y^TA x))$ in this order. This costs $2 m \rdim + 2 n (\rdim + \ldim) + \bigO(\rdim^2)$ flops, that is $2 \ldim n + \bigO(\rdim^2)$ more than the two-factor form \cref{eq:Arh_eq_BC}, as for GN. Similarly, storing $Y^TA$ and $S$ requires $\ldim n + \bigO(\rdim^2)$ additional entries. When the approximation is applied many times, the $\rdim \times n$ matrix $S^T(Y^TA)$ can be formed once, for $2 n \rdim (\rdim + \ldim)$ flops, which recovers the two-factor form.

In summary, the soGN method provides a middle ground between the efficiency of the GN approximation of \cite{NakatsukasaFaststablerandomized2020} and the stability provided by sketch-orthonormalizing $AX$ in the large dimension $m$, as we see in the numerical experiments of \cref{sec:experiments}.

\section{Single-pass SVD from sketch-orthonormal factors}
\label{sec:YYtSVD}

A low-rank approximation is often only a first step: its singular values and vectors are needed to assess the numerical rank or the conditioning of $A$, or to truncate the approximation further. The HMT method of \cref{alg:HMT} is famous for providing a \emph{randomized SVD}: from $\Arh{\HMT} = QQ^TA$, the SVD $Q^TA = U_0 \Sigma_0 V_0^T$ of the $\rdim \times n$ matrix $Q^TA$ gives the SVD $\Arh{\HMT} = (QU_0) \Sigma_0 V_0^T$, which is an approximate SVD of $A$ with the error bounds of HMT, for an additional cost of $n \rdim^2$ and $m \rdim^2$ flops for the SVD and the left singular vectors $QU_0$, respectively. In the single-pass setting, no $\ell_2$-orthonormal basis is available without an additional orthonormalization in the large dimension. We show in this section that the two sketch-orthonormal factors of soGN are enough: they yield a sketch-orthonormal SVD of the approximation, whose singular values are accurate up to the distortions of the embeddings, and, for two additional Gram matrices, its exact SVD.

\subsection{One-sided and two-sided sketch-orthonormal SVDs}
\label{sec:soSVD_def}
An SVD diagonalizes a matrix with orthonormal factors; relaxing the orthonormality of both factors to sketch-orthonormality leads to the following factorization.
\begin{definition}[Sketch-orthonormal SVD]
    \label{def:soSVD}
    Let $\Arh{} \in \Rnm{m}{n}$ be of rank $\rdim$. A sketch-orthonormal SVD of $\Arh{}$ is a factorization
    \begin{equation}
        \Arh{} = Q_1 \Theta Q_2^T
    \end{equation}
    where $Q_1 \in \Rnm{m}{r}$ and $Q_2 \in \Rnm{n}{r}$ are sketch-orthonormal with respect to two given subspace embeddings, and $\Theta \in \Rnm{\rdim}{\rdim}$ is diagonal with non-negative entries sorted in decreasing order $\theta_1 \geq \dots \geq \theta_\rdim \geq 0$.
\end{definition}
This definition is a two-sided extension of the $S^\top S$-SVD introduced in \cite{Palitta2025StSSVDNearest}, itself building on the \emph{sketched SVD} developed in \cite{Gilbert2012SketchedSVDRecovering}; we refer to the $S^\top S$-SVD as \emph{$YY^T$-SVD} to match our notation. The main idea is that a factorization
\begin{equation}
    \label{eq:briefYYtSVD}
    \Arh{} = \widetilde{U} \Theta V^T,
\end{equation}
where $\Theta$ is diagonal, $V$ is $\ell_2$-orthonormal but $\widetilde{U}$ is sketch-orthonormal, actually carries information about the actual singular values of $\Arh{}$ with a small error. This factorization is called a sketched SVD in \cite{Gilbert2012SketchedSVDRecovering} as the authors mostly focus on the sketch of it: $Y^T \Arh{} = S \Theta V^T$, which is an exact SVD for $Y^T\Arh{}$ as $S = Y^T \widetilde{U}$ is orthonormal. The authors of \cite{Palitta2025StSSVDNearest} show that for a randomized embedding $Y^T$, the non-sketched factorization \cref{eq:briefYYtSVD} exists with high probability and carries nearly optimal information about the singular values of $\Arh{}$, as seen with the following theorem. Their factorization remains one-sided, with $V$ being $\ell_2$-orthonormal, and its computation requires sketching all the columns of $\Arh{}$ with a sketch size at least $\rank(\Arh{})$ \cite[Remark~1]{Palitta2025StSSVDNearest}. In contrast, the two-sided \cref{def:soSVD} involves a second embedding for the row space; we show in this section that it arises naturally from the soGN approximation, whose factors it reuses at negligible extra cost.

\begin{theorem}[$YY^T$-SVD and its error from \cite{Gilbert2012SketchedSVDRecovering,Palitta2025StSSVDNearest}]
    \label{th:YYtSVD-facto} 
    Let $\Arh{} \in \Rnm{m}{n}$ with $m \geq n$ be a matrix of rank $\rdim$, and let $Y^T \in \Rnm{(\rdim + \ldim)}{m}$ be an $\epsilon$-embedding for the range of $\Arh{}$ with $\eps < 1$. Then there exists a decomposition
    \begin{equation}
        \label{eq:YYtSVD}
        \Arh{} = \widetilde{U} \Theta V^T,
    \end{equation}
    where $\widetilde{U}$ is $Y^T$-orthonormal, $\Theta \in \Rnm{\rdim}{\rdim}$ is diagonal with elements $\theta_1 \geq \dots \geq \theta_\rdim \geq 0$, and $V$ is orthonormal. It can be constructed from the exact SVD of the sketch $Y^T \Arh{}$, and the values $\theta_i$ are the singular values of $Y^T \Arh{}$. This decomposition is called a $YY^T$-SVD of $\Arh{}$.
    Moreover, if the exact SVD of $\Arh{}$ is $\Arh{} = U \Sigma W^T$ with $\Sigma = \diag(\sigma_1,\dots,\sigma_\rdim)$, then
    \begin{equation}
        \label{eq:YYtSvalserror}
        (1 - \epsilon) \sigma_i(\Arh{}) \leq \theta_i \leq (1+\epsilon) \sigma_i(\Arh{}) \quad \text{for } i = 1, \dots, \rdim.    
    \end{equation}
\end{theorem}
The values $\theta_i$ coming from a $YY^T$-SVD of $\Arh{}$ are close to the exact singular values of $\Arh{}$ up to a small constant $(1 \pm \epsilon)$. If it is more efficient to compute the $YY^T$-SVD than the exact SVD, then the resulting approximate singular values are still useful for obtaining information on the rank or the conditioning of $\Arh{}$. Note that a $YY^T$-SVD for $\Arh{}$ is an exact SVD for $Y^T \Arh{}$, which means that the singular values of the sketch of a matrix $\Arh{}$ satisfy \cref{eq:YYtSvalserror} provided that $Y^T$ is a subspace embedding for $\Span{\Arh{}}$. Notably, from any sketch-orthonormal QR factorization $\Arh{} = QR$, the singular values of $R$ are close to those of $\Arh{}$ by a factor $1 \pm \eps$.

\subsection{Approximate and exact singular values from the soGN factorization}
\label{sec:soSVD_soGN}

The soGN factorization already provides a sketch-orthonormal left factor, and only the right one remains to be treated. From the soGN factorization
\begin{equation}
    \Arh{\soGN} = Q_1 S_1^T Y^TA
\end{equation}
with $Q_1$ being $Y^T$-orthonormal and $Y^T Q_1 = S_1$ as in \cref{eq:soGN} (we write $Q_1$, $S_1$ for the factors $Q$, $S$ of \cref{eq:soGN} to distinguish them from the second basis $Q_2$ introduced below), we propose to compute a sketch-orthonormal basis for $(Y^TA)^T \in \Rnm{n}{(\rdim + \ldim)}$:
\begin{equation}
    (Y^TA)^T = Q_2 R_2.
\end{equation}
From that, we obtain 
\begin{equation}
    \label{eq:soGN_doubleso}
    \Arh{\soGN} = Q_1 (S_1^T R_2^T) Q_2^T
\end{equation}
which can be transformed in a sketch-orthonormal SVD from \cref{def:soSVD} by computing the SVD of the small matrix $M = S_1^T R_2^T$. The main benefit of this approach is obtaining approximate singular values for $\Arh{\soGN}$ from those of $M$, while avoiding the much more expensive SVD of $Y^TA$ through the use of a sketch-orthonormalization process. We require a subspace-embedding for $\Span{(Y^TA)^T}$ to compute a sketch-orthonormal basis for it, which we denote by $\Psi \in \Rnm{d}{n}$ with $d \geq \rdim + \ldim$. The method is presented in \cref{alg:soSVD_soGN}. Most importantly, we provide a bound for the singular values of $M$ compared to those of $\Arh{\soGN}$ in \cref{th:double_sketched_SVD_approx}. It essentially shows that they are close up to a small constant $\bigO(1+\eps)$ from the singular values of $\Arh{\soGN}$. We then show in \cref{prop:soSVD_gram} that the exact singular values of $\Arh{\soGN}$ are obtained from the same factors for the additional cost of two Gram matrices.
\begin{proposition}[Approximate singular values from a two-sided sketch-orthonormal factorization]
    \label[proposition]{th:double_sketched_SVD_approx}
    Let $\Arh{}$ be a rank-$\rdim$ matrix with
    \begin{equation}
        \Arh{} = Q_1 M Q_2^T
    \end{equation}
    where $Q_1 \in \Rnm{m}{\rdim}, M \in \Rnm{\rdim}{(\rdim + \ldim)}$ and $Q_2 \in \Rnm{n}{(\rdim + \ldim)}$. 
    Assume that $Q_1$ is $Y^T$-orthonormal and $Q_2$ is $\Psi$-orthonormal, where $Y^T \in \Rnm{(\rdim + \ldim)}{m}$ and $\Psi \in \Rnm{d}{n}$ are two subspace embeddings for $\Span{Q_1}$ and $\Span{Q_2}$, respectively. Their  distortion factors are $\eps_{Y}$ and $\eps_{\Psi}$ and their dimensions satisfy $r \leq \rdim + \ldim \leq d$.
    Then the $\rdim$ non-zero singular values $\sigma_i(M)$ are close to the singular values  $\sigma_i(\Arh{})$ in the following sense:
    \begin{equation}
        \label{eq:soSVD_bounds}
        (1-\eps_{Y})(1-\eps_{\Psi}) \sigma_i(\Arh{}) \leq \sigma_i(M) \leq (1+\eps_{Y})(1+\eps_{\Psi}) \sigma_i(\Arh{}),
    \end{equation}
    for $i = 1,\dots, \rdim$.
\end{proposition}
\begin{proof}
    Starting from $\Arh{} = Q_1 M Q_2^T$, we compute
    $$B = \Arh{} \Psi^T = Q_1 M (\Psi Q_2)^T = Q_1 M S_2^T $$
    where $S_2 = \Psi Q_2 \in \Rnm{d}{(\rdim + \ldim)}$ is an orthonormal matrix by assumption. 
    If we write the thin SVD of $M$ as $M = U \Theta V^T$ with $U \in \Rnm{\rdim}{\rdim}$ and $V \in \Rnm{(\rdim + \ldim)}{\rdim}$, then $B = (Q_1 U) \Theta (S_2 V)^T$. It is straightforward to verify that the matrix $Q_1 U$ is $Y^T$-orthonormal and that $S_2 V$ is orthonormal, given that $U$ and $V$ are orthonormal. Hence, we have a $YY^T$-SVD for $B$ as defined in \cref{eq:YYtSVD}. Noting $\sigma_i(B)$ the singular values of $B$ and having $\theta_i = \sigma_i(M)$ the singular values of $M$, it results from \cref{th:YYtSVD-facto} that 
    $$(1-\eps_{Y}) \sigma_i(B) \leq \sigma_i(M) \leq  (1+\eps_{Y}) \sigma_i(B), $$
    for $i = 1,\dots,\rdim$. 
    
    Moreover, it holds that $B = \Arh{} \Psi^T = (\Psi \Arh{T})^T = C^T$ with $C = \Psi \Arh{T}$. As such, $B$ and $C$ have the same $r$ non-zero singular values: $\sigma_i(B) = \sigma_i(C)$. We also add that $\Arh{}$ and $\Arh{T}$ have the same  $r$ non-zero singular values $\sigma_i(\Arh{})$. Now, observe that $C$ is a sketch of $\Arh{T}$ since $\Psi$ is a subspace embedding for the $r$-dimensional subspace $\Span{\Arh{T}}$ given that $r \leq d$. According to  \cref{th:YYtSVD-facto} again, this means that for $i = 1,\dots,\rdim$:
    $$ (1-\eps_{\Psi}) \sigma_i(\Arh{}) \leq \sigma_i(C) \leq  (1+\eps_{\Psi}) \sigma_i(\Arh{}).$$
    Combining the inequalities on $\sigma_i(M)$ and $\sigma_i(B) = \sigma_i(C)$ results in 
    $$(1-\eps_{Y})(1-\eps_{\Psi}) \sigma_i(\Arh{}) \leq \sigma_i(M) \leq (1+\eps_{Y})(1+\eps_{\Psi}) \sigma_i(\Arh{}) \quad \text{for $i = 1,\dots, \rdim$}.$$
\end{proof}
\Cref{th:double_sketched_SVD_approx} essentially bounds the singular values of $M = S_1^T R_2^T$ by those of $\Arh{\soGN}$ from \cref{eq:soGN_doubleso}. Note that in practice, we can have $\eps_Y \approx \eps_\Psi$ for the two subspace embeddings $Y^T \in \Rnm{(\rdim+\ldim)}{m}$ and $\Psi \in \Rnm{d}{n}$. For instance, if we use that the distortion factor satisfies, as in \cref{eq:eps_estimate},
\begin{equation}
    \eps = \sqrt{\frac{\rm input \; size}{\rm sketching \; size}}
\end{equation}
and that for $Y^T$, $\ldim = 0.5\rdim$, following advice from \cite{NakatsukasaFaststablerandomized2020}, we have $\eps_Y = \sqrt{\frac{\rdim}{1.5 \rdim}} = \sqrt{\frac{2}{3}}$. Then requiring $\eps_\Psi = \eps_Y$ is equivalent to fixing $d$ such that  
\begin{equation}
    d = \frac{\ldim + \rdim}{\eps_\Psi^2} = \frac{\ldim + \rdim}{\eps_Y^2} = \frac{1.5\rdim}{\frac{2}{3}} = \frac{9}{4} \rdim = \rdim + \frac{5}{4}\rdim.
\end{equation}
This makes it so that $d = \rdim + \ldim'$ remains of the same order of magnitude as $\rdim$ with an additional factor $\ldim' = \frac{5}{4}\rdim$. With  $\eps_Y = \eps_\Psi = \eps$, \cref{th:double_sketched_SVD_approx} for soGN with $M = S_1^T R_2^T$ becomes 
\begin{equation}
    (1-\eps)^2 \sigma_i(\Arh{\soGN}) \leq \sigma_i(S_1^T R_2^T) \leq (1+\eps)^2 \sigma_i(\Arh{\soGN}) \quad \text{for $i = 1,\dots, \rdim$},
\end{equation}
where in this particular case $(1 - \eps)^2 \approx 0.03$ and $(1 + \eps)^2 \approx 3.3$. These are worst-case factors, and the observed deviations are smaller. With such small sketching dimensions, the values $\sigma_i(S_1^T R_2^T)$ therefore capture the order of magnitude of the singular values of $\Arh{\soGN}$ rather than accurate values, as confirmed numerically in \cref{sec:exp_svd}; accurate values are recovered with \cref{prop:soSVD_gram} below.

\begin{algorithm}[!htbp]
    \caption{sketch-orthonormal SVD for the soGN low-rank approximation}
    \label{alg:soSVD_soGN}
    \begin{algorithmic}[1]
        \Require $A \in \Rnm{m}{n}$, a test matrix $X \in \Rnm{n}{r}$ and sketching matrices $Y^T \in \Rnm{(\rdim + \ldim)}{m}$ and $\Psi \in \Rnm{d}{n}$ such that $\rdim \leq \rdim + \ldim \leq d$.
        \Ensure A sketch-orthonormal SVD of $\Arh{\soGN}$ as in \cref{def:soSVD}.
        \State Obtain a soGN factorization $\Arh{\soGN} = Q_1 S_1^T (Y^TA)$ using \cref{alg:soGN}.
        \State Compute a sketch-orthonormal basis of $(Y^TA)^T = Q_2 R_2$.
        \State Compute the SVD of $M = S_1^T R_2^T = U \Theta V^T$ to obtain $\Arh{\soGN} = (Q_1 U) \Theta (Q_2 V)^T$.
        \State (Optional, exact singular values) Compute the Cholesky factorizations $Q_1^TQ_1 = L_1 L_1^T$ and $Q_2^TQ_2 = L_2 L_2^T$, and the SVD $L_1^T M L_2 = W \widehat{\Sigma} Z^T$, to obtain the SVD $\Arh{\soGN} = (Q_1 L_1^{-T} W) \widehat{\Sigma} (Q_2 L_2^{-T} Z)^T$ of \cref{prop:soSVD_gram}.
    \end{algorithmic}
\end{algorithm}
\Cref{alg:soSVD_soGN} results in $\Arh{\soGN} =  (Q_1 U) \Theta (Q_2 V)^T$ which is a sketch-orthonormal SVD for $\Arh{\soGN}$, and the diagonal entries $\sigma_i(S_1^T R_2^T)$ of $\Theta$ satisfy \cref{th:double_sketched_SVD_approx} as approximate singular values. The arithmetic cost associated with \cref{alg:soSVD_soGN} comprises:
\begin{itemize}
    \item $\CArh{\soGN}$ operations to obtain $\Arh{\soGN}$
    \item $n \rdim^2 + 2 \zeta n \rdim + \bigO(\rdim^3)$ operations for computing a sketch-orthonormal QR factorization of $(Y^TA)^T$
    \item $\bigO(\rdim^3)$ operations for computing the SVD of $S_1^T R_2^T$
\end{itemize}
This results in adding mostly $n \rdim^2$ operations from the soGN computation in order to obtain approximate singular values for $\Arh{\soGN}$. However, no computations with $A$ are involved, which makes this procedure still single-pass. This can be compared with the single-pass method of \cite{Palitta2025StSSVDNearest} to obtain a $YY^T$-SVD of $A$: sketch-orthonormalize $A = QR$ (with RGS for instance), compute the SVD of $R = U_0 \Theta V^T$, and set $\widetilde{U} = Q U_0$. The issue with this method is that it cannot be applied to $A$ directly, as sketch-orthonormalizing all the columns of $A$ costs roughly $m n^2$ operations, which is not affordable in this setting. It is only applicable if one already has a two-factor low-rank approximation of $A$ whose left factor is sketch-orthonormal, from which the (sketch-orthonormal) QR factorization of the right factor and the SVD of the resulting R factor yield a (sketch-orthonormal) $YY^T$-SVD for $\Arh{}$. This situation is actually the method we presented for soGN in \cref{alg:soSVD_soGN}, which we obtained thanks to the novel writing of soGN in \cref{eq:soGN}. Note that when the core sketch is factorized as $Y^TAX = S_1 R$, the factor $AXR^{-1}$ of the GN implementation of \cite{NakatsukasaFaststablerandomized2020} is precisely the sketch-orthonormal basis $Q_1$ obtained by RCholeskyQR, so that the procedure applies to GN as well. What the writing \cref{eq:soGN} brings is to identify this basis and its sketch $S_1 = Y^TQ_1$ as the two ingredients of the SVD.

The bounds of \cref{th:double_sketched_SVD_approx} are only as tight as the embeddings, and with small sketching dimensions they capture the order of magnitude of the singular values rather than accurate values. The same factors, however, also give the exact singular values of $\Arh{\soGN}$ at a small additional cost. The approximate singular values $\sigma_i(M)$ differ from those of $\Arh{\soGN}$ only because the bases $Q_1$ and $Q_2$ are sketch-orthonormal rather than $\ell_2$-orthonormal. Since these bases are well-conditioned, their $\ell_2$-orthonormalization reduces to the Cholesky factorizations of their Gram matrices, as in the pHMT method of \cref{sec:soHMT}, and the correction can be applied to the small matrix $M$ only.
\begin{proposition}[Exact SVD from the sketch-orthonormal factors]
    \label[proposition]{prop:soSVD_gram}
    With the notation and assumptions of \cref{th:double_sketched_SVD_approx}, let $Q_1^TQ_1 = L_1 L_1^T$ and $Q_2^TQ_2 = L_2 L_2^T$ be Cholesky factorizations, and let $N = L_1^T M L_2 = W \widehat{\Sigma} Z^T$ be a thin SVD of $N \in \Rnm{\rdim}{(\rdim+\ldim)}$. Then
    \begin{equation}
        \label{eq:soSVD_gram}
        \Arh{} = (Q_1 L_1^{-T} W) \, \widehat{\Sigma} \, (Q_2 L_2^{-T} Z)^T
    \end{equation}
    is an SVD of $\Arh{}$: the matrices $Q_1 L_1^{-T} W$ and $Q_2 L_2^{-T} Z$ have $\ell_2$-orthonormal columns, so that $\sigma_i(N) = \sigma_i(\Arh{})$ for $i = 1,\dots,\rdim$. Moreover, the approximate singular values $\sigma_i(M)$ satisfy
    \begin{equation}
        \label{eq:soSVD_gram_bounds}
        \frac{\sigma_i(\Arh{})}{\sigma_{\max}(L_1)\,\sigma_{\max}(L_2)} \leq \sigma_i(M) \leq \frac{\sigma_i(\Arh{})}{\sigma_{\min}(L_1)\,\sigma_{\min}(L_2)}, \quad i = 1,\dots,\rdim.
    \end{equation}
\end{proposition}
\begin{proof}
    Let $U_1 = Q_1 L_1^{-T}$ and $U_2 = Q_2 L_2^{-T}$, which are well defined since $Q_1$ and $Q_2$ have full column rank by \cref{corr:svals_subspaceembedd}. Then $U_1^TU_1 = L_1^{-1} Q_1^TQ_1 L_1^{-T} = I_\rdim$ and similarly $U_2^TU_2 = I_{\rdim+\ldim}$. Hence $\Arh{} = Q_1 M Q_2^T = U_1 (L_1^T M L_2) U_2^T = (U_1 W) \widehat{\Sigma} (U_2 Z)^T$, where $U_1 W$ and $U_2 Z$ have orthonormal columns as products of matrices with orthonormal columns. For the bounds, we use the inequality $\sigma_i(GBH) \leq \enorm{G} \, \sigma_i(B) \, \enorm{H}$, a consequence of the Courant--Fischer characterization of singular values. Applied to $M = L_1^{-T} N L_2^{-1}$ with $\enorm{L_1^{-T}} = 1/\sigma_{\min}(L_1)$ and $\enorm{L_2^{-1}} = 1/\sigma_{\min}(L_2)$, it gives the upper bound; applied to $N = L_1^T M L_2$, it gives $\sigma_i(\Arh{}) \leq \sigma_{\max}(L_1) \sigma_{\max}(L_2) \sigma_i(M)$, which is the lower bound.
\end{proof}
The triangular factor $L_1^T$ is the R factor of the QR factorization $Q_1 = U_1 L_1^T$, so $L_1$ and $Q_1$ share their singular values, and \cref{corr:svals_subspaceembedd} with $S_1 = Y^TQ_1$ orthonormal gives $1/(1+\eps_Y) \leq \sigma_i(L_1) \leq 1/(1-\eps_Y)$; similarly for $L_2$ with $\eps_\Psi$. Inserted in \cref{eq:soSVD_gram_bounds}, these bounds give back \cref{th:double_sketched_SVD_approx}. \Cref{prop:soSVD_gram} thus locates the error of the approximate singular values entirely in the two triangular factors $L_1$ and $L_2$, which would be identities if the embeddings were isometries, and shows how to remove it.

Computing the exact singular values of $\Arh{\soGN}$ in \cref{alg:soSVD_soGN} adds the two Gram matrices $Q_1^TQ_1$ and $Q_2^TQ_2$, for $m \rdim^2 + n \rdim^2$ flops, and operations in $\bigO(\rdim^3)$ for the Cholesky factorizations, the product $L_1^T M L_2$ and its SVD. No access to $A$ is required, so the procedure remains single-pass. The singular vectors can be kept in the factored form \cref{eq:soSVD_gram}, or formed explicitly for $2 m \rdim^2 + 2 n \rdim^2$ additional flops. The Cholesky factorizations are performed on well-conditioned matrices: by \cref{lem:cond_loss_sketchortho}, $\kappa(Q_i^TQ_i)$ is bounded by a small constant as long as the sketch-orthonormalization is accurate, which is the regime in which Cholesky QR is accurate \cite{Yamamoto2015Roundofferroranalysis}. Converting a two-factor low-rank approximation into an SVD through QR factorizations of both factors is classical, and is done for GN in \cite[Algorithm~1]{Lazzarino2024Matrixperturbationanalysis} and \cite[Algorithm~5]{Camano2025FasterLinearAlgebra}; what the sketch-orthonormal factors of soGN bring is that these QR factorizations reduce to the Cholesky factorizations of well-conditioned Gram matrices, so that no $\ell_2$-orthonormal basis is ever computed in the large dimensions and all the operations in these dimensions are BLAS3 kernels. We do not provide a rounding error analysis of the computed singular values, and assess their accuracy numerically in \cref{sec:exp_svd}.

We now position \cref{alg:soSVD_soGN} with respect to existing single-pass approaches to spectral information.
\begin{itemize}
    \item The single-pass method of \cite[Section~5]{TroppPracticalSketchingAlgorithms2017} produces an exact SVD of its low-rank approximation: from the stored sketches, it computes $\Arh{} = Q [(Y^TQ)^\dag (Y^TA)]$ with $Q$ an $\ell_2$-orthonormal basis of $AX$, then the SVD of the second factor. This costs an $\ell_2$-orthonormalization in the large dimension $m$ ($2m\rdim^2$ flops) plus the dense SVD of an $\rdim \times n$ matrix, on top of solving the least squares problem. Since this approximation coincides with $\Arh{\GN} = \Arh{\soGN}$, its singular values are exactly those given by \cref{prop:soSVD_gram}, which replaces the $\ell_2$-orthonormalization, the least squares solve and the dense SVD by sketch-orthonormalizations and two Gram matrices. The approximate singular values of \cref{th:double_sketched_SVD_approx} are cheaper still, at the price of the distortion factors of the embeddings.
    \item The single-pass method of \cite[Algorithm~5]{Camano2025FasterLinearAlgebra} also produces an exact SVD of the GN approximation. It computes $\ell_2$-orthonormal QR factorizations of both sketches $AX$ and $(Y^TA)^T$, followed by the SVD of a small matrix. By \cref{prop:soSVD_gram}, the singular values are again the same in exact arithmetic. The leading flop counts are comparable; the difference lies in the kernels, as our approach replaces the two $\ell_2$-orthonormal QR factorizations in the large dimensions by sketch-orthonormalizations and Gram matrices, which is faster in the experiments of \cref{sec:exp_svd}.
    \item The rank estimation method of \cite{Meier2024Fastrandomizednumerical} also views $A$ only once and shows that the singular values of the core sketch $Y^TAX$ estimate the leading singular values of $A$ up to their order of magnitude, which suffices to detect gaps and estimate the numerical rank at very low cost. It targets the singular values of $A$ only. \Cref{alg:soSVD_soGN} is complementary: it comes with a factorization, i.e., approximate singular vectors in the form of sketch-orthonormal bases, attached to the computed low-rank approximation $\Arh{\soGN}$ that can then be used downstream.
    \item The perturbation analysis of \cite{Lazzarino2024Matrixperturbationanalysis} studies how accurately singular values can be extracted from given approximate singular subspaces. It covers the single-pass extraction by GN, and reports that it tends to be significantly more accurate than other single-pass extractions. It bounds the distance between the singular values of $A$ and those of the GN approximation, and thus complements \cref{th:double_sketched_SVD_approx}, which relates the singular values of $\Arh{\soGN}$ to the cheaper values $\sigma_i(M)$.
\end{itemize}
In summary, the soGN method \cref{alg:soGN} with its procedure \cref{alg:soSVD_soGN} is, to our knowledge, the first single-pass strategy that returns a complete SVD of its low-rank approximation, that is singular values together with an associated factorization, without computing any $\ell_2$-orthonormal basis in the large dimensions $m$ or $n$: approximate singular values with sketch-orthonormal factors at the lowest cost, or the exact SVD for two additional Gram matrices.

\begin{figure}[!ht]
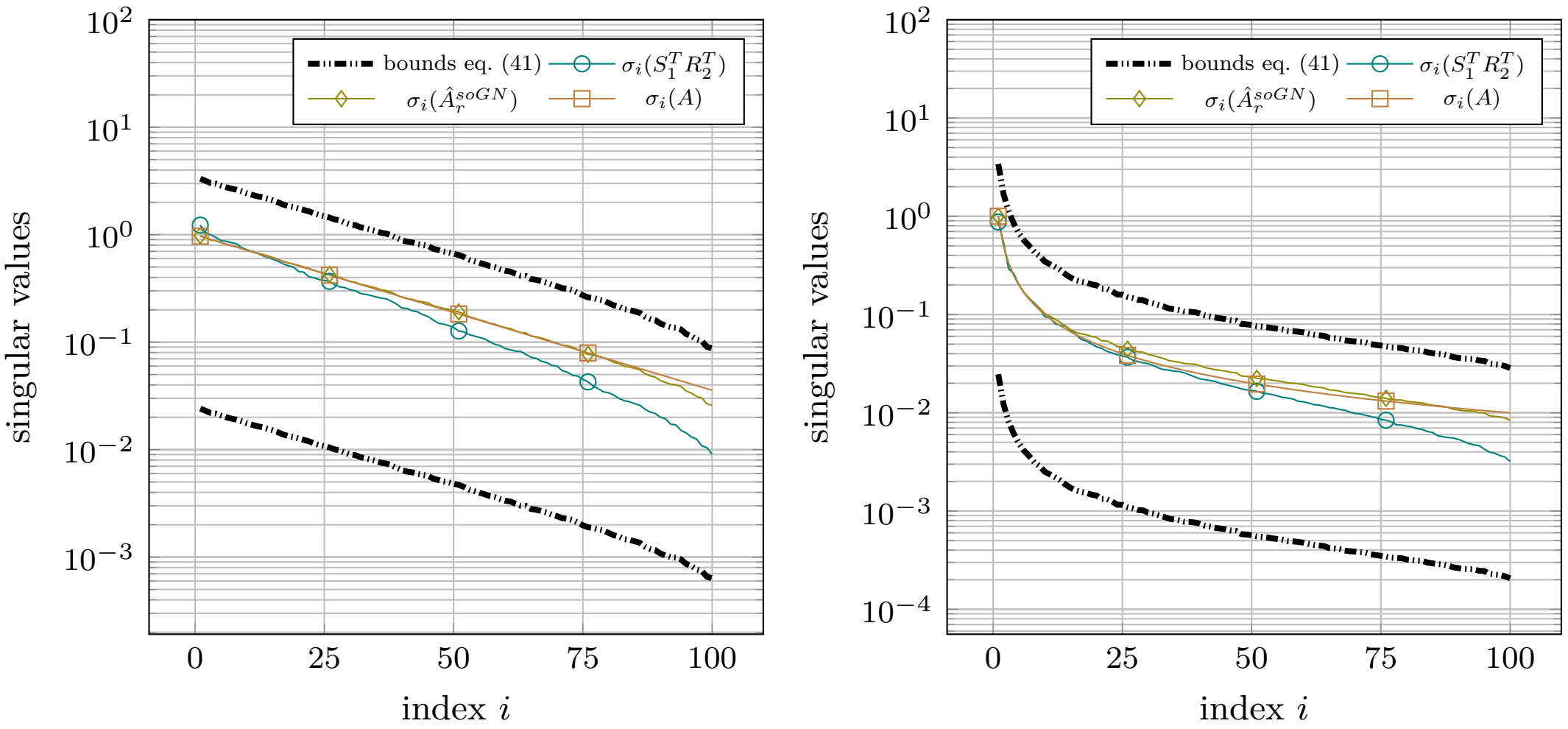

    \centering
    \caption{From $\Arh{\soGN} = Q_1 (S_1^T R_2^T) Q_2^T$, illustration of the bounds of \cref{th:double_sketched_SVD_approx} on the approximate singular values $\sigma_i(S_1^T R_2^T)$, for $A \in \Rnm{300}{300}$ with exponentially \textbf{(left)} and polynomially \textbf{(right)} decaying singular values, $\rdim = 100$, $\ldim = 50$ and $d = 200$.}
    \label{fig:bounds}
    \input{Figures/so_SVD_expo.pgf}
    \input{Figures/so_SVD_polynom.pgf}
\end{figure}

We illustrate \cref{th:double_sketched_SVD_approx} in \cref{fig:bounds} for two matrices $A \in \Rnm{300}{300}$ with exponentially ($\sigma_i = \econst^{-10i/n}$) and polynomially ($\sigma_i = 1/i$) decaying singular values, with $\rdim = 100$, $\ldim = 50$ and $d = 200$, the distortions $\eps_Y$ and $\eps_\Psi$ being estimated by \cref{eq:eps_estimate}. We display the approximate singular values $\sigma_i(S_1^TR_2^T)$ and the bounds of \cref{th:double_sketched_SVD_approx}, together with the singular values of $\Arh{\soGN}$, which are also the exact values computed with \cref{prop:soSVD_gram}, and those of $A$. The bounds are pessimistic, as they are worst-case bounds: the ratios $\sigma_i(S_1^TR_2^T)/\sigma_i(\Arh{\soGN})$ observed here lie between $0.35$ and $1.25$, the smallest ones being reached for the trailing singular values.

\subsection{The soHMT factorization and a randomized Poincaré separation theorem}
\label{sec:soSVD_soHMT}

The same construction applies to the double-pass soHMT approximation $\Arh{\soHMT} = Q_1 (L_1 L_1^T)^{-1} Q_1^TA$ of \cref{sec:soHMT}, where $Q_1^TQ_1 = L_1L_1^T$. A sketch-orthonormal QR factorization $(Q_1^TA)^T = Q_2 R_2$ of the tall-and-skinny matrix $(Q_1^TA)^T \in \Rnm{n}{\rdim}$, computed with an embedding $\Psi \in \Rnm{(\rdim + \ldim)}{n}$, gives
\begin{equation}
    \label{eq:soHMT_Q1Q2}
    \Arh{\soHMT} = Q_1 M Q_2^T, \qquad M = (L_1 L_1^T)^{-1} R_2^T \in \Rnm{\rdim}{\rdim},
\end{equation}
with $Q_1$ sketch-orthonormal with respect to $Y^T$ and $Q_2$ with respect to $\Psi$. The results of \cref{sec:soSVD_soGN} therefore apply. The singular values of $M$ approximate those of $\Arh{\soHMT}$ up to the factors $(1 \pm \eps_Y)(1 \pm \eps_\Psi)$ of \cref{th:double_sketched_SVD_approx}, and the exact singular values of $\Arh{\soHMT}$ are given by \cref{prop:soSVD_gram} for the additional cost of the Gram matrix $Q_2^TQ_2 = L_2L_2^T$, the factor $L_1$ being already available: they are the singular values of $L_1^T M L_2 = L_1^{-1} R_2^T L_2$. Since $\Arh{\soHMT} = \Arh{\HMT}$, these are the singular values returned by the randomized SVD of \cite{HalkoFindingStructureRandomness2011}, obtained here without computing any $\ell_2$-orthonormal basis in the large dimensions. The matrix $M$ need not even be formed: since $R_2^T = L_1 L_1^T M$, the inequality $\sigma_i(GBH) \leq \enorm{G}\,\sigma_i(B)\,\enorm{H}$ used in the proof of \cref{prop:soSVD_gram}, together with $1/(1+\eps_Y) \leq \sigma_i(L_1) \leq 1/(1-\eps_Y)$, gives $\sigma_i(M)/(1+\eps_Y)^2 \leq \sigma_i(R_2^T) \leq \sigma_i(M)/(1-\eps_Y)^2$.

The singular values of $R_2$ can also be related to those of $A$ directly. This relies on an extension to sketch-orthonormal bases of the Poincaré separation theorem \cite{Courant1922ZurTheorieder,Scott1985separationtheoremgeneralized}, also known as the Cauchy interlacing theorem, which is of independent interest: compressing a symmetric matrix with a sketch-orthonormal basis instead of an orthonormal one changes each eigenvalue by a factor that lies in $[1/(1+\eps)^2, 1/(1-\eps)^2]$.
\begin{theorem}[Randomized Poincaré separation theorem]
    \label{th:rando-interlaced}
    Let $A \in \Rnm{m}{m}$ be symmetric, let $Q \in \Rnm{m}{\rdim}$ be sketch-orthonormal with respect to an $\eps$-embedding for $\Span{Q}$ with $\eps < 1$, and let $U \in \Rnm{m}{\rdim}$ be an orthonormal basis of $\Span{Q}$. Then for $i = 1,\dots,\rdim$, there exists $\theta_i \in [1/(1+\eps)^2, 1/(1-\eps)^2]$ such that
    \begin{equation}
        \label{eq:rando_interlaced_general}
        \lambda_i(Q^TAQ) = \theta_i \, \lambda_i(U^TAU), \qquad \text{hence} \qquad \theta_i \, \lambda_{m-\rdim+i}(A) \leq \lambda_i(Q^TAQ) \leq \theta_i \, \lambda_i(A).
    \end{equation}
    In particular, if $A$ is positive semi-definite, then
    \begin{equation}
        \label{eq:rando_interlaced_psd}
        \frac{1}{(1+\eps)^2} \lambda_{m-\rdim+i}(A) \leq \lambda_i(Q^TAQ) \leq  \frac{1}{(1-\eps)^2} \lambda_i(A), \qquad i = 1,\dots,\rdim.
    \end{equation}
\end{theorem}
\begin{proof}
    Let $Q^TQ = LL^T$ be a Cholesky factorization. The matrix $QL^{-T}$ has orthonormal columns and spans $\Span{Q}$, and the eigenvalues of $U^TAU$ do not depend on the choice of the orthonormal basis $U$, so we may take $U = QL^{-T}$. Then $Q^TAQ = L (U^TAU) L^T$ with $L$ nonsingular, and Ostrowski's theorem \cite[Section 4.5]{Horn1985MatrixAnalysis} gives $\lambda_i(Q^TAQ) = \theta_i \lambda_i(U^TAU)$ with $\lambda_{\min}(LL^T) \leq \theta_i \leq \lambda_{\max}(LL^T)$. The eigenvalues of $LL^T = Q^TQ$ are the squared singular values of $Q$, which lie in $[1/(1+\eps)^2, 1/(1-\eps)^2]$ by \cref{corr:svals_subspaceembedd} since $Y^TQ$ is orthonormal. The bounds in \cref{eq:rando_interlaced_general} then follow from the Poincaré separation theorem $\lambda_{m-\rdim+i}(A) \leq \lambda_i(U^TAU) \leq \lambda_i(A)$ and from $\theta_i > 0$. When $A$ is positive semi-definite, all these eigenvalues are non-negative, and $\theta_i$ can be replaced by its bounds, which gives \cref{eq:rando_interlaced_psd}.
\end{proof}
For an indefinite $A$, \cref{th:rando-interlaced} shows that the compression $Q^TAQ$ has the same inertia as $U^TAU$, each eigenvalue being changed by a factor $\theta_i$ only. The bounds of \cref{eq:rando_interlaced_psd} thus hold for every index $i$ such that $\lambda_i(Q^TAQ) \geq 0$, and hold with the constants $1/(1+\eps)^2$ and $1/(1-\eps)^2$ exchanged when $\lambda_i(Q^TAQ) < 0$; the positive semi-definiteness assumption needed in a direct Rayleigh quotient argument is therefore not essential.
\begin{corollary}[Singular values of $Q_1^TA$ and $R_2$]
    \label{cor:soHMT_svals_A_Q1tA}
    With the notation of \cref{eq:soHMT_Q1Q2} and the convention $\sigma_j(A) = 0$ for $j > n$, the singular values of $Q_1^TA$ and of $R_2$ satisfy, for $i = 1,\dots,\rdim$,
    \begin{equation}
        \frac{1}{1+\eps_Y} \, \sigma_{m-\rdim+i}(A) \leq \sigma_i(Q_1^T A) \leq  \frac{1}{1-\eps_Y} \, \sigma_i(A)
        \quad \text{and} \quad
        \frac{1-\eps_\Psi}{1+\eps_Y} \, \sigma_{m-\rdim+i}(A) \leq \sigma_i(R_2) \leq  \frac{1+\eps_\Psi}{1-\eps_Y} \, \sigma_i(A).
    \end{equation}
\end{corollary}
\begin{proof}
    The first bounds follow from \cref{th:rando-interlaced} applied to the positive semi-definite matrix $AA^T \in \Rnm{m}{m}$, whose eigenvalues are $\sigma_i(A)^2$ for $i \leq n$ and $0$ otherwise, since $\sigma_i(Q_1^TA)^2 = \lambda_i(Q_1^TAA^TQ_1)$. For the second ones, \cref{th:YYtSVD-facto} applied to the sketch-orthonormal factorization $(Q_1^TA)^T = Q_2R_2$ gives $(1-\eps_\Psi)\,\sigma_i(Q_1^TA) \leq \sigma_i(R_2) \leq (1+\eps_\Psi)\,\sigma_i(Q_1^TA)$.
\end{proof}
The upper bounds show that the computed values $\sigma_i(R_2)$ overestimate the singular values of $A$ by at most a factor $(1+\eps_\Psi)/(1-\eps_Y)$. The lower bounds involve the trailing singular values of $A$, and are vacuous when $m - \rdim + i > n$: an interlacing argument cannot exclude that a compression onto an $\rdim$-dimensional subspace annihilates the action of $A$, as for $A = \begin{pmatrix} I_n \\ 0 \end{pmatrix}$ with $\Span{Q_1}$ orthogonal to its first $n$ coordinates. This does not occur here, since $\Span{Q_1} \subseteq \Span{A}$, but the argument does not capture this structure. By comparison, the approximation $\Arh{\soHMT} = P_BA$ itself is an orthogonal projection of $A$, so that the classical Poincaré separation theorem gives $\sigma_{m-\rdim+i}(A) \leq \sigma_i(\Arh{\soHMT}) \leq \sigma_i(A)$. These bounds are illustrated in \cref{fig:soHMT_svals_bounds} of \cref{app:figures}.

The additional cost compared with soHMT is that of the sketch-orthonormalization of $(Q_1^TA)^T$, that is $n \rdim^2 + 2 \zeta n \rdim + \bigO(\rdim^3)$ flops with a Sparse Sign matrix $\Psi$ of parameter $\zeta$, plus $n \rdim^2$ flops for the exact values. In comparison, the randomized SVD computes the SVD of the $\rdim \times n$ matrix $Q^TA$, with $Q$ an $\ell_2$-orthonormal basis of $AX$.

\section{Numerical experiments}
\label{sec:experiments}

We now compare the sketch-orthonormal methods with their classical counterparts on the three questions raised by the previous sections: do they remain accurate when the sample is ill-conditioned, are they faster, and how accurate are the singular values they deliver in a single pass? We first assess the accuracy and stability of the double-pass methods of \cref{sec:soHMT} and of the single-pass methods of \cref{sec:soGN} together, then their execution time, and close with the single-pass computation of singular values of \cref{sec:YYtSVD}. Unless stated otherwise, the test matrix $X$ is Gaussian and the sketching matrices $Y^T$ and $\Psi$ are Sparse Sign matrices with $\zeta = 4$. The error bounds of \cref{sec:soHMT,sec:soGN} are illustrated for well-conditioned matrices and varying target ranks in \cref{app:figures}. The Julia code reproducing all the experiments is available at \url{https://github.com/jgdedamas/sketch-orthonormal-lra}.

\subsection{Accuracy and stability as the sample becomes ill-conditioned}
\label{sec:exp_doublepass}

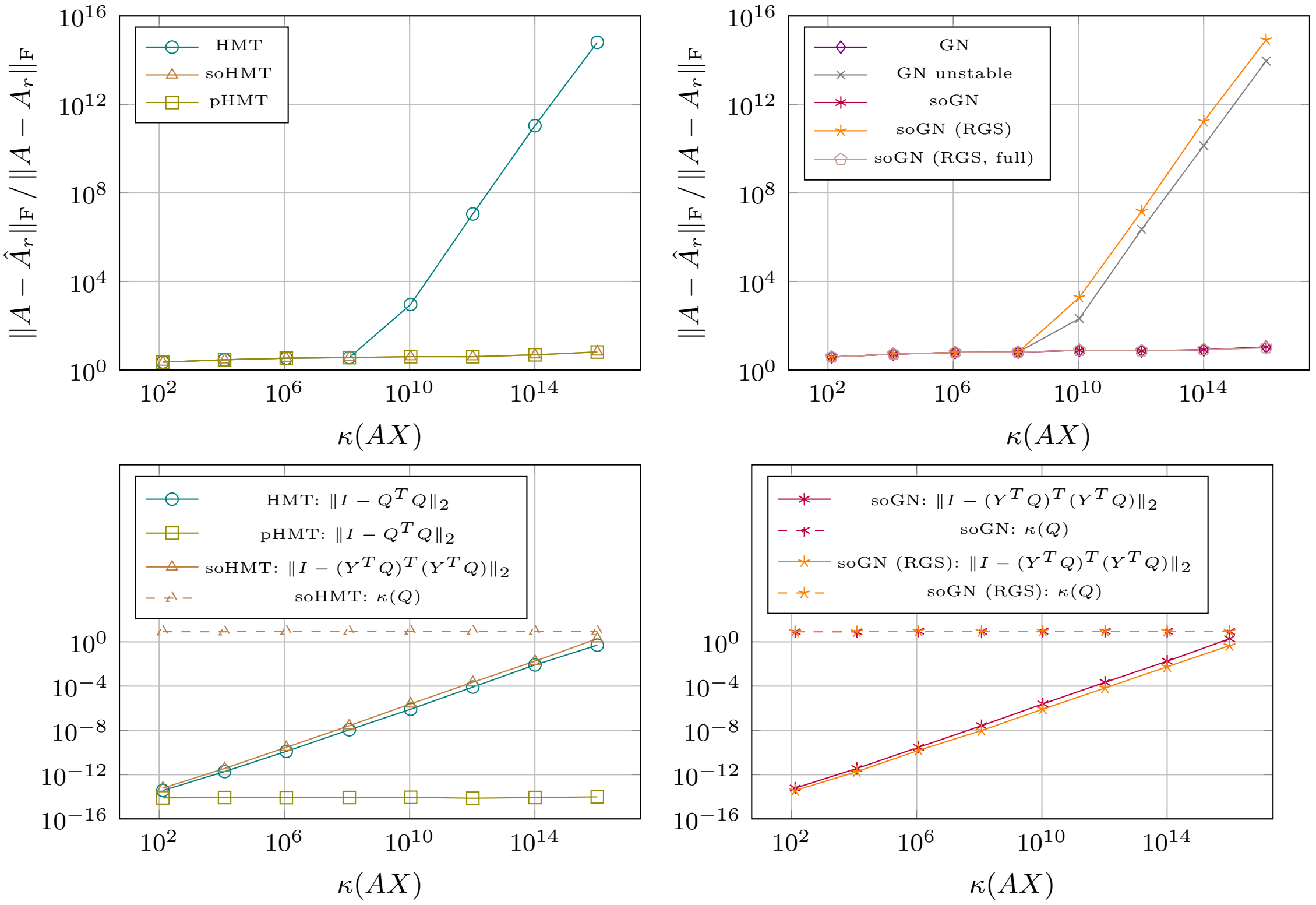
\begin{figure}
    \caption{Accuracy and stability when $\kappa(AX)$ increases ($A \in \Rnm{600}{600}$, $\rdim = 50$, $\ldim = 0.5\rdim$, medians over $10$ runs). \textbf{Top:} errors relative to the optimal error, for the double-pass \textbf{(left)} and single-pass \textbf{(right)} methods. \textbf{Bottom:} loss of $\ell_2$-orthonormality for HMT and pHMT, and loss of sketch-orthonormality (solid) and condition number (dashed) of the sketch-orthonormal bases of soHMT and soGN.}
    \label{fig:stability}
    \centering
\begin{tikzpicture}
\begin{axis}[footnotesize, height={5.6cm}, width={7.5cm}, grid={both}, xmode={log}, ymode={log}, legend pos={north west}, legend style={{font=\tiny}}, xtick={{1e2,1e6,1e10,1e14}}, ymin={1}, ymax={1.0e16}, ytick={{1e0,1e4,1e8,1e12,1e16}}, xlabel={$\kappa(AX)$}, ylabel={$\|A - \hat{A}_r\|_{\mathrm{F}} \,/\, \|A - A_r\|_{\mathrm{F}}$}]
    \addplot[color={teal}, mark={o}]
        coordinates {
            (131.1401347060699,2.2674550557383624)
            (12267.747919228053,2.8808635161048857)
            (1.146668050078252e6,3.411388476458292)
            (1.1798832682632694e8,3.6207768092723054)
            (1.0736419084607573e10,910.7561039897889)
            (1.04216734973036e12,1.1206340255424475e7)
            (1.0061918944915794e14,1.0948911823515808e11)
            (9.868740588092304e15,6.373530195653311e14)
        }
        ;
    \addlegendentry {HMT}
    \addplot[color={brown}, mark={triangle}]
        coordinates {
            (131.1401347060699,2.267455055738362)
            (12267.747919228053,2.8808635161048928)
            (1.146668050078252e6,3.411388476396753)
            (1.1798832682632694e8,3.6175696856022483)
            (1.0736419084607573e10,3.9927883574542524)
            (1.04216734973036e12,3.9769795647432145)
            (1.0061918944915794e14,4.835946687730242)
            (9.868740588092304e15,6.5283726703778475)
        }
        ;
    \addlegendentry {soHMT}
    \addplot[color={olive}, mark={square}]
        coordinates {
            (131.1401347060699,2.2674550557383615)
            (12267.747919228053,2.8808635161048954)
            (1.146668050078252e6,3.411388476396797)
            (1.1798832682632694e8,3.617569685617334)
            (1.0736419084607573e10,3.992788355365022)
            (1.04216734973036e12,3.97697942482108)
            (1.0061918944915794e14,4.835868376508215)
            (9.868740588092304e15,6.451222109862123)
        }
        ;
    \addlegendentry {pHMT}
\end{axis}
\end{tikzpicture}
\begin{tikzpicture}
\begin{axis}[footnotesize, height={5.6cm}, width={7.5cm}, grid={both}, xmode={log}, ymode={log}, legend pos={north west}, legend style={{font=\tiny}}, xtick={{1e2,1e6,1e10,1e14}}, ymin={1}, ymax={1.0e16}, ytick={{1e0,1e4,1e8,1e12,1e16}}, xlabel={$\kappa(AX)$}, ylabel={$\|A - \hat{A}_r\|_{\mathrm{F}} \,/\, \|A - A_r\|_{\mathrm{F}}$}]
    \addplot[color={violet}, mark={diamond}]
        coordinates {
            (131.1401347060699,3.8588620466143464)
            (12267.747919228053,5.1783957633520545)
            (1.146668050078252e6,6.141281909218966)
            (1.1798832682632694e8,6.373323996688463)
            (1.0736419084607573e10,7.698318799874279)
            (1.04216734973036e12,7.327660842029287)
            (1.0061918944915794e14,8.15819256574404)
            (9.868740588092304e15,10.924965782590865)
        }
        ;
    \addlegendentry {GN}
    \addplot[color={gray}, mark={x}]
        coordinates {
            (131.1401347060699,3.8588620466143446)
            (12267.747919228053,5.178395763363849)
            (1.146668050078252e6,6.141281956915456)
            (1.1798832682632694e8,6.373289675062654)
            (1.0736419084607573e10,210.51241285869563)
            (1.04216734973036e12,2.2473464853513814e6)
            (1.0061918944915794e14,1.3750076060425468e10)
            (9.868740588092304e15,9.089926805361317e13)
        }
        ;
    \addlegendentry {GN unstable}
    \addplot[color={purple}, mark={asterisk}]
        coordinates {
            (131.1401347060699,3.8588620466143473)
            (12267.747919228053,5.178395763352046)
            (1.146668050078252e6,6.141281909219288)
            (1.1798832682632694e8,6.37332399680378)
            (1.0736419084607573e10,7.6983188054255605)
            (1.04216734973036e12,7.327667111411593)
            (1.0061918944915794e14,8.157664737680772)
            (9.868740588092304e15,10.937287475329256)
        }
        ;
    \addlegendentry {soGN}
    \addplot[color={orange}, mark={star}]
        coordinates {
            (131.1401347060699,3.8588620466144006)
            (12267.747919228053,5.178395763429593)
            (1.146668050078252e6,6.141280028397533)
            (1.1798832682632694e8,6.372983002852747)
            (1.0736419084607573e10,1928.3589094624012)
            (1.04216734973036e12,1.482337394111209e7)
            (1.0061918944915794e14,1.7048557316205466e11)
            (9.868740588092304e15,8.292058434693435e14)
        }
        ;
    \addlegendentry {soGN (RGS)}
    \addplot[color={pink!80!black}, mark={pentagon}]
        coordinates {
            (131.1401347060699,3.8588620466143446)
            (12267.747919228053,5.178395763352423)
            (1.146668050078252e6,6.141281909263599)
            (1.1798832682632694e8,6.373323994529315)
            (1.0736419084607573e10,7.698318930581291)
            (1.04216734973036e12,7.327717993760319)
            (1.0061918944915794e14,8.161366092317781)
            (9.868740588092304e15,10.025863315159922)
        }
        ;
    \addlegendentry {soGN (RGS, full)}
\end{axis}
\end{tikzpicture}

\begin{tikzpicture}
\begin{axis}[footnotesize, height={5.6cm}, width={7.5cm}, grid={both}, xmode={log}, ymode={log}, legend pos={north west}, legend style={{font=\tiny}}, xtick={{1e2,1e6,1e10,1e14}}, ymin={1.0e-16}, ymax={1.0e16}, ytick={{1e-16,1e-12,1e-8,1e-4,1e0}}, xlabel={$\kappa(AX)$}, ylabel={}]
    \addplot[color={teal}, mark={o}]
        coordinates {
            (131.1401347060699,3.7190365624850546e-14)
            (12267.747919228053,1.895827514337068e-12)
            (1.146668050078252e6,1.260130088048678e-10)
            (1.1798832682632694e8,1.1357196583310334e-8)
            (1.0736419084607573e10,8.199567388934793e-7)
            (1.04216734973036e12,8.162629609679264e-5)
            (1.0061918944915794e14,0.008251571084379702)
            (9.868740588092304e15,0.5035270154615689)
        }
        ;
    \addlegendentry {HMT: $\|I - Q^TQ\|_2$}
    \addplot[color={olive}, mark={square}]
        coordinates {
            (131.1401347060699,7.938575224325491e-15)
            (12267.747919228053,8.560155314422151e-15)
            (1.146668050078252e6,8.426399553392155e-15)
            (1.1798832682632694e8,8.553851724737337e-15)
            (1.0736419084607573e10,8.915156071728621e-15)
            (1.04216734973036e12,7.390756390220293e-15)
            (1.0061918944915794e14,8.602433611165767e-15)
            (9.868740588092304e15,9.737716356253683e-15)
        }
        ;
    \addlegendentry {pHMT: $\|I - Q^TQ\|_2$}
    \addplot[color={brown}, mark={triangle}]
        coordinates {
            (131.1401347060699,6.069108828348142e-14)
            (12267.747919228053,3.6051918901036057e-12)
            (1.146668050078252e6,2.9363092162734924e-10)
            (1.1798832682632694e8,2.6471362263176434e-8)
            (1.0736419084607573e10,2.471658831224765e-6)
            (1.04216734973036e12,0.0002213879437022853)
            (1.0061918944915794e14,0.017850934699705234)
            (9.868740588092304e15,1.9121495887549722)
        }
        ;
    \addlegendentry {soHMT: $\|I - (Y^TQ)^T(Y^TQ)\|_2$}
    \addplot[color={brown}, mark={triangle}, dashed]
        coordinates {
            (131.1401347060699,8.271074492459988)
            (12267.747919228053,8.117125480732366)
            (1.146668050078252e6,9.290996585884361)
            (1.1798832682632694e8,8.773457179074017)
            (1.0736419084607573e10,9.315965628369096)
            (1.04216734973036e12,9.204020383991509)
            (1.0061918944915794e14,9.11722745406464)
            (9.868740588092304e15,8.715209142058336)
        }
        ;
    \addlegendentry {soHMT: $\kappa(Q)$}
\end{axis}
\end{tikzpicture}
\begin{tikzpicture}
\begin{axis}[footnotesize, height={5.6cm}, width={7.5cm}, grid={both}, xmode={log}, ymode={log}, legend pos={north west}, legend style={{font=\tiny}}, xtick={{1e2,1e6,1e10,1e14}}, ymin={1.0e-16}, ymax={1.0e16}, ytick={{1e-16,1e-12,1e-8,1e-4,1e0}}, xlabel={$\kappa(AX)$}, ylabel={}]
    \addplot[color={purple}, mark={asterisk}]
        coordinates {
            (131.1401347060699,6.069108828348142e-14)
            (12267.747919228053,3.6051918901036057e-12)
            (1.146668050078252e6,2.9363092162734924e-10)
            (1.1798832682632694e8,2.6471362263176434e-8)
            (1.0736419084607573e10,2.471658831224765e-6)
            (1.04216734973036e12,0.0002213879437022853)
            (1.0061918944915794e14,0.017850934699705234)
            (9.868740588092304e15,1.9121495887549722)
        }
        ;
    \addlegendentry {soGN: $\|I - (Y^TQ)^T(Y^TQ)\|_2$}
    \addplot[color={purple}, mark={asterisk}, dashed]
        coordinates {
            (131.1401347060699,8.271074492459988)
            (12267.747919228053,8.117125480732366)
            (1.146668050078252e6,9.290996585884361)
            (1.1798832682632694e8,8.773457179074017)
            (1.0736419084607573e10,9.315965628369096)
            (1.04216734973036e12,9.204020383991509)
            (1.0061918944915794e14,9.11722745406464)
            (9.868740588092304e15,8.715209142058336)
        }
        ;
    \addlegendentry {soGN: $\kappa(Q)$}
    \addplot[color={orange}, mark={star}]
        coordinates {
            (131.1401347060699,3.674689679304185e-14)
            (12267.747919228053,1.8696567728995668e-12)
            (1.146668050078252e6,1.5600065496234366e-10)
            (1.1798832682632694e8,9.74110180843127e-9)
            (1.0736419084607573e10,8.359548369162819e-7)
            (1.04216734973036e12,6.739780767639361e-5)
            (1.0061918944915794e14,0.0056258415971227535)
            (9.868740588092304e15,0.4597371696279405)
        }
        ;
    \addlegendentry {soGN (RGS): $\|I - (Y^TQ)^T(Y^TQ)\|_2$}
    \addplot[color={orange}, mark={star}, dashed]
        coordinates {
            (131.1401347060699,8.271074492459963)
            (12267.747919228053,8.117125480732156)
            (1.146668050078252e6,9.290996586050943)
            (1.1798832682632694e8,8.773457164214369)
            (1.0736419084607573e10,9.315965331016347)
            (1.04216734973036e12,9.20407927373624)
            (1.0061918944915794e14,9.118780241236536)
            (9.868740588092304e15,8.672817659812992)
        }
        ;
    \addlegendentry {soGN (RGS): $\kappa(Q)$}
\end{axis}
\end{tikzpicture}
\end{figure}

We take a matrix $A \in \Rnm{600}{600}$ whose singular values decay geometrically from $1$ to $\kappa^{-1}$ over the first $\rdim = 50$ indices, followed by a slow polynomial tail, so that $\kappa(AX) \approx \kappa$, with $\kappa$ from $10^2$ to $10^{16}$ and $\ldim = 0.5\rdim$. HMT uses MGS, GN a Householder QR of the core sketch, and soHMT, pHMT and soGN use RCholeskyQR; we also run soGN with RGS, in the form $QS^T(Y^TA)$ of \cref{eq:soGN} and with the full oblique projector of \cref{rq:soGN_full}. GN is evaluated in the stable order of \cite{NakatsukasaFaststablerandomized2020}, and in the unstable order where the core matrix is formed explicitly,
\begin{equation}
    \label{eq:GN_unstable}
    \Arh{\GN} = (AX)(R^{-1}Q^T)(Y^TA).
\end{equation}
Errors are medians over $10$ draws of $X$ and $Y^T$, relative to the optimal error $\fnorm{A - \Ar}$, which decreases from $6.7 \cdot 10^{-2}$ to $6.7 \cdot 10^{-16}$. We also report diagnostics measured on the computed bases: $\enorm{I - Q^TQ}$ for HMT and pHMT and, for the sketch-orthonormal bases, $\enorm{I - (Y^TQ)^T(Y^TQ)}$ and $\kappa(Q)$, which controls the Cholesky factorization of soHMT by \cref{lem:cond_loss_sketchortho}. \Cref{fig:stability} shows the following.
\begin{itemize}
    \item Up to $\kappa(AX) \approx 10^8$, the double-pass methods share an error $2.3$ to $3.6$ times the optimal one, and the single-pass methods an error about $1.75$ times larger, which is consistent with the upper bounds of \cref{thm:soGN,thm:soGN_isotropic}; on this logarithmic scale, this factor is a small offset between the two top panels.
    \item Beyond that, HMT degrades, up to $6 \cdot 10^{14}$ times the optimal error at $\kappa(AX) \approx 10^{16}$, as the loss of orthogonality of its MGS basis grows like $u\,\kappa(AX)$. GN in the unstable order degrades similarly, as warned in \cite{NakatsukasaFaststablerandomized2020}, whereas GN in the stable order remains accurate: soGN does not repair GN, it makes the evaluation order irrelevant, since $R$ cancels in \cref{eq:soGN}.
    \item soHMT, pHMT, soGN with RCholeskyQR, which is stable GN, and soGN with RGS in the full form remain accurate throughout; the mild growth of the ratios at $\kappa(AX) \approx 10^{16}$ reflects the optimal error reaching the unit roundoff. Their bases do not remain sketch-orthonormal, as the loss grows like $u\,\kappa(AX)$ and exceeds $1$ at $\kappa(AX) \approx 10^{16}$, but $\kappa(Q) \approx 9$ stays bounded: this is predicted by \cref{lem:cond_loss_sketchortho} while the loss is below $1$ (with $\eps \approx 0.82$ from \cref{eq:eps_estimate}, the lemma gives $\kappa(Q) \leq 9.9$ for a negligible loss), and consistent with the analyses of \cite{BalabanovRandomizedGramSchmidt2022,Balabanov2022RandomizedCholeskyQR,Higgins2023AnalysisRandomizedHouseholder} beyond. A bounded $\kappa(Q)$ is all that soHMT needs, its projector being exact for any full-rank basis.
    \item soGN with RGS in the form $QS^T(Y^TA)$ degrades like HMT, since this form relies on $S^TS = I$ (\cref{rq:soGN_full}); the full oblique projector removes this dependence, as the full orthogonal projector does for soHMT.
\end{itemize}
HMT could be repaired by the full projector, as in soHMT, or by a more stable orthogonalization such as CGS2 or Householder QR, at the price of more flops; the sketch-orthonormal methods are stable without additional cost, as the next experiment shows.

\subsection{Execution time relative to HMT}
\label{sec:exp_time}

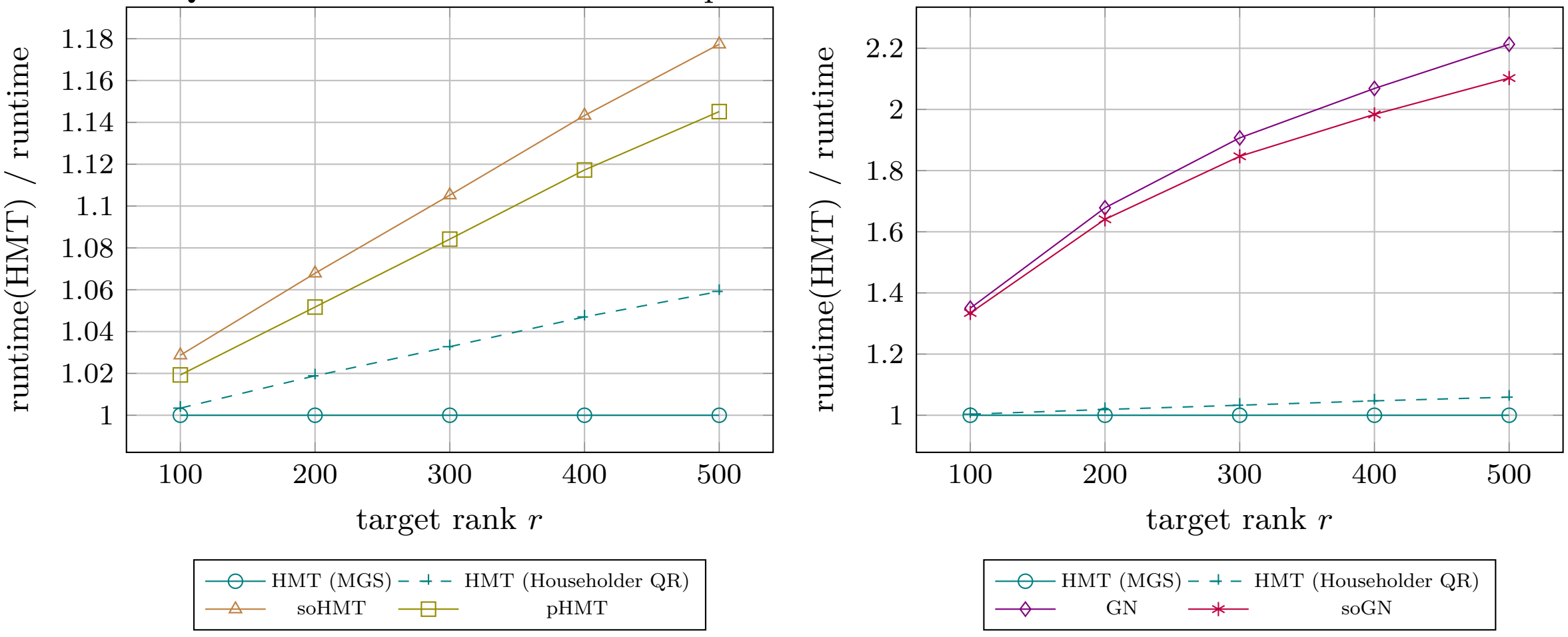
\begin{figure}[!ht]
    \caption{Speed-up over HMT with MGS for the low-rank approximation of $A \in \Rnm{20000}{5000}$ and target ranks $\rdim$ from $100$ to $500$, medians over seven runs. \textbf{Left:} double-pass methods. \textbf{Right:} single-pass methods. HMT with the Householder QR of LAPACK is shown in both panels as a second baseline.}
    \label{fig:double_pass_speed-up}
    \label{fig:single_pass_speed-up}
    \centering
\begin{tikzpicture}
\begin{axis}[footnotesize, height={6cm}, width={8cm}, xlabel={target rank $r$}, ylabel={runtime(HMT) / runtime}, grid={both}, legend style={{at={(0.5,-0.24)}, anchor=north, legend columns=2, nodes={scale=0.7, transform shape}}}, xtick={{100,200,300,400,500}}]
    \addplot[color={teal}, mark={o}, style={solid}]
        coordinates {
            (100,1.0)
            (200,1.0)
            (300,1.0)
            (400,1.0)
            (500,1.0)
        }
        ;
    \addlegendentry {HMT (MGS)}
    \addplot[color={teal}, mark={+}, style={dashed}]
        coordinates {
            (100,1.0034001235476957)
            (200,1.0188457868801104)
            (300,1.032776994394357)
            (400,1.0470090050858876)
            (500,1.0591827491414028)
        }
        ;
    \addlegendentry {HMT (Householder QR)}
    \addplot[color={brown}, mark={triangle}, style={solid}]
        coordinates {
            (100,1.028689462913154)
            (200,1.0678635361144915)
            (300,1.105219083270054)
            (400,1.1432812439140976)
            (500,1.1773334437793535)
        }
        ;
    \addlegendentry {soHMT}
    \addplot[color={olive}, mark={square}, style={solid}]
        coordinates {
            (100,1.0192716321141169)
            (200,1.0517200314707726)
            (300,1.084171001254914)
            (400,1.1172386303963455)
            (500,1.145152568336328)
        }
        ;
    \addlegendentry {pHMT}
\end{axis}
\end{tikzpicture}
\begin{tikzpicture}
\begin{axis}[footnotesize, height={6cm}, width={8cm}, xlabel={target rank $r$}, ylabel={runtime(HMT) / runtime}, grid={both}, legend style={{at={(0.5,-0.24)}, anchor=north, legend columns=2, nodes={scale=0.7, transform shape}}}, xtick={{100,200,300,400,500}}]
    \addplot[color={teal}, mark={o}, style={solid}]
        coordinates {
            (100,1.0)
            (200,1.0)
            (300,1.0)
            (400,1.0)
            (500,1.0)
        }
        ;
    \addlegendentry {HMT (MGS)}
    \addplot[color={teal}, mark={+}, style={dashed}]
        coordinates {
            (100,1.0034001235476957)
            (200,1.0188457868801104)
            (300,1.032776994394357)
            (400,1.0470090050858876)
            (500,1.0591827491414028)
        }
        ;
    \addlegendentry {HMT (Householder QR)}
    \addplot[color={violet}, mark={diamond}, style={solid}]
        coordinates {
            (100,1.3500402857055895)
            (200,1.6783107011063576)
            (300,1.9069540747445854)
            (400,2.0685197322262177)
            (500,2.2130839184127415)
        }
        ;
    \addlegendentry {GN}
    \addplot[color={purple}, mark={asterisk}, style={solid}]
        coordinates {
            (100,1.3344300148498853)
            (200,1.64063616493714)
            (300,1.8467489151336667)
            (400,1.9837894298897938)
            (500,2.1026097798488004)
        }
        ;
    \addlegendentry {soGN}
\end{axis}
\end{tikzpicture}
\end{figure}

We now measure the speed-up over HMT, that is the execution time of HMT divided by that of each method, so that values above $1$ mean that a method is faster than HMT. The matrix $A \in \Rnm{20000}{5000}$ has singular values $\sigma_i = \econst^{-10i/n}$, the target rank $\rdim$ ranges from $100$ to $500$, and $\ldim = 0.5\rdim$. HMT uses MGS as in \cref{sec:exp_doublepass}, and we also report HMT with the blocked Householder QR of LAPACK, a stronger baseline. GN uses the latter on the core sketch, and soHMT, pHMT and soGN use RCholeskyQR. All computations are done in Julia with single-threaded BLAS on an Apple M3 Max processor. The products $AX$, $Q^TA$ and $Y^TA$ are the same operations in all the methods that need them; they are timed once per run and shared, so that the ratios only reflect the differences between the methods. We report medians over seven runs in \cref{fig:double_pass_speed-up}.

In the double-pass setting (left panel), soHMT is the fastest method, followed by pHMT, which performs an additional triangular solve. The speed-up of soHMT over HMT with MGS grows with the rank, from $1.03$ to $1.18$, and it remains between $1.03$ and $1.11$ over HMT with Householder QR. This gain does not come from the flop count, which is the same for soHMT and for HMT with MGS up to the sketching term (\cref{eq:costHMT,eq:costsoHMT}), but from the BLAS3 kernels of RCholeskyQR: at $\rdim = 500$, orthogonalizing $AX$ takes $0.91$ seconds with MGS and $0.66$ with Householder QR, while sketch-orthonormalizing it takes $0.15$ seconds. The overall speed-up is moderate because the two products with $A$ dominate the execution time. As soHMT also has the accuracy of HMT and is robust to an ill-conditioned sample, it is a method of choice for double-pass low-rank approximation.

In the single-pass setting (right panel), GN and soGN are $1.3$ times faster than HMT at $\rdim = 100$, and more than twice as fast at $\rdim = 500$, with speed-ups of $2.21$ and $2.10$. Most of this gain comes from replacing the dense product $Q^TA$ of HMT by the product $Y^TA$ with a Sparse Sign matrix, whose cost hardly depends on $\rdim$. GN is the fastest method since it only orthogonalizes the small core sketch, but soGN stays within $5\%$ of its execution time: with RCholeskyQR, forming the sketch-orthonormal basis needed by the SVD of \cref{sec:YYtSVD} is almost free. The price to pay for a single pass is a larger error than with double-pass methods, as quantified by \cref{thm:soGN,thm:soGN_isotropic}.

\subsection{Single-pass singular values: accuracy versus cost}
\label{sec:exp_svd}

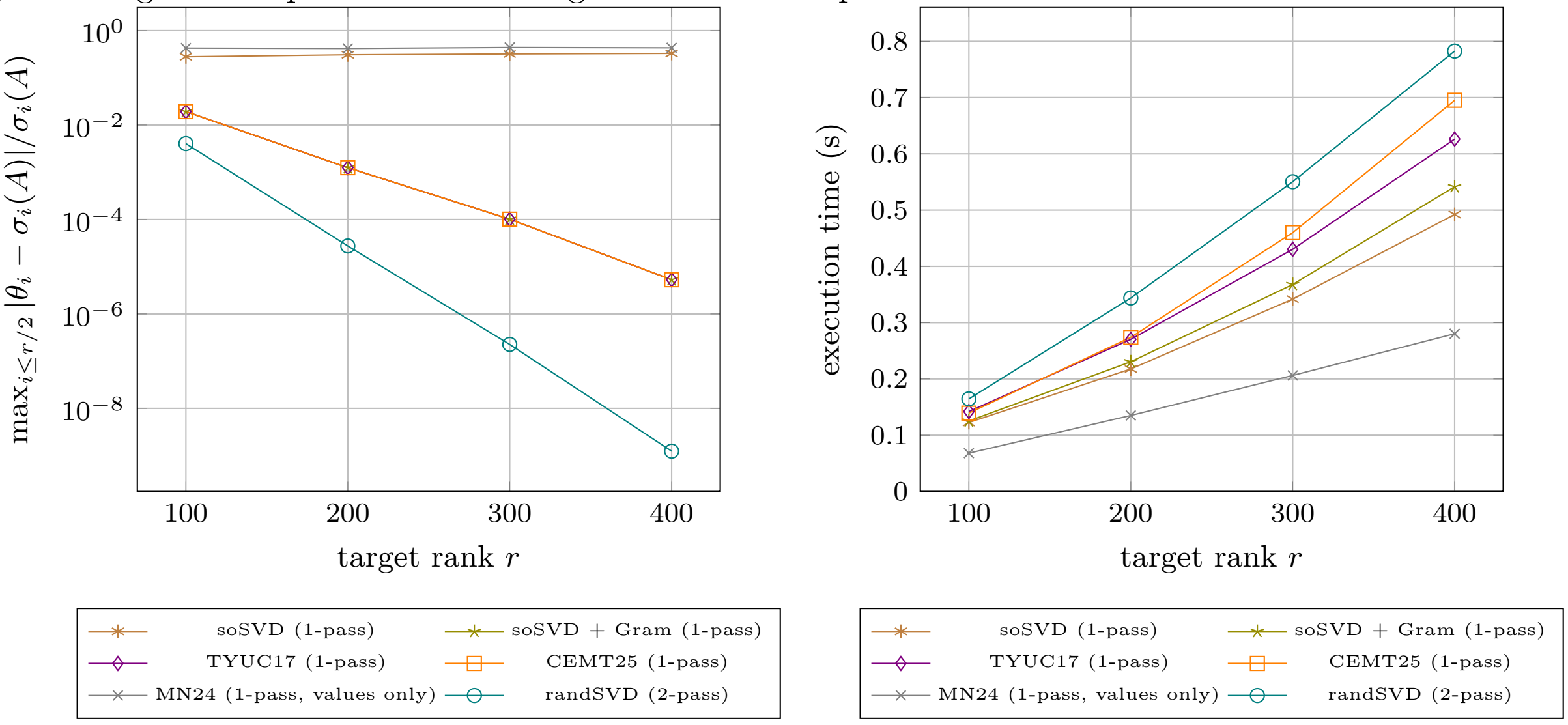
\begin{figure}
    \caption{Single-pass SVD of a low-rank approximation of $A \in \Rnm{6000}{3000}$ with $\sigma_i(A) = \econst^{-i/20}$, medians over nine runs. \textbf{Left:} relative error on the dominant half of the computed spectrum. The curves of soSVD + Gram, TYUC17 and CEMT25 overlap, as these methods compute the SVD of the same approximation. \textbf{Right:} execution time, including the computation of the singular vectors except for MN24.}
    \label{fig:svd_comparison}
    \centering
\begin{tikzpicture}
\begin{axis}[footnotesize, height={6.5cm}, width={7.5cm}, grid={major}, ymode={log}, ytick={{1e-10,1e-8,1e-6,1e-4,1e-2,1e0}}, legend style={{at={(0.5,-0.24)}, anchor=north, legend columns=2, font=\tiny}}, xtick={{100,200,300,400}}, xlabel={target rank $r$}, ylabel={$\max_{i \leq r/2} |\theta_i - \sigma_i(A)| / \sigma_i(A)$}]
    \addplot[color={brown}, mark={asterisk}]
        coordinates {
            (100,0.2786791166107074)
            (200,0.3069605851933733)
            (300,0.31973532812756494)
            (400,0.3282044956518663)
        }
        ;
    \addlegendentry {soSVD (1-pass)}
    \addplot[color={olive}, mark={star}]
        coordinates {
            (100,0.019222511429233372)
            (200,0.0012489598428220112)
            (300,0.0001014085053475858)
            (400,5.294083572128105e-6)
        }
        ;
    \addlegendentry {soSVD + Gram (1-pass)}
    \addplot[color={violet}, mark={diamond}]
        coordinates {
            (100,0.01922251142923701)
            (200,0.0012489598428134093)
            (300,0.00010140850517766171)
            (400,5.294082670648311e-6)
        }
        ;
    \addlegendentry {TYUC17 (1-pass)}
    \addplot[color={orange}, mark={square}]
        coordinates {
            (100,0.019222511429237303)
            (200,0.001248959842812603)
            (300,0.00010140850517446898)
            (400,5.294082669059693e-6)
        }
        ;
    \addlegendentry {CEMT25 (1-pass)}
    \addplot[color={gray}, mark={x}]
        coordinates {
            (100,0.4259325154766738)
            (200,0.4180190764665156)
            (300,0.4392674812974563)
            (400,0.4319987922224077)
        }
        ;
    \addlegendentry {MN24 (1-pass, values only)}
    \addplot[color={teal}, mark={o}]
        coordinates {
            (100,0.004035591789461984)
            (200,2.748312435657267e-5)
            (300,2.258579697298913e-7)
            (400,1.242259791573143e-9)
        }
        ;
    \addlegendentry {randSVD (2-pass)}
\end{axis}
\end{tikzpicture}
\begin{tikzpicture}
\begin{axis}[footnotesize, height={6.5cm}, width={7.5cm}, grid={both}, ymin={0}, legend style={{at={(0.5,-0.24)}, anchor=north, legend columns=2, font=\tiny}}, xtick={{100,200,300,400}}, xlabel={target rank $r$}, ylabel={execution time (s)}]
    \addplot[color={brown}, mark={asterisk}]
        coordinates {
            (100,0.122602917)
            (200,0.217746584)
            (300,0.341912125)
            (400,0.4922705)
        }
        ;
    \addlegendentry {soSVD (1-pass)}
    \addplot[color={olive}, mark={star}]
        coordinates {
            (100,0.125314791)
            (200,0.230514458)
            (300,0.367884)
            (400,0.541589667)
        }
        ;
    \addlegendentry {soSVD + Gram (1-pass)}
    \addplot[color={violet}, mark={diamond}]
        coordinates {
            (100,0.142121958)
            (200,0.270416959)
            (300,0.43044575)
            (400,0.626255417)
        }
        ;
    \addlegendentry {TYUC17 (1-pass)}
    \addplot[color={orange}, mark={square}]
        coordinates {
            (100,0.139300542)
            (200,0.273946667)
            (300,0.4599875)
            (400,0.69513275)
        }
        ;
    \addlegendentry {CEMT25 (1-pass)}
    \addplot[color={gray}, mark={x}]
        coordinates {
            (100,0.068192666)
            (200,0.135104917)
            (300,0.206258)
            (400,0.280331958)
        }
        ;
    \addlegendentry {MN24 (1-pass, values only)}
    \addplot[color={teal}, mark={o}]
        coordinates {
            (100,0.164552709)
            (200,0.343897708)
            (300,0.550467709)
            (400,0.782672708)
        }
        ;
    \addlegendentry {randSVD (2-pass)}
\end{axis}
\end{tikzpicture}
\end{figure}

We close with the experiment that motivates \cref{sec:YYtSVD}: computing an SVD of a low-rank approximation of $A$ in a single pass. We consider $A \in \Rnm{6000}{3000}$ with $\sigma_i(A) = \econst^{-i/20}$ and target ranks $\rdim$ from $100$ to $400$, with $\ldim = 0.5 \rdim$ and $d = 2.25 \rdim$, and we compare six procedures:
\begin{enumerate}
    \item soSVD, \cref{alg:soSVD_soGN}: single-pass, approximate singular values $\sigma_i(M)$ with sketch-orthonormal factors;
    \item soSVD + Gram, \cref{alg:soSVD_soGN} with its optional last step (\cref{prop:soSVD_gram}): single-pass, exact SVD of $\Arh{\soGN}$ without $\ell_2$-orthonormalization in the large dimensions;
    \item TYUC17 \cite[Section~5]{TroppPracticalSketchingAlgorithms2017}: single-pass, exact SVD of the same approximation from an $\ell_2$-orthonormal basis of $AX$ and the dense SVD of an $\rdim \times n$ matrix;
    \item CEMT25 \cite[Algorithm~5]{Camano2025FasterLinearAlgebra}: single-pass, exact SVD of the same approximation from $\ell_2$-orthonormal bases of $AX$ and $(Y^TA)^T$;
    \item MN24 \cite{Meier2024Fastrandomizednumerical}: single-pass, singular values of the core sketch $Y^TAX$, without singular vectors;
    \item randSVD \cite{HalkoFindingStructureRandomness2011}: the double-pass randomized SVD, as a reference.
\end{enumerate}
The sketch-orthonormalizations use RCholeskyQR, and the $\ell_2$-orthonormalizations use the blocked Householder QR of LAPACK. We report the relative error $\max_{i \leq \rdim/2} |\theta_i - \sigma_i(A)| / \sigma_i(A)$ on the dominant half of the computed spectrum, and the execution time in the setting of \cref{sec:exp_time}. This time includes the products with $A$ and the explicit computation of the left and right factors, except for MN24, which only provides values. The medians over nine runs are given in \cref{fig:svd_comparison}.

The methods fall into two groups. The values computed from sketched quantities only, by soSVD and MN24, do not improve with $\rdim$: their relative errors stay around $0.3$ and $0.43$, respectively. This is consistent with \cref{th:double_sketched_SVD_approx}, in which the accuracy of $\sigma_i(M)$ is controlled by the distortions $\eps_Y$ and $\eps_\Psi$, which depend on the ratio between the sketching dimensions and $\rdim$, not on $\rdim$ itself. Enlarging the sketches does improve the accuracy, as shown by the following medians over fifteen runs at $\rdim = 200$, with $d = 1.5(\rdim + \ldim)$ and $\eps_Y$ estimated by \cref{eq:eps_estimate}:

\begin{center}
\begin{tabular}{|l|c|c|c|c|c|}
    \hline
    $\ldim / \rdim$ & $0.5$ & $1$ & $2$ & $4$ & $8$ \\
    \hline
    $\eps_Y$ (estimated) & $0.82$ & $0.71$ & $0.58$ & $0.45$ & $0.33$ \\
    soSVD relative error & $0.31$ & $0.24$ & $0.19$ & $0.14$ & $0.11$ \\
    time (s) & $0.22$ & $0.24$ & $0.28$ & $0.43$ & $1.23$ \\
    \hline
\end{tabular}
\end{center}

\noindent The error is roughly proportional to $\eps_Y$, between $0.31\,\eps_Y$ and $0.38\,\eps_Y$, which is well below the worst case allowed by \cref{th:double_sketched_SVD_approx}. A relative accuracy of a few percent would thus require a sketch about a hundred times larger than $\rdim$, which is out of reach in practice. The values $\sigma_i(M)$, like those of MN24, therefore provide the order of magnitude and the decay profile of the spectrum rather than accurate singular values.

The other methods compute the exact SVD of a low-rank approximation of $A$, and their accuracy improves with $\rdim$, as that of the approximation itself. At $\rdim = 400$, the double-pass randSVD reaches a relative error of $1.2 \cdot 10^{-9}$, and the three single-pass methods soSVD + Gram, TYUC17 and CEMT25 all reach $5.3 \cdot 10^{-6}$. These three methods compute the SVD of the same approximation $\Arh{\GN} = \Arh{\soGN}$, and their dominant singular values agree to within $5 \cdot 10^{-12}$ in relative terms over all runs, which confirms numerically the accuracy of the Gram correction of \cref{prop:soSVD_gram}. Among them, soSVD + Gram is the fastest: TYUC17 takes $14\%$ to $17\%$ more time, and CEMT25 $11\%$ to $28\%$ more, the gap with the latter growing with $\rdim$.

The Gram correction itself is inexpensive: soSVD + Gram takes only $2\%$ to $10\%$ more time than soSVD, for an error smaller by one to five orders of magnitude. The exact variant should therefore be preferred as soon as a factorization is needed. When only the order of magnitude of the singular values is of interest, MN24 is about $1.7$ times faster than soSVD, for an error larger by $30\%$ to $50\%$.

\section{Conclusion}
\label{sec:ccl}

In this work, we have studied randomized low-rank approximation from the point of view of the basis of the sample $B = AX$. Characterizing HMT and GN as least squares problems in the true and in the sketched Frobenius norm shows that this basis is a purely computational choice, and we have proposed to take it sketch-orthonormal, computed by procedures such as RGS or RCholeskyQR \cite{BalabanovRandomizedGramSchmidt2022,Balabanov2022RandomizedCholeskyQR,Higgins2023AnalysisRandomizedHouseholder}.

In the double-pass setting, the soHMT method of \cref{alg:soHMT} has the same approximation error as HMT. Its use of the full projector $Q(Q^TQ)^\dag Q^T$, made affordable and stable by the conditioning of sketch-orthonormal bases (\cref{lem:cond_loss_sketchortho}), makes it robust to the loss of orthogonality that degrades HMT implemented with MGS (\cref{fig:stability}), at a similar or lower cost in our experiments (\cref{fig:double_pass_speed-up}). The pHMT variant, which coincides with HMT using RCholeskyQR2, shares this robustness.

In the single-pass setting, the soGN method of \cref{alg:soGN} is a rewriting of GN in which the triangular factor cancels algebraically, so that no evaluation order can degrade the result. GN evaluated in the stable order of \cite{NakatsukasaFaststablerandomized2020} is equally accurate, and coincides with soGN when RCholeskyQR is used. With the full oblique projector of \cref{rq:soGN_full}, soGN remains as accurate whatever the sketch-orthonormalization procedure, even when the computed basis loses its sketch-orthonormality. We have bounded the soGN error for Gaussian and for general isotropic sketching matrices (\cref{thm:soGN,thm:soGN_isotropic}). Most importantly, the two sketch-orthonormal factors of soGN yield a single-pass SVD of the approximation without computing any $\ell_2$-orthonormal basis in the large dimensions. The sketch-orthonormal SVD of \cref{alg:soSVD_soGN} provides singular values that are accurate up to the distortion factors of the embeddings (\cref{th:double_sketched_SVD_approx}), which in practice gives their order of magnitude and the decay profile of the spectrum, while two additional Gram matrices give the exact singular values of $\Arh{\soGN}$ (\cref{prop:soSVD_gram}). In our experiments, the exact SVD is hardly more expensive than the approximate one, and matches the accuracy of the single-pass SVDs of \cite{TroppPracticalSketchingAlgorithms2017,Camano2025FasterLinearAlgebra} at a lower cost.

Future work includes a rounding error analysis of the sketch-orthonormal methods, going beyond the conditioning argument of \cref{lem:cond_loss_sketchortho}, as well as implementations on large-scale parallel architectures, where the reduced number of synchronizations of sketch-orthonormalization procedures should matter most.

\section*{Acknowledgements}
The author would like to thank Laura Grigori for suggesting this line of research and for many insightful discussions on the subject.

\appendix

\section{Proofs of the soGN error bounds}
\label{app:proofs}

We give here the proofs of \cref{thm:soGN,thm:soGN_isotropic}. The first one uses the following properties of Gaussian matrices, which we adapt from \cite[Propositions 10.1 and 10.2]{HalkoFindingStructureRandomness2011} by allowing the matrices $S$ and $T$ to be random.
\begin{lemma}[Gaussian matrices]
    \label[lemma]{lem:gaussian}
    Let $G$ be a standard Gaussian matrix. If $U$ and $V$ have orthonormal columns, then $U^TGV$ is a standard Gaussian matrix. Moreover, for any matrices $S$ and $T$, potentially random, such that $S$, $T$ and $G$ are mutually independent,
    \begin{equation}
        \Expect \fnormsq{ SGT } = \Expect  \fnormsq{S} \, \Expect  \fnormsq{T}.
        \label{eqn:avg-fnormsq}
    \end{equation}
\end{lemma}
\begin{proof}
    The first property and the identity $\Expect \fnormsq{SGT} = \fnormsq{S} \fnormsq{T}$ for fixed $S$ and $T$ are given in \cite[Propositions 10.1 and 10.2]{HalkoFindingStructureRandomness2011}. By the law of total expectation, conditioning on the pair $(S,T)$, which is independent of $G$, yields $\Expect \fnormsq{SGT} = \Expect [\fnormsq{S} \fnormsq{T}]$, and the independence of $S$ and $T$ separates the expectation of the product.
\end{proof}

\begin{proof}[Proof of \cref{thm:soGN}]
    We first record three observations that organize the probabilistic argument. Condition on $X$; since $\rank(A) \geq \rov$, the matrix $AX$ has full column rank almost surely. Let $Q_0 \in \Rnm{m}{(\rov)}$ be the orthonormal factor of a deterministic QR factorization of $AX$, and let $Q_\perp$ be an orthonormal basis of the orthogonal complement of $\Span{AX}$ in $\Rn{m}$.
    \begin{enumerate}
        \item $Y^TQ_0$ and $Y^TQ_\perp$ are independent: they are jointly Gaussian with zero cross-covariance, as sketches of matrices whose columns are mutually orthonormal.
        \item The sketch-orthonormal factorization $AX = QR$ computed with $Y^T$ satisfies $Q = AXR^{-1} = Q_0 (R_0 R^{-1})$, where $AX = Q_0 R_0$ and $R$ is determined by $Y^TAX = (Y^TQ_0)R_0$. Hence $Q$, and therefore its sketch $S = Y^TQ$, is a measurable function of $Y^TQ_0$: both are independent of $Y^TQ_\perp$.
        \item The event $\mathcal{E}_\eps$ only involves the quantities $\norm{Y^Tx}$ for $x \in \Span{Q_0}$, so it is also a measurable function of $Y^TQ_0$, and is independent of $Y^TQ_\perp$. Moreover, by rotational invariance of the Gaussian distribution, $\Probe{\mathcal{E}_\eps \,\vert\, X}$ does not depend on $X$, so $\mathcal{E}_\eps$ is independent of $X$.
    \end{enumerate}
    On $\mathcal{E}_\eps$ with $\eps < 1$, the sketch $Y^TQ$ has full column rank, which requires $\ldim \geq \oversa$, and $S = Y^TQ \in \Rnm{(\rdim+\ldim)}{(\rov)}$ has orthonormal columns, so that $\fnormsq{S} = \rov$ deterministically.

    We now derive the algebraic identity underlying the bound. We have $\EArh{\soGN} = A - Q(Y^TQ)^\dag Y^TA = (I-P_{\rm soGN})A$ where $P_{\rm soGN} = Q(Y^TQ)^\dag Y^T$ is an oblique projector onto the range of $Q$, which is the range of $AX$. We want the orthogonal projector $P_{\rm HMT} = Q(Q^TQ)^\dag Q^T$ to appear, so we write
    $$P_{\rm soGN}A = Q((Q^TQ)^\dag Q^T + Z)A$$
    where $Z = (Y^TQ)^\dag Y^T - (Q^TQ)^\dag Q^T$. Thus
    \begin{align*}
        \EArh{\soGN} & = (I-P_{\rm soGN})A = (I - Q((Q^TQ)^\dag Q^T +Z))A  \\
        & = (I - P_{\rm HMT})A - QZA = \EArh{\HMT} - QZA,
    \end{align*}
    so that $\EArh{\soGN}$ and $\EArh{\HMT}$ are linked. We now focus on the $QZA$ term. A simple calculation gives that $Z P_{\rm HMT} = 0$:
    \begin{align*}
        Z P_{\rm HMT} & = (Y^TQ)^\dag Y^T Q(Q^TQ)^\dag Q^T- (Q^TQ)^\dag Q^T Q(Q^TQ)^\dag Q^T \\
        & = (Q^TQ)^\dag Q^T - (Q^TQ)^\dag Q^T = 0,
    \end{align*}
    using $(Y^TQ)^\dag Y^T Q = I$ and $(Q^TQ)^\dag Q^T Q = I$. Using $A = P_{\rm HMT}A + (I-P_{\rm HMT})A$ gives
    \begin{align*}
        QZA & = QZ( P_{\rm HMT}A + (I-P_{\rm HMT})A) = QZ((I-P_{\rm HMT})A) \\
        & = Q((Y^TQ)^\dag Y^T - (Q^TQ)^\dag Q^T) (I-P_{\rm HMT})A \\
        & =  (Q(Y^TQ)^\dag Y^T - P_{\rm HMT}) (I-P_{\rm HMT})A = Q(Y^TQ)^\dag Y^T Q_\perp Q_\perp^T A,
    \end{align*}
    using that $(I-P_{\rm HMT}) = Q_\perp Q_\perp^T$ with the basis $Q_\perp$ introduced above, and $P_{\rm HMT} (I-P_{\rm HMT}) = 0$. Note that the identity $(Y^TQ)^\dag Y^TQ = I$ requires $Y^TQ$ to have full column rank, which holds on the event $\mathcal{E}_\eps$; the remainder of the proof is carried out on this event.
    Now, since $QZA$ is in the range of $Q$ and $\EArh{\HMT} = (I-P_{\rm HMT})A$ is in the orthogonal complement of the range of $Q$, the two terms are orthogonal. As such, we have
    \begin{align*}
        \fnorm{\EArh{\soGN}}^2 & = \fnorm{\EArh{\HMT} - QZA}^2 \\
        & = \fnorm{\EArh{\HMT}}^2 + \fnorm{QZA}^2 \quad \text{by Pythagoras} \\
        & = \fnorm{\EArh{\HMT}}^2 + \fnorm{Q(Y^TQ)^\dag (Y^TQ_\perp) Q_\perp^T A}^2.
    \end{align*}

    We now bound the right-most term. On $\mathcal{E}_\eps$, the Frobenius norm is almost invariant under multiplication by the sketch-orthonormal $Q$: for any matrix $B$ with $\rov$ rows,
    \begin{align*}
        \fnorm{Q B}^2 = \sum_{i = 1}^{n} \norm{QBe_i}^2  \leq  \sum_{i = 1}^{n} \frac{1}{(1-\epsilon)^2} \norm{Y^TQBe_i}^2
        =  \frac{1}{(1-\epsilon)^2} \sum_{i = 1}^{n}  \norm{SBe_i}^2  = \frac{1}{(1-\epsilon)^2} \fnorm{B}^2,
    \end{align*}
    using that $QBe_i \in \Span{AX}$, the $\epsilon$-embedding property, and the orthonormality of the columns of $S = Y^TQ$. We apply this bound with $B = (Y^TQ)^\dag (Y^TQ_\perp) Q_\perp^T A = S^T (Y^TQ_\perp) Q_\perp^T A$, and we are left with bounding
    $$\Expect \left[ \fnormsq{S^T (Y^TQ_\perp) Q_\perp^T A} \,\middle\vert\, X, \mathcal{E}_\eps \right].$$
    Write $Y^TQ_\perp = \frac{1}{\sqrt{\rdim + \ldim}} GQ_\perp$, where $GQ_\perp$ is standard Gaussian and, by the observations at the beginning of the proof, independent of the pair $(S, \mathbf{1}_{\mathcal{E}_\eps})$ conditionally on $X$. Conditioning further on $S$ and applying \cref{eqn:avg-fnormsq} gives
    \begin{align*}
        \Expect \left[ \fnormsq{S^T (Y^TQ_\perp) Q_\perp^T A} \,\middle\vert\, X, \mathcal{E}_\eps \right] = \frac{1}{\rdim + \ldim} \, \fnormsq{S^T} \, \fnormsq{Q_\perp^T A } = \frac{\rov}{\rdim + \ldim} \fnormsq{\EArh{\HMT}},
    \end{align*}
    using that $\fnormsq{S^T} = \rov$ on $\mathcal{E}_\eps$ and $\fnormsq{Q_\perp^T A} = \fnormsq{Q_\perp Q_\perp^T A} = \fnormsq{\EArh{\HMT}}$, both quantities being deterministic given $X$. All in all,
    $$ \Expect \left[ \fnormsq{QZA} \,\middle\vert\, X, \mathcal{E}_\eps \right] \leq \frac{1}{(1-\epsilon)^2} \frac{\rov}{\rdim + \ldim} \fnormsq{\EArh{\HMT}}.$$
    Taking the expectation over $X$, which is independent of $\mathcal{E}_\eps$, and combining with the Pythagorean identity above yields
    $$  \Expect \left[ \fnormsq{\EArh{\soGN}} \,\middle\vert\, \mathcal{E}_\eps \right] \leq \left(1 +  \frac{1}{(1-\epsilon)^2} \frac{\rov}{\rdim + \ldim} \right) \Expect \fnormsq{\EArh{\HMT}}. $$
    Lastly, we use Jensen's inequality $\Expect [ \fnorm{\EArh{\soGN}} \vert \mathcal{E}_\eps ] \leq \sqrt{\Expect  [\fnormsq{\EArh{\soGN}} \vert \mathcal{E}_\eps ]}$ to obtain the desired result.
\end{proof}

\begin{proof}[Proof of \cref{thm:soGN_isotropic}]
    The algebraic part of the proof of \cref{thm:soGN} does not use any distributional assumption. It gives, on the event $\mathcal{E}_\eps$ and conditionally on $X$,
    $$\fnormsq{\EArh{\soGN}} = \fnormsq{\EArh{\HMT}} + \fnormsq{QZA}, \qquad QZA = Q S^T Y^T \EArh{\HMT},$$
    using $\EArh{\HMT} = Q_\perp Q_\perp^T A$ and $(Y^TQ)^\dag = S^T$. Applying the almost-invariance of the Frobenius norm under multiplication by the sketch-orthonormal $Q$, and then $\enorm{S^T} = 1$ since $S$ has orthonormal columns,
    $$\fnormsq{QZA} \leq \frac{1}{(1-\eps)^2} \fnormsq{S^T Y^T \EArh{\HMT}} \leq \frac{1}{(1-\eps)^2} \fnormsq{Y^T \EArh{\HMT}}.$$
    Now $\EArh{\HMT}$ is a function of $X$ alone, so isotropy \cref{eq:isotropy} gives, column by column, $\Expect [ \fnormsq{Y^T \EArh{\HMT}} \vert X ] = \fnormsq{\EArh{\HMT}}$. Multiplying the Pythagorean identity by the indicator $\mathbf{1}_{\mathcal{E}_\eps}$, taking the expectation, and bounding the indicator by one in both terms,
$$\Expect \left[ \fnormsq{\EArh{\soGN}} \mathbf{1}_{\mathcal{E}_\eps} \right] \leq \Expect \fnormsq{\EArh{\HMT}} + \frac{1}{(1-\eps)^2} \Expect \fnormsq{Y^T \EArh{\HMT}} = \left( 1 + \frac{1}{(1-\eps)^2} \right) \Expect \fnormsq{\EArh{\HMT}}.$$
Dividing by $\Probe{\mathcal{E}_\eps} \geq 1-\delta$ yields
$$\Expect \left[ \fnormsq{\EArh{\soGN}} \,\middle\vert\, \mathcal{E}_\eps \right] \leq \frac{1}{1-\delta} \left( 1 + \frac{1}{(1-\eps)^2} \right) \Expect \fnormsq{\EArh{\HMT}}.$$
In contrast with the Gaussian case, the event $\mathcal{E}_\eps$ may depend on $X$, so that $\Expect [ \fnormsq{\EArh{\HMT}} \vert \mathcal{E}_\eps ]$ cannot be replaced by $\Expect \fnormsq{\EArh{\HMT}}$, and the factor $1/(1-\delta)$ applies to both terms. Applying Jensen's inequality gives \cref{eq:soGNbound_isotropic}.
\end{proof}

\section{Additional numerical illustrations}
\label{app:figures}

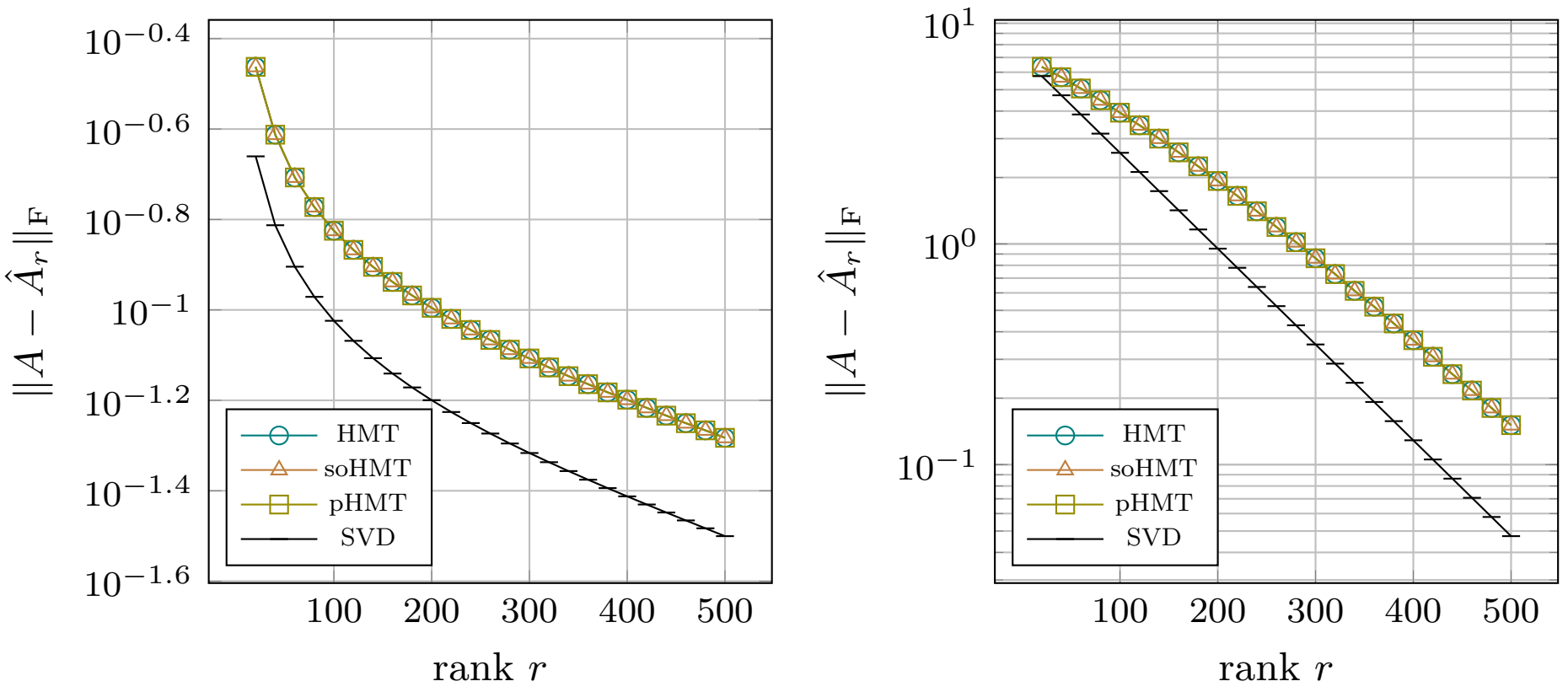
\begin{figure}[!ht]
    \caption{Low-rank approximation errors $\fnorm{A - \Arh{}}$ of soHMT and pHMT, alongside HMT (\cref{alg:HMT}) and the best possible error (SVD, \cref{th:eckartyoung}), for $A \in \Rnm{1000}{1000}$ and varying target rank $r$ (medians over $10$ draws). The three methods have the same errors. \textbf{Left:} polynomially decreasing singular values. \textbf{Right:} exponentially decreasing singular values.}
    \label{fig:same_errors_doublepass}
    \centering
\begin{tikzpicture}
\begin{axis}[footnotesize, height={6cm}, width={6cm}, xlabel={rank $r$}, ylabel={$\|A - \hat{A}_r\|_{\mathrm{F}}$}, grid={both}, ymode={log}, xtick={{100,200,300,400,500}}, legend pos={south west}, legend style={{nodes={scale=0.7, transform shape}}}]
    \addplot[color={teal}, mark={o}]
        coordinates {
            (20,0.34479966970886405)
            (40,0.24408933939292493)
            (60,0.1963261957369677)
            (80,0.16884440175492496)
            (100,0.14964203318465907)
            (120,0.13576446631942873)
            (140,0.124517068694224)
            (160,0.11531721108403188)
            (180,0.10764373834371488)
            (200,0.10106639020117836)
            (220,0.09549107291975582)
            (240,0.09028628813588623)
            (260,0.08581446108145133)
            (280,0.08166747440049285)
            (300,0.07809001939592566)
            (320,0.07461412040082137)
            (340,0.07136014903572253)
            (360,0.06852669658706882)
            (380,0.06571354078818084)
            (400,0.06329882436443329)
            (420,0.06071997062782128)
            (440,0.05837146147471499)
            (460,0.05616529881826347)
            (480,0.05414929994410145)
            (500,0.05213670956533558)
        }
        ;
    \addlegendentry {HMT}
    \addplot[color={brown}, mark={triangle}]
        coordinates {
            (20,0.344799669708864)
            (40,0.2440893393929249)
            (60,0.1963261957369677)
            (80,0.16884440175492504)
            (100,0.14964203318465907)
            (120,0.13576446631942868)
            (140,0.12451706869422396)
            (160,0.1153172110840319)
            (180,0.10764373834371488)
            (200,0.10106639020117836)
            (220,0.09549107291975584)
            (240,0.09028628813588621)
            (260,0.08581446108145133)
            (280,0.08166747440049288)
            (300,0.07809001939592566)
            (320,0.07461412040082135)
            (340,0.0713601490357225)
            (360,0.06852669658706884)
            (380,0.06571354078818084)
            (400,0.06329882436443329)
            (420,0.06071997062782128)
            (440,0.05837146147471499)
            (460,0.056165298818263466)
            (480,0.05414929994410146)
            (500,0.052136709565335615)
        }
        ;
    \addlegendentry {soHMT}
    \addplot[color={olive}, mark={square}]
        coordinates {
            (20,0.34479966970886394)
            (40,0.24408933939292493)
            (60,0.1963261957369677)
            (80,0.16884440175492502)
            (100,0.14964203318465907)
            (120,0.13576446631942873)
            (140,0.12451706869422398)
            (160,0.1153172110840319)
            (180,0.10764373834371488)
            (200,0.10106639020117836)
            (220,0.09549107291975584)
            (240,0.09028628813588621)
            (260,0.08581446108145133)
            (280,0.08166747440049286)
            (300,0.07809001939592566)
            (320,0.07461412040082133)
            (340,0.07136014903572249)
            (360,0.06852669658706884)
            (380,0.06571354078818084)
            (400,0.06329882436443329)
            (420,0.06071997062782129)
            (440,0.05837146147471499)
            (460,0.056165298818263466)
            (480,0.05414929994410146)
            (500,0.0521367095653356)
        }
        ;
    \addlegendentry {pHMT}
    \addplot[color={black}, mark={-}]
        coordinates {
            (20,0.21856651794942525)
            (40,0.15391752231186806)
            (60,0.12461560565671934)
            (80,0.10687703375372692)
            (100,0.09460796212088568)
            (120,0.08543539894986299)
            (140,0.07821705383143927)
            (160,0.0723257165406583)
            (180,0.06738435922309978)
            (200,0.0631507772443265)
            (220,0.05946124328167485)
            (240,0.05620051601835856)
            (260,0.05328476998526729)
            (280,0.050651341996484266)
            (300,0.04825229304330453)
            (320,0.04605021288861163)
            (340,0.04401539826980098)
            (360,0.04212390246237116)
            (380,0.04035615460114217)
            (400,0.03869596151404921)
            (420,0.03712977237662648)
            (440,0.03564612767159261)
            (460,0.03423523974111416)
            (480,0.03288866879059409)
            (500,0.031599069079098416)
        }
        ;
    \addlegendentry {SVD}
\end{axis}
\end{tikzpicture}
\begin{tikzpicture}
\begin{axis}[footnotesize, height={6cm}, width={6cm}, xlabel={rank $r$}, ylabel={$\|A - \hat{A}_r\|_{\mathrm{F}}$}, grid={both}, ymode={log}, xtick={{100,200,300,400,500}}, legend pos={south west}, legend style={{nodes={scale=0.7, transform shape}}}]
    \addplot[color={teal}, mark={o}]
        coordinates {
            (20,6.34700542033146)
            (40,5.69569450501963)
            (60,5.0627676803851)
            (80,4.477317485200285)
            (100,3.9350197318688918)
            (120,3.449493047648035)
            (140,3.001028789295921)
            (160,2.600405893676707)
            (180,2.2474321350449173)
            (200,1.9289837101747977)
            (220,1.651099932161998)
            (240,1.4065850909286834)
            (260,1.193575474972665)
            (280,1.01837729355656)
            (300,0.8610377829471938)
            (320,0.730158409828473)
            (340,0.612815607411277)
            (360,0.5194920156917229)
            (380,0.43621012609943216)
            (400,0.3662183625283224)
            (420,0.30802301932718945)
            (440,0.2569309951348293)
            (460,0.21657738532911194)
            (480,0.18058817289041967)
            (500,0.1509480516921981)
        }
        ;
    \addlegendentry {HMT}
    \addplot[color={brown}, mark={triangle}]
        coordinates {
            (20,6.34700542033146)
            (40,5.695694505019631)
            (60,5.0627676803851)
            (80,4.477317485200286)
            (100,3.9350197318688918)
            (120,3.449493047648036)
            (140,3.001028789295921)
            (160,2.6004058936767054)
            (180,2.2474321350449182)
            (200,1.9289837101747982)
            (220,1.6510999321619977)
            (240,1.406585090928683)
            (260,1.193575474972664)
            (280,1.01837729355656)
            (300,0.8610377829471945)
            (320,0.7301584098284726)
            (340,0.6128156074112778)
            (360,0.5194920156917237)
            (380,0.4362101260994325)
            (400,0.3662183625283228)
            (420,0.30802301932718956)
            (440,0.25693099513482903)
            (460,0.21657738532911203)
            (480,0.18058817289041962)
            (500,0.15094805169219772)
        }
        ;
    \addlegendentry {soHMT}
    \addplot[color={olive}, mark={square}]
        coordinates {
            (20,6.34700542033146)
            (40,5.695694505019631)
            (60,5.062767680385102)
            (80,4.477317485200286)
            (100,3.9350197318688918)
            (120,3.449493047648036)
            (140,3.00102878929592)
            (160,2.6004058936767054)
            (180,2.2474321350449173)
            (200,1.9289837101747984)
            (220,1.6510999321619977)
            (240,1.406585090928684)
            (260,1.1935754749726644)
            (280,1.0183772935565598)
            (300,0.8610377829471947)
            (320,0.7301584098284721)
            (340,0.6128156074112776)
            (360,0.519492015691724)
            (380,0.43621012609943244)
            (400,0.3662183625283228)
            (420,0.3080230193271899)
            (440,0.2569309951348291)
            (460,0.21657738532911214)
            (480,0.18058817289041962)
            (500,0.15094805169219763)
        }
        ;
    \addlegendentry {pHMT}
    \addplot[color={black}, mark={-}]
        coordinates {
            (20,5.760378405049658)
            (40,4.716198946014291)
            (60,3.86129711038015)
            (80,3.161362685719293)
            (100,2.588304845933624)
            (120,2.119124767769995)
            (140,1.734992607288708)
            (160,1.4204917921101528)
            (180,1.163000300233952)
            (200,0.9521840939771644)
            (220,0.7795823787567978)
            (240,0.6382680416953315)
            (260,0.5225696422581962)
            (280,0.4278437974313441)
            (300,0.3502888264568708)
            (320,0.28679217603559326)
            (340,0.234805502634236)
            (360,0.19224239851159639)
            (380,0.15739465685001064)
            (400,0.1288637154178294)
            (420,0.10550452735635843)
            (440,0.08637960642885323)
            (460,0.07072140240603968)
            (480,0.05790149658024978)
            (500,0.047405381115951634)
        }
        ;
    \addlegendentry {SVD}
\end{axis}
\end{tikzpicture}
\end{figure}

We gather here numerical illustrations of results that are not needed to follow the main text. \Cref{fig:same_errors_doublepass,fig:same_errors_singlepass} illustrate the error results of \cref{sec:soHMT,sec:soGN} for well-conditioned matrices $A \in \Rnm{1000}{1000}$ with polynomially ($\sigma_i = 1/i$) or exponentially ($\sigma_i = \econst^{-10i/n}$) decaying singular values and target ranks from $20$ to $500$, with $\ldim = 0.5\rdim$, using MGS for HMT, Householder QR on the core sketch for GN, and RCholeskyQR for the sketch-orthonormal methods: HMT, soHMT and pHMT have the same error, as predicted by \cref{eq:soHMTerr_HMT}, and GN and soGN have the same error, slightly larger, as predicted by \cref{thm:soGN}. The errors are medians over $10$ draws of the random matrices. \Cref{fig:soHMT_svals_bounds} illustrates \cref{cor:soHMT_svals_A_Q1tA} and the classical interlacing of the singular values of $\Arh{\soHMT}$ discussed in \cref{sec:soSVD_soHMT}. The sketching matrices $Y^T$ and $\Psi$ are drawn independently, with $\ldim = 4\rdim$ instead of the $\ldim = 0.5\rdim$ of the previous figures, which corresponds to $\eps_Y = \eps_\Psi \approx 0.45$ by \cref{eq:eps_estimate}.
\begin{figure}[!ht]
    \caption{Low-rank approximation errors $\fnorm{A - \Arh{}}$ of GN and soGN, alongside HMT (\cref{alg:HMT}) and the best possible error (SVD, \cref{th:eckartyoung}), for $A \in \Rnm{1000}{1000}$ and varying target rank $r$ (medians over $10$ draws). GN and soGN have the same errors in this well-conditioned scenario, where $\kappa(A) \lesssim 10^4$. \textbf{Left:} polynomially decreasing singular values. \textbf{Right:} exponentially decreasing singular values.}
    \label{fig:same_errors_singlepass}
    \centering
\begin{tikzpicture}
\begin{axis}[footnotesize, height={6cm}, width={6cm}, xlabel={rank $r$}, ylabel={$\|A - \hat{A}_r\|_{\mathrm{F}}$}, grid={both}, ymode={log}, xtick={{100,200,300,400,500}}, legend pos={south west}, legend style={{nodes={scale=0.7, transform shape}}}]
    \addplot[color={teal}, mark={o}]
        coordinates {
            (20,0.34479966970886405)
            (40,0.24408933939292493)
            (60,0.1963261957369677)
            (80,0.16884440175492496)
            (100,0.14964203318465907)
            (120,0.13576446631942873)
            (140,0.124517068694224)
            (160,0.11531721108403188)
            (180,0.10764373834371488)
            (200,0.10106639020117836)
            (220,0.09549107291975582)
            (240,0.09028628813588623)
            (260,0.08581446108145133)
            (280,0.08166747440049285)
            (300,0.07809001939592566)
            (320,0.07461412040082137)
            (340,0.07136014903572253)
            (360,0.06852669658706882)
            (380,0.06571354078818084)
            (400,0.06329882436443329)
            (420,0.06071997062782128)
            (440,0.05837146147471499)
            (460,0.05616529881826347)
            (480,0.05414929994410145)
            (500,0.05213670956533558)
        }
        ;
    \addlegendentry {HMT}
    \addplot[color={violet}, mark={diamond}]
        coordinates {
            (20,0.6283851876529407)
            (40,0.4263113557561885)
            (60,0.3463661375800967)
            (80,0.29633683361440233)
            (100,0.26364958145879797)
            (120,0.23634406133936)
            (140,0.22010511982401787)
            (160,0.20209103166441983)
            (180,0.18814328828082533)
            (200,0.17685669479471347)
            (220,0.1677850278378172)
            (240,0.15890595803292212)
            (260,0.14949805168972613)
            (280,0.14295682028915022)
            (300,0.13646178291924355)
            (320,0.13101889515342613)
            (340,0.12539339786735154)
            (360,0.11997351910634299)
            (380,0.11576752302026688)
            (400,0.11117137764676296)
            (420,0.10695364304424268)
            (440,0.10223122874282939)
            (460,0.09913912870695435)
            (480,0.09532997402983953)
            (500,0.09186602775782514)
        }
        ;
    \addlegendentry {GN}
    \addplot[color={purple}, mark={asterisk}]
        coordinates {
            (20,0.6283851876529407)
            (40,0.4263113557561885)
            (60,0.34636613758009677)
            (80,0.29633683361440233)
            (100,0.2636495814587979)
            (120,0.23634406133935995)
            (140,0.22010511982401793)
            (160,0.20209103166441983)
            (180,0.18814328828082533)
            (200,0.17685669479471347)
            (220,0.16778502783781724)
            (240,0.1589059580329221)
            (260,0.14949805168972613)
            (280,0.1429568202891502)
            (300,0.13646178291924355)
            (320,0.13101889515342616)
            (340,0.1253933978673515)
            (360,0.11997351910634294)
            (380,0.11576752302026685)
            (400,0.11117137764676292)
            (420,0.10695364304424271)
            (440,0.10223122874282935)
            (460,0.09913912870695435)
            (480,0.09532997402983956)
            (500,0.09186602775782515)
        }
        ;
    \addlegendentry {soGN}
    \addplot[color={black}, mark={-}]
        coordinates {
            (20,0.21856651794942525)
            (40,0.15391752231186806)
            (60,0.12461560565671934)
            (80,0.10687703375372692)
            (100,0.09460796212088568)
            (120,0.08543539894986299)
            (140,0.07821705383143927)
            (160,0.0723257165406583)
            (180,0.06738435922309978)
            (200,0.0631507772443265)
            (220,0.05946124328167485)
            (240,0.05620051601835856)
            (260,0.05328476998526729)
            (280,0.050651341996484266)
            (300,0.04825229304330453)
            (320,0.04605021288861163)
            (340,0.04401539826980098)
            (360,0.04212390246237116)
            (380,0.04035615460114217)
            (400,0.03869596151404921)
            (420,0.03712977237662648)
            (440,0.03564612767159261)
            (460,0.03423523974111416)
            (480,0.03288866879059409)
            (500,0.031599069079098416)
        }
        ;
    \addlegendentry {SVD}
\end{axis}
\end{tikzpicture}
\begin{tikzpicture}
\begin{axis}[footnotesize, height={6cm}, width={6cm}, xlabel={rank $r$}, ylabel={$\|A - \hat{A}_r\|_{\mathrm{F}}$}, grid={both}, ymode={log}, xtick={{100,200,300,400,500}}, legend pos={south west}, legend style={{nodes={scale=0.7, transform shape}}}]
    \addplot[color={teal}, mark={o}]
        coordinates {
            (20,6.34700542033146)
            (40,5.69569450501963)
            (60,5.0627676803851)
            (80,4.477317485200285)
            (100,3.9350197318688918)
            (120,3.449493047648035)
            (140,3.001028789295921)
            (160,2.600405893676707)
            (180,2.2474321350449173)
            (200,1.9289837101747977)
            (220,1.651099932161998)
            (240,1.4065850909286834)
            (260,1.193575474972665)
            (280,1.01837729355656)
            (300,0.8610377829471938)
            (320,0.730158409828473)
            (340,0.612815607411277)
            (360,0.5194920156917229)
            (380,0.43621012609943216)
            (400,0.3662183625283224)
            (420,0.30802301932718945)
            (440,0.2569309951348293)
            (460,0.21657738532911194)
            (480,0.18058817289041967)
            (500,0.1509480516921981)
        }
        ;
    \addlegendentry {HMT}
    \addplot[color={violet}, mark={diamond}]
        coordinates {
            (20,10.867630861424491)
            (40,9.829340246575288)
            (60,8.879422262435774)
            (80,7.825368546255701)
            (100,6.912341658665808)
            (120,6.066988363146287)
            (140,5.304694318742476)
            (160,4.620296658194382)
            (180,3.969390151045077)
            (200,3.438924738417338)
            (220,2.9399364566940296)
            (240,2.5087046040487406)
            (260,2.1239330313488276)
            (280,1.819466354670498)
            (300,1.5645598165237307)
            (320,1.308859989898472)
            (340,1.0939699154260305)
            (360,0.9271438445655573)
            (380,0.7857562531428008)
            (400,0.6617213679002678)
            (420,0.5553768270823439)
            (440,0.4602574615750058)
            (460,0.39043254536087546)
            (480,0.3287207870777612)
            (500,0.2742198140666397)
        }
        ;
    \addlegendentry {GN}
    \addplot[color={purple}, mark={asterisk}]
        coordinates {
            (20,10.867630861424491)
            (40,9.829340246575288)
            (60,8.879422262435774)
            (80,7.825368546255701)
            (100,6.912341658665808)
            (120,6.066988363146286)
            (140,5.304694318742476)
            (160,4.620296658194381)
            (180,3.9693901510450758)
            (200,3.438924738417337)
            (220,2.9399364566940296)
            (240,2.50870460404874)
            (260,2.1239330313488276)
            (280,1.8194663546704983)
            (300,1.5645598165237307)
            (320,1.308859989898472)
            (340,1.0939699154260314)
            (360,0.9271438445655572)
            (380,0.7857562531428008)
            (400,0.6617213679002678)
            (420,0.5553768270823435)
            (440,0.4602574615750056)
            (460,0.390432545360875)
            (480,0.3287207870777611)
            (500,0.27421981406664003)
        }
        ;
    \addlegendentry {soGN}
    \addplot[color={black}, mark={-}]
        coordinates {
            (20,5.760378405049658)
            (40,4.716198946014291)
            (60,3.86129711038015)
            (80,3.161362685719293)
            (100,2.588304845933624)
            (120,2.119124767769995)
            (140,1.734992607288708)
            (160,1.4204917921101528)
            (180,1.163000300233952)
            (200,0.9521840939771644)
            (220,0.7795823787567978)
            (240,0.6382680416953315)
            (260,0.5225696422581962)
            (280,0.4278437974313441)
            (300,0.3502888264568708)
            (320,0.28679217603559326)
            (340,0.234805502634236)
            (360,0.19224239851159639)
            (380,0.15739465685001064)
            (400,0.1288637154178294)
            (420,0.10550452735635843)
            (440,0.08637960642885323)
            (460,0.07072140240603968)
            (480,0.05790149658024978)
            (500,0.047405381115951634)
        }
        ;
    \addlegendentry {SVD}
\end{axis}
\end{tikzpicture}
\end{figure}
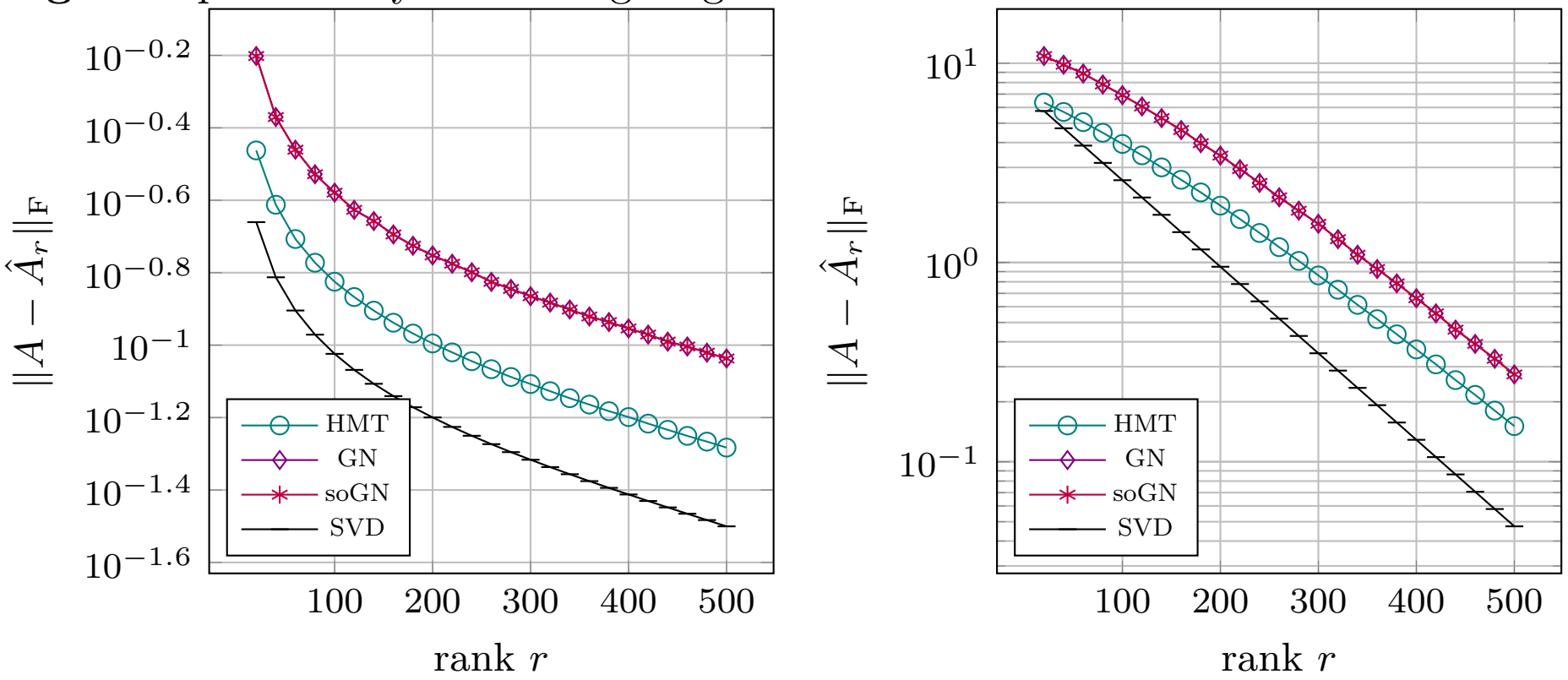
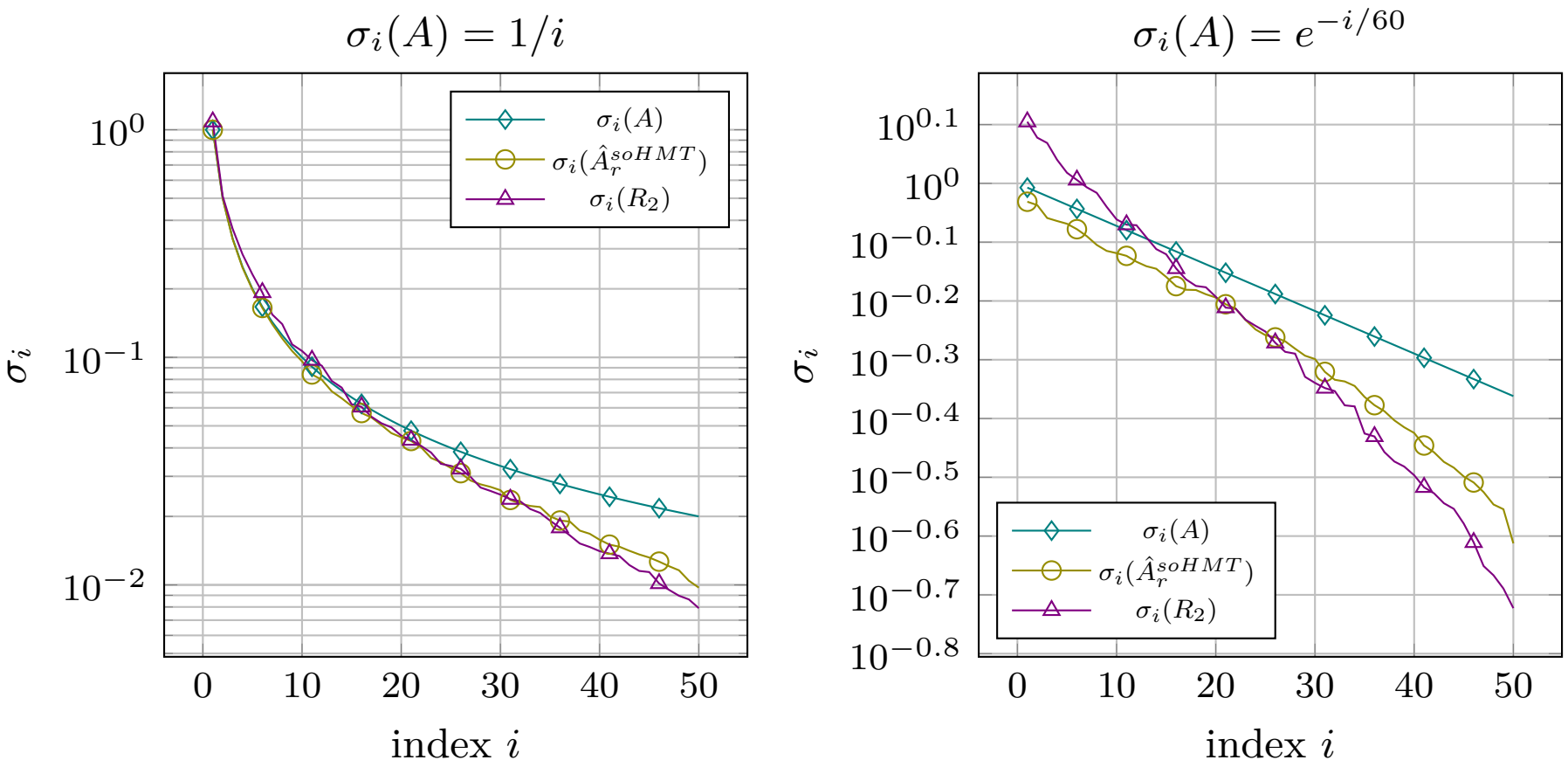
\begin{figure}[!ht]
    \caption{Singular values of $A$, of $\Arh{\soHMT}$ and of $R_2$ from \cref{eq:soHMT_Q1Q2}, for $A \in \Rnm{600}{600}$ with polynomially \textbf{(left)} and exponentially \textbf{(right)} decaying singular values, target rank $r = 50$ and $\ldim = 4\rdim$. The computed values $\sigma_i(R_2)$ follow those of $\Arh{\soHMT}$, with ratios between $0.73$ and $1.37$, and the leading singular values of $A$, in agreement with \cref{cor:soHMT_svals_A_Q1tA}.}
    \label{fig:soHMT_svals_bounds}
    \centering
\begin{tikzpicture}
\begin{axis}[footnotesize, title={$\sigma_i(A) = 1/i$}, height={6cm}, width={6cm}, grid={both}, ymode={log}, xlabel={index $i$}, ylabel={$\sigma_i$}, mark repeat={5}, xtick={{0,10,20,30,40,50}}, legend style={{nodes={scale=0.7, transform shape}}}, legend pos={north east}]
    \addplot[color={teal}, mark={diamond}]
        coordinates {
            (1,1.0)
            (2,0.5)
            (3,0.3333333333333333)
            (4,0.25)
            (5,0.2)
            (6,0.16666666666666666)
            (7,0.14285714285714285)
            (8,0.125)
            (9,0.1111111111111111)
            (10,0.1)
            (11,0.09090909090909091)
            (12,0.08333333333333333)
            (13,0.07692307692307693)
            (14,0.07142857142857142)
            (15,0.06666666666666667)
            (16,0.0625)
            (17,0.058823529411764705)
            (18,0.05555555555555555)
            (19,0.05263157894736842)
            (20,0.05)
            (21,0.047619047619047616)
            (22,0.045454545454545456)
            (23,0.043478260869565216)
            (24,0.041666666666666664)
            (25,0.04)
            (26,0.038461538461538464)
            (27,0.037037037037037035)
            (28,0.03571428571428571)
            (29,0.034482758620689655)
            (30,0.03333333333333333)
            (31,0.03225806451612903)
            (32,0.03125)
            (33,0.030303030303030304)
            (34,0.029411764705882353)
            (35,0.02857142857142857)
            (36,0.027777777777777776)
            (37,0.02702702702702703)
            (38,0.02631578947368421)
            (39,0.02564102564102564)
            (40,0.025)
            (41,0.024390243902439025)
            (42,0.023809523809523808)
            (43,0.023255813953488372)
            (44,0.022727272727272728)
            (45,0.022222222222222223)
            (46,0.021739130434782608)
            (47,0.02127659574468085)
            (48,0.020833333333333332)
            (49,0.02040816326530612)
            (50,0.02)
        }
        ;
    \addlegendentry {$\sigma_i(A)$}
    \addplot[color={olive}, mark={o}]
        coordinates {
            (1,0.9994136287708572)
            (2,0.49930677696958514)
            (3,0.33110845026574354)
            (4,0.24774247235761235)
            (5,0.19823386554482325)
            (6,0.16479211733205182)
            (7,0.13987871204071387)
            (8,0.12113546268354528)
            (9,0.10661168415935214)
            (10,0.09609354912042786)
            (11,0.08409524950845053)
            (12,0.07970031396896134)
            (13,0.0709117630832616)
            (14,0.06606922284327044)
            (15,0.06109693518272845)
            (16,0.05692283231147752)
            (17,0.05441086768769782)
            (18,0.05041060889442877)
            (19,0.04645439085602689)
            (20,0.04455528562545683)
            (21,0.04289628501984495)
            (22,0.040278194084410586)
            (23,0.03614745053967337)
            (24,0.03460078767502647)
            (25,0.03266117671064795)
            (26,0.030977476229659986)
            (27,0.02874369343663256)
            (28,0.02766612364337442)
            (29,0.026963496494126903)
            (30,0.0260696020816928)
            (31,0.02362045380897008)
            (32,0.022779129716044594)
            (33,0.022236203375183287)
            (34,0.02198945877197364)
            (35,0.020020235288013687)
            (36,0.019186783645033966)
            (37,0.01898455442483681)
            (38,0.017326647158401494)
            (39,0.016779757889108335)
            (40,0.015792628597619353)
            (41,0.015030538269787131)
            (42,0.014716918586864873)
            (43,0.014124543028518129)
            (44,0.013607082583656855)
            (45,0.013195179550623076)
            (46,0.012657116143880208)
            (47,0.012084017900390123)
            (48,0.011593868531851247)
            (49,0.010434835627321974)
            (50,0.009728717135568703)
        }
        ;
    \addlegendentry {$\sigma_i(\Arh{\soHMT})$}
    \addplot[color={violet}, mark={triangle}]
        coordinates {
            (1,1.084352679531239)
            (2,0.5109601746309188)
            (3,0.36759189853404767)
            (4,0.2836687398469697)
            (5,0.2314666845349476)
            (6,0.19277978953169164)
            (7,0.15418724033362127)
            (8,0.14004243940558125)
            (9,0.1140101939275195)
            (10,0.10664167823202093)
            (11,0.09722457120035381)
            (12,0.09180108505882446)
            (13,0.07876401282606453)
            (14,0.07363313497692549)
            (15,0.062229432316056446)
            (16,0.060575083425673304)
            (17,0.054825918652993494)
            (18,0.051335935780387705)
            (19,0.04925387313699065)
            (20,0.045313215890463644)
            (21,0.0432914993454008)
            (22,0.04082170197211172)
            (23,0.038203885764837825)
            (24,0.034045849349108745)
            (25,0.03334313712076493)
            (26,0.0323331647481751)
            (27,0.029781265460809687)
            (28,0.026783826076233787)
            (29,0.025880388596840248)
            (30,0.024924336278517794)
            (31,0.023810365167565704)
            (32,0.023297017439117742)
            (33,0.02155909270785382)
            (34,0.020726766724720194)
            (35,0.019172358020926723)
            (36,0.01784715643287851)
            (37,0.016502491845548316)
            (38,0.015209454106772958)
            (39,0.014683300172788051)
            (40,0.014068386651665212)
            (41,0.013729156066860017)
            (42,0.013390929516920108)
            (43,0.012223893943357303)
            (44,0.011519057609130795)
            (45,0.01138699538232042)
            (46,0.01014529360353374)
            (47,0.009511996421097586)
            (48,0.008962792972460476)
            (49,0.008636409887271662)
            (50,0.007905022630067886)
        }
        ;
    \addlegendentry {$\sigma_i(R_2)$}
\end{axis}
\end{tikzpicture}
\begin{tikzpicture}
\begin{axis}[footnotesize, title={$\sigma_i(A) = e^{-i/60}$}, height={6cm}, width={6cm}, grid={both}, ymode={log}, xlabel={index $i$}, ylabel={$\sigma_i$}, mark repeat={5}, xtick={{0,10,20,30,40,50}}, legend style={{nodes={scale=0.7, transform shape}}}, legend pos={south west}]
    \addplot[color={teal}, mark={diamond}]
        coordinates {
            (1,0.9834714538216175)
            (2,0.9672161004820059)
            (3,0.951229424500714)
            (4,0.9355069850316178)
            (5,0.9200444146293233)
            (6,0.9048374180359595)
            (7,0.8898817709880238)
            (8,0.8751733190429475)
            (9,0.8607079764250578)
            (10,0.8464817248906141)
            (11,0.8324906126116027)
            (12,0.8187307530779818)
            (13,0.8051983240180706)
            (14,0.7918895663367816)
            (15,0.7788007830714049)
            (16,0.7659283383646487)
            (17,0.7532686564546568)
            (18,0.7408182206817179)
            (19,0.728573572511393)
            (20,0.7165313105737893)
            (21,0.7046880897187134)
            (22,0.6930406200864415)
            (23,0.6815856661938479)
            (24,0.6703200460356393)
            (25,0.6592406302004438)
            (26,0.6483443410015097)
            (27,0.6376281516217733)
            (28,0.6270890852730561)
            (29,0.6167242143691608)
            (30,0.6065306597126334)
            (31,0.5965055896949684)
            (32,0.5866462195100318)
            (33,0.5769498103804866)
            (34,0.5674136687970038)
            (35,0.5580351457700471)
            (36,0.5488116360940265)
            (37,0.5397405776236126)
            (38,0.530819450562014)
            (39,0.522045776761016)
            (40,0.513417119032592)
            (41,0.5049310804718897)
            (42,0.4965853037914095)
            (43,0.4883774706661871)
            (44,0.4803053010897994)
            (45,0.4723665527410147)
            (46,0.46455902036091146)
            (47,0.45688053514029203)
            (48,0.44932896411722156)
            (49,0.4419022095845253)
            (50,0.4345982085070782)
        }
        ;
    \addlegendentry {$\sigma_i(A)$}
    \addplot[color={olive}, mark={o}]
        coordinates {
            (1,0.9306115604772289)
            (2,0.9184502720327757)
            (3,0.8732106049007875)
            (4,0.862982010661819)
            (5,0.8536831715775148)
            (6,0.8356950624922215)
            (7,0.8131175722924179)
            (8,0.7858240942025116)
            (9,0.767691654855035)
            (10,0.7608316494132694)
            (11,0.7528986752595113)
            (12,0.7358392658155788)
            (13,0.7229729428106729)
            (14,0.7157642244681887)
            (15,0.6932172994212463)
            (16,0.6686626892407629)
            (17,0.6592749993889715)
            (18,0.6585735536686835)
            (19,0.6477061936837355)
            (20,0.6394973787576789)
            (21,0.6228250344326741)
            (22,0.6122675332048816)
            (23,0.5856507913354589)
            (24,0.5643876614023857)
            (25,0.5517619020951925)
            (26,0.5470101579383501)
            (27,0.5386156272658559)
            (28,0.5232613286831966)
            (29,0.5091445796731043)
            (30,0.5025258884208019)
            (31,0.47786556662613755)
            (32,0.4633074692699627)
            (33,0.46029342215450947)
            (34,0.4522365933576012)
            (35,0.4331785059033544)
            (36,0.4194291807160268)
            (37,0.4096453434211346)
            (38,0.3952620626416179)
            (39,0.38466582489877715)
            (40,0.3762347984041182)
            (41,0.3581908057018252)
            (42,0.3488109550120458)
            (43,0.33589026695782476)
            (44,0.3283371105453624)
            (45,0.3172164022261858)
            (46,0.3098366964817775)
            (47,0.2983874495110463)
            (48,0.2842514308689121)
            (49,0.2790193683215118)
            (50,0.24411701010975217)
        }
        ;
    \addlegendentry {$\sigma_i(\Arh{\soHMT})$}
    \addplot[color={violet}, mark={triangle}]
        coordinates {
            (1,1.2729723568529077)
            (2,1.19617963277982)
            (3,1.1714874752487128)
            (4,1.0969744374293302)
            (5,1.0424553290381062)
            (6,1.01349227519829)
            (7,0.9846330562133052)
            (8,0.9634370467599441)
            (9,0.9122132034133851)
            (10,0.8683291538083716)
            (11,0.8506343490386579)
            (12,0.8488538871422752)
            (13,0.8095925478205225)
            (14,0.7730817912804581)
            (15,0.757475842686325)
            (16,0.7166798419383756)
            (17,0.6865673659307302)
            (18,0.6691652479638498)
            (19,0.665712810139848)
            (20,0.6414267699689294)
            (21,0.6146379704721989)
            (22,0.612298247221559)
            (23,0.5861228940405865)
            (24,0.5724358655713097)
            (25,0.5596969926749723)
            (26,0.5355165300142309)
            (27,0.5168608931586797)
            (28,0.5131962747533573)
            (29,0.4686714691480494)
            (30,0.45769044337621806)
            (31,0.4485552124707846)
            (32,0.4431901716518861)
            (33,0.41918596635342675)
            (34,0.417416991203546)
            (35,0.3753421748083939)
            (36,0.3711008802719749)
            (37,0.3490489321896397)
            (38,0.33646076093611293)
            (39,0.3297471258692966)
            (40,0.31880650606577143)
            (41,0.30410953665011536)
            (42,0.2970158437248013)
            (43,0.2856615466221628)
            (44,0.2794282426469404)
            (45,0.26375648923164463)
            (46,0.24504435846411363)
            (47,0.2233697185977534)
            (48,0.21540711128767212)
            (49,0.20449945639696418)
            (50,0.18941596114959078)
        }
        ;
    \addlegendentry {$\sigma_i(R_2)$}
\end{axis}
\end{tikzpicture}
\end{figure}

\bibliographystyle{alpha}
\bibliography{jabref}

\end{document}